\documentclass[pdflatex,sn-mathphys-ay]{sn-jnl}

\usepackage{multirow}
\usepackage{amsmath,amssymb,amsfonts}
\usepackage{amsthm}
\usepackage{mathrsfs}
\usepackage[title]{appendix}
\usepackage{xcolor}
\usepackage{textcomp}
\usepackage{manyfoot}
\usepackage{booktabs}
\usepackage{algorithm}
\usepackage{algorithmicx}
\usepackage{algpseudocode}
\usepackage{listings}

\usepackage{bm}
\usepackage{url}
\usepackage{tikz}
\usetikzlibrary{arrows.meta, positioning, calc, decorations.pathreplacing}
\usepackage{subcaption}
\usepackage{adjustbox}
\usepackage{longtable}
\usepackage{placeins}
\usepackage{needspace}
\usepackage{pdflscape}
\usepackage{cleveref}
\DeclareCaptionFont{sncaption}{\fontsize{8}{9.5}\selectfont}
\algrenewcommand\algorithmicrequire{\textbf{Input:}}
\algrenewcommand\algorithmicensure{\textbf{Output:}}

\newcommand{\reals}{\mathbb{R}}
\newcommand{\Lg}{L_f}
\newcommand{\Lh}{L_{\nabla}}
\renewcommand{\eqref}[1]{equation~\ref{#1}}

\theoremstyle{thmstyleone}
\newtheorem{theorem}{Theorem}

\newtheorem{assumption}{Assumption}

\theoremstyle{thmstylethree}
\newtheorem{definition}{Definition}

\renewenvironment{table}[1][htbp]{%
  \tableorg[#1]\centering\tablebodyfont
}{\endtableorg}
\makeatletter
\providecommand{\theHALG@line}{}
\renewcommand{\theHALG@line}{\thealgorithm.\arabic{ALG@line}}
\makeatother
\begin{document}

\title[Scalable Smooth Convex Regression via ICNNs]{\sf Scalable Smooth Convex Regression via Input Convex Neural Networks}

\author*[1]{\fnm{Qinyan} \sur{Zhou}}\email{qinyan.zhou@ensta.fr}
\author[1]{\fnm{Andrea} \sur{Simonetto}}
\affil[1]{\orgdiv{Unit\'e de Math\'ematiques Appliqu\'ees}, \orgname{ENSTA, Institut Polytechnique de Paris}, \orgaddress{\city{Palaiseau}, \country{France}}}

\abstract{We describe and analyze smooth Input Convex Neural Networks (ICNNs) to estimate smooth convex functions at scale. Typical classical approaches would rely on the resolution of quadratically-constrained quadratic programs which do not scale beyond a few hundreds of data points. We construct neural network architectures that are capable of estimating functions that feature $n=10^6$ data points in $d=10^2$ dimensions in a few hours on a standard workstation. We characterize these ICNNs in theory, providing their smoothness constants, a deterministic interpolation error bound, and an exact representation result for the classical
max-affine convex regression estimator using ReLU-ICNNs.
We also introduce curvature-augmented ICNNs, which incorporate curvature information. Finally, we test our smooth ICNNs numerically, comparing them to state-of-the-art methods, and showcasing their scalability and effectiveness in simple benchmarks as well as on a color transfer application.}


\maketitle

\section{Introduction}

Convexity constraints are fundamental in fields such as optimization, machine learning, economics, and engineering. They ensure that optimization problems remain tractable and ensure local optima are also globally optimal. For example, in safety-critical control systems, Model Predictive Control (MPC) together with other techniques rely on convex objectives for scalability and tractability~\citep{keshavarz2011imputing,brunzema2022controller}. In finance, convexity arises in portfolio optimization and risk management, where convex objectives keep investment decisions tractable and globally optimal~\citep{boyd2024markowitz}. Computational optimal transport depends on parameterizing Kantorovich potentials, which must be convex to ensure valid transport maps according to Brenier's theorem~\citep{paty2020regularity,makkuva2020optimal}. 

Despite the universality of convexity, the specific convex functions required in many applications are often unknown. These functions must be estimated from empirical data, which presents significant challenges in terms of accuracy and computational feasibility. This goes by the name of convex regression. 

To address this challenge, several approaches have been proposed. The classical approach is to rely on nonparametric least-squares in the space of convex functions~\citep{BV2004}. This approach leads to a finite-dimensional convex optimization problem to solve, which, however, becomes quickly intractable as the number of data points increases~\citep{samworth2018special,Mazumder2019}. This is even more so when one asks to estimate smooth convex functions~\citep{simonetto2021smooth}. 

In an attempt to reduce computational complexity, one can relax the constraint of being convex by design, or the requirement of being nonparametric. If we look at the former, then approaches based on Gaussian Processes (GPs) and Kernel methods have been proposed. In particular, we can formulate constrained GPs and Kernel regressors that impose the convexity constraints (typically the positive semidefiniteness of the Hessian) on a subset of points~\citep{Wang2016,aubin2022handling,muzellec2021learning}, with or without some tightening. These methods deliver smooth functions, which are ``practically'' convex, with less computational requirements. However, the computations remain important, especially if we need to impose convexity on a large number of points. 

On the other hand, renouncing the nonparametric framework, spline-based approaches~\citep{dontchev2003quadratic}, convex piece-wise linear functions~\citep{magnani2009convex}, smooth convex log-sum-exp models~\citep{calafiore2020logsumexp}, and neural networks have appeared. In the seminal work of~\cite{pmlr-v70-amos17b}, Amos, Xu, and Kolter have proposed the Input-Convex Neural Networks (ICNN) architecture, which is guaranteed to deliver convex functions by design. Although standard networks offer scalability, they do not ensure global convexity. Input Convex Neural Networks (ICNNs) overcome this problem by directly incorporating convexity into the network architecture through structural constraints, providing global convexity while maintaining the scalability advantages of modern deep learning.

Our work further explores ICNN in theory and simulations. For example, although the approximation properties of ICNNs have been studied, the quantitative trade-offs between smoothness, accuracy, and computational cost in convex regression remain less well understood. First, imposing smoothness in ICNN is still understudied (typically ReLU activation functions are employed, but this gives non-differentiable functions). Second, while ICNNs enforce convexity by design, it is unclear how their representational capacity scales with network depth and width relative to the complexity of the target function. Third, clever decomposition methods for nonparametric convex regression have been proposed to be able to tackle the resulting convex problem efficiently, e.g., \cite{bertsimas2021sparse}. Studying how ICNNs scale with the number of points, neurons, layers, epochs, is key in determining if they are competitive in real settings. 

\subsection{Selected related work and mathematical formulations}\label{sec:related}

{\bf Nonparametric convex regression.} A classical formulation of convex regression~\citep{BV2004} parameterizes the unknown convex function through its values and subgradients at sampling data points. Specifically, let $f: \reals^d \to \reals$ be the convex function to estimate. Let $f_i$ denote the function value at $x_i\in\reals^d$ and $g_i\in\reals^d$ a subgradient at that point. Further, let $y_i = f(x_i) + \epsilon_i$, $\epsilon_i \sim \mathcal{N}(0, \sigma^2)$ be the noisy measurements of the function at $x_i$ (with zero-mean Gaussian noise with variance $\sigma^2$). We consider $n$ data points $\{x_i, y_i\}$. The estimator is obtained by solving the quadratic program (QP),
\begin{equation}\label{eq.cvx.reg}
\begin{aligned}
\{f^*_i, g^*_i\} = \arg\min_{\{f_i, g_i\}} \quad &\sum_{i=1}^n (y_i - f_i)^2 \\
\text{s.t.} \quad 
& f_i + g_i^\top (x_j - x_i) \le f_j, 
\quad \forall i,j.
\end{aligned}
\end{equation}
The constraints enforce global convexity by requiring that the affine function defined by $(f_i, g_i)$ underestimates the function at every other sample point. The resulting least-squares estimator of the function $f(x)$, say $\hat f(x)$, admits a max-affine representation and is therefore piecewise linear:
\begin{align}\label{eq:estimator:cpwl}
    \hat f(x) 
    = \max_{i} \big\{ f_i^* + g_i^{*\top}(x - x_i) \big\},
\end{align}
where $\{f_i^*, g_i^*\}$ denotes an optimal solution to the above problem. One can immediately see that the estimator $\hat f(x)$ is nondifferentiable, easy-to-obtain once one has $\{f^*_i, g^*_i\}$, but ultimately computationally depending on solving a QP with $O(n^2)$ constraints. Various variants and approaches have been proposed to efficiently solve this QP~\citep{hannah2013multivariate,birke2007estimating,aybat2014parallel,groeneboom2014nonparametric,lin2020efficient}. We report the recent works~\citep{chen2020subgradient,bertsimas2021sparse} for large-scale experiments. The latter is able to perform convex regression on $n=10^5, d=10^2$ in hours on a dedicated machine. The approach therein is based on cutting-plane methods, which gradually increase the number of constraints.
Other recent efforts reduce the cost of the QP~\eqref{eq.cvx.reg} itself.
\cite{siahkamari2022faster} propose a two-block ADMM scheme whose updates
are available in closed form and can run on GPUs, with an overall complexity
of order $O(n^3 d^{1.5}/\epsilon + n^2 d^{2.5}/\epsilon + n d^3/\epsilon)$
for Lipschitz convex regression.
\cite{senapati2026convex} instead keep, for each sample, only the
supporting-hyperplane constraints of its $K$ nearest neighbours, and show
that, for $d>4$, a suitable choice of $K_n$ preserves the
$\widetilde O(n^{-2/d})$ risk of the full least-squares estimator, for both
general and strongly convex targets.
Both approaches still return a max-affine, hence non-differentiable,
estimator. Their cost also remains superlinear in $n$: the ADMM rate is cubic
in $n$, and the neighbourhood sizes required by \cite{senapati2026convex}
grow almost linearly with $n$ when $d$ is large (e.g.,
$K_n = \widetilde O(n^{2(d-1)/(2d-1)})$), so the number of retained
constraints approaches $O(n^2)$. For these reasons, we do not include them
in our numerical comparison, which targets smooth estimators at
$n \sim 10^6$. 

From a statistical standpoint, the least-squares estimator~(\ref{eq:estimator:cpwl}) is well understood. In particular, \cite{kur2024convex} show that, for $d\geq 5$ and natural classes of bounded or Lipschitz convex functions, its risk is of order $n^{-2/d}$ (up to logarithmic factors), whereas the minimax rate is $n^{-4/(d+4)}$. Hence, besides its computational cost, the least-squares estimator is not rate-optimal in moderate and high dimensions, which further motivates regularized or parametric alternatives such as the ones studied in this paper.

{\bf Smooth convex regression.} To ensure that the estimator $\hat f(x)$ is smooth, one has to change the problem formulation\footnote{Approaches based on post-smoothing have been proposed, but not satisfactory in general~\citep{Mazumder2019}.} by introducing smooth convex constraints. Smooth strongly convex regression \citep{simonetto2021smooth,paty2020regularity} aims at learning a function $f: \mathbb{R}^d \to \mathbb{R}$ that is both $L$-smooth and $\mu$-strongly convex from noisy observations $\{(x_i, y_i)\}_{i=1}^n$. According to the $\mathcal{F}_{\mu,L}$-interpolation theory developed by~\cite{taylor2017smooth}, a dataset $\{(x_i, g_i, f_i)\}_{i=1}^n$ is interpolable by a function in $\mathcal{F}_{\mu,L}$ if and only if, for all $i,j \in \{1,\dots,n\}$, the following inequalities hold:
\begin{equation}
\begin{aligned}
&f_i - f_j - \langle g_j, x_i - x_j \rangle \\
&\quad\ge \frac{1}{2(1-\mu/L)}
\Bigg[\frac{1}{L}\|g_i-g_j\|^2+\mu\|x_i-x_j\|^2 \\
&\hspace{35mm}-\frac{2\mu}{L}\langle g_j-g_i,x_j-x_i\rangle\Bigg].
\end{aligned}
\label{eq:smooth}
\end{equation}

Based on this interpolability condition, the smooth strongly convex regression problem can be formulated as a quadratic program with quadratic constraints (QCQP):
\begin{equation}\label{eq:smoothcr}
\begin{aligned}
\{f^*_i, g^*_i\} = \arg\min_{\{f_i, g_i\}} \quad & \sum_{i=1}^n (y_i - f_i)^2 \\
\text{s.t.} \quad & \text{$\mathcal F_{\mu,L}$-interpolation constraints } \forall i,j.
\end{aligned}
\end{equation}
Once an interpolable solution $\{f_i^*, g_i^*\}$ is obtained, a valid estimator for $\hat f(x)$ can be constructed as:
\begin{equation}\label{eq:estimator:pwq}
\begin{aligned}
\hat f(x)
&=
\left[
\operatorname{conv}
\left(\min_{1\leq i\leq n}p_i\right)
\right](x)
+\frac{\mu}{2}\|x\|^2, \\
\text{where} \quad
p_i(x) &= \frac{L-\mu}{2} \|x-x_i\|^2 + (g_i^* - \mu x_i)^\top x - g_i^{*\top} x_i + f_i^* + \frac{\mu}{2} \|x_i\|^2.
\end{aligned}
\end{equation}
Here, $\operatorname{conv}(h)$ denotes the convex envelope
of $h$, defined as the pointwise supremum of its convex minorants. This formulation ensures that $\hat f(x)$ is smooth and strongly convex while optimally fitting the observed data. However, one can see immediately that to determine the estimator $\hat f(x)$, one has to solve a QCQP in $O(n^2)$ constraints (which is typically harder than a QP), and once $\{f_i^*, g_i^*\}$ are obtained, one has still to perform quite heavy computations to determine the convex hull (polynomial complexity, but still difficult in high dimension~\citep{zhuang2025polynomial}). Note that this is only due to $L$ and not $\mu$ (putting $\mu=0$ would not change the analysis). This is a clear bottleneck. Operator-splitting solvers have been proposed for this class of problems: \cite{bastianello2022opreg} solve a closely related operator regression problem with a Peaceman--Rachford (ADMM-type) scheme that exploits closed-form solutions of small pairwise QCQPs. Since such schemes still operate on the pairwise interpolation constraints, their cost grows quadratically with $n$, and they do not remove the scalability bottleneck in the regimes considered here.

{\bf Gaussian processes, kernel and polynomial methods.} To overcome the computational requirements, we may relax the convexity constraints at every point and interpret the unknown function as either a sample path of a Gaussian process (GP), or coming from a kernel representation. In the former case,~\cite{Wang2016} describes a way to constrain the GP on a discrete subset of the whole domain to be convex there. Typically, one constrains the Hessian of the GP in a small number of points by generating and truncating a Gaussian distribution, from where the sample path is drawn. If this is reasonable in one dimension, it becomes very hard to achieve in higher dimensions. In addition, the estimator is only ``practically'' convex. 

Kernel methods, as presented in~\cite{aubin2022handling,muzellec2021learning}, offer an alternative approach. Given training samples
$\{(x_i,y_i)\}_{i=1}^n$, the estimator is searched in the Reproducing Kernel Hilbert Space (RKHS) and obtained via a constrained kernel ridge regression problem. The infinite dimensional constraints on the Hessian of $f$, are then imposed at selected discrete points. The constraints can be imposed either in an inequality form (sometimes with a suitable tightening to impose convexity everywhere~\citep{aubin2022handling}), or by imposing that the Hessian at selected points is a kernel sum-of-squares~\citep{muzellec2021learning}. In both approaches, representer theorems are offered to turn the infinite dimensional problem into a finite large-scale semidefinite program, which however does not scale well.
In a similar spirit, \cite{curmei2025shape} fit polynomial regressors whose
shape constraints (e.g., convexity) are certified on a box through
sum-of-squares conditions, which yields smooth estimators with guaranteed
convexity on that box, computed by semidefinite programming. The size of the
underlying semidefinite programs grows combinatorially with the polynomial
degree and the input dimension, which makes this approach impractical in
the regimes considered here ($d = 50$--$100$), and we therefore do not
pursue it further.  

An immediate kernel-based variant would be to directly apply a kernel parametrization to Problem~\ref{eq.cvx.reg}, which, however, inherits the computational overhead of the QP program (see Appendix~\ref{app.1} for further details). 

{\bf Input Convex Neural Networks.} An Input Convex Neural Network \citep{pmlr-v70-amos17b} is a special neural network that learns a function $f_\phi : \mathbb{R}^d \to \mathbb{R}$ that is guaranteed to be convex in its input. If we denote with $\phi_k$ the activation function at layer $k$, $W_{k}^p$ as the weights associated to variable $p$ at layer $k$, and as $b_k$ the bias, we can write the ICNN as,
\begin{align}
    z_{k+1} &= \phi_k (W_k^z z_k + W_k^x x + b_k), \qquad k = 0, \ldots, K-1, \label{eq:z_propagation} \\
    f_\phi(x) &= W_K^z z_K + W_K^x x + b_K. \label{eq:f_phi}
\end{align}
Convexity is then enforced by requiring that $W_0^z = 0, W_k^z \ge 0 \text{ elementwise}$ for all $k>0$ and that each activation $\phi_k$ is convex and non-decreasing\footnote{It is a standard exercise in convex analysis to prove that $f_{\phi}(x)$ is convex in $x$~\citep{BV2004}.}. The design enforces input convexity through a structured set of layers. The training is then performed by optimally finding the weights $\{W_k^z \ge 0, W_k^x\}_{k=0, \ldots, K}$ that explain best the data points $\{x_i, y_i\}_{i=1, \ldots, n}$, which is a simply constrained nonconvex training problem, easily handled by most of deep learning software. 







ICNNs have been widely used since their inception in a variety of applications~\citep{bunning2021input,makkuva2020optimal,chen2020data,tan2023data,goujon2023neural,sivaprasad2021curious}  (to cite a few), e.g., as regularizers in inverse problems. They seem to scale well with the number of data points and dimension, as well as provide reasonable test errors, even though a thorough analysis is missing. They also appear (curiously) to self-regularize and avoid overfitting in tasks beyond convexity~\citep{sivaprasad2021curious}. General universal approximation bound results are known~\citep{chen2018optimal,geuken2025input} under Lipschitz and compact conditions. 

The traditional approach typically employs ReLU activation functions. However, this results in an $f_\phi(x)$ that is not differentiable. Some recent works have started to propose the use of Softplus to retrieve a smooth function $f_\phi(x)$, but with limited analysis~\citep{cheng2024input}. An earlier smooth convex architecture is the log-sum-exp network of
\cite{calafiore2020logsumexp}: a single hidden layer with exponential
activations followed by a logarithm, i.e., a temperature-smoothed
max-affine function, which is shown to be a universal smooth approximator
of convex functions. Such networks can be seen as a shallow special case of
the smooth convex architectures studied here, with smoothness controlled by
the temperature parameter. Our analysis instead addresses deep ICNNs with
general smooth activations (Section~\ref{sec:smoothness}) and curvature-augmented layers
(Section~\ref{sec:ca-icnn}). From the theory standpoint, the work of~\cite{chen2025neural1} begins an investigation of the test error properties of ICNN when the training error is zero. 

The very recent work of~\cite{liu2026socicnn} provides a thorough analysis of the expressiveness of ICNN with ReLU activation functions. It shows that such networks are linear program value functions and they represent convex piecewise-linear functions. They further extend this framework to capture quadratic and conic geometries by incorporating convex quadratic terms and second order cone primitives into the network architecture (in fact, as regularizers). The resulting ICNN is called SOC-ICNN.

Alternative convexity-preserving architectures have also been proposed:
GroupMax networks~\citep{warin2024groupmax}, which build convex functions
as nested maxima of affine cuts and come with a universal approximation
theorem, and ICKAN~\citep{deschatre2026input}, an input-convex variant of
Kolmogorov--Arnold networks. Like ReLU-ICNNs, GroupMax networks produce
piecewise-affine, hence non-differentiable, functions, and therefore do not
directly address the smooth setting considered in this paper. 

\subsection{Contributions}

In this paper, we investigate smooth input convex neural networks
(ICNNs) for scalable convex regression through theoretical analysis,
architecture design and numerical evaluation.

From a theoretical standpoint, we first connect the classical convex
least-squares estimation with ReLU-ICNN representations. Building
on the constructive representation of max-affine functions
by ReLU-ICNNs~\citep{chen2018optimal}, we show that the max-affine
extension associated with an optimal solution of the convex
least-squares problem admits an exact ReLU-ICNN representation.
We then identify convex, nondecreasing activation functions that
yield smooth ICNNs and derive explicit upper bounds on the
Lipschitz constants of the network output and its gradient.
Finally, under the assumption that the deviation between the estimator and the target function at the training input points satisfies a uniform bound, we establish a deterministic pointwise interpolation error bound within the convex hull of the training inputs.

From a methodological standpoint, we introduce curvature-augmented
ICNNs (CA-ICNNs), which incorporate convex feature maps into the
hidden and output layers through nonnegative weights. We establish
sufficient conditions under which the resulting networks preserve
input convexity. With suitable feature maps and activations,
the general CA-ICNN framework includes the output-level quadratic
and conic augmentation used in SOC-ICNNs~\citep{liu2026socicnn}
as a special case. We further introduce a row-normalized
instantiation, RoNCA-ICNN, based on shared and learnable rank-one
quadratic features that explicitly encode curvature directions.

Experimentally, we compare smooth ICNNs and their curvature-augmented
variants with unconstrained neural networks and nonparametric
convex regression methods, including sparse nonsmooth convex
regression, smooth convex regression, as well as constrained kernel methods. The experiments examine
predictive accuracy, robustness to noise, and computational cost
across varying sample sizes and input dimensions. Furthermore, experiments involving up to $n = 10^6$ training samples in dimension $d=10^2$ illustrate the applicability of the proposed architectures to large scale convex regression problems.

Additionally, we apply smooth ICNNs to color transfer, where the ICNN formulation reduces
total computation time relative to the SSNB baseline~\citep{paty2020regularity} in the
reported experiments and provides a learned gradient map that
can be evaluated directly at new colors without a separate
out-of-sample optimization problem.

Finally, we provide two auxiliary methodological developments:
we adapt the cutting-plane strategy used in sparse convex
regression~\citep{bertsimas2021sparse} to the smooth strongly convex
setting, and we discuss a kernel-based variant of the convex
regression formulation~\ref{eq.cvx.reg}.

\section{Theoretical guarantees}

We now turn to the analysis of ICNNs from a theoretical standpoint. We will first look at the expressive power of ReLU-ICNNs to represent convex piecewise-linear functions, and hence the least-squares estimator~\eqref{eq:estimator:cpwl}, providing a different take from~\cite{liu2026socicnn}. Then we will turn our attention to the property of smoothness of the output by properly selecting activation functions that are differentiable and smooth. This extends a preliminary analysis presented in~\cite{cheng2024input}. Finally, we derive a deterministic bound on the error of smooth ICNNs away from the training points, given a uniform bound on their error at those points. This complements the analysis recently presented in~\cite{chen2025neural1}.



\subsection{Representation}

We look at ReLU-ICNN and prove that given a sufficient number of layers, neurons, and width, they can represent exactly the least-squares estimator~\eqref{eq:estimator:cpwl} of convex regression. This result shows that ReLU-ICNNs are in principle not less expressive than this estimator.

\begin{definition}[CPWL function]
\label{def:cpwl}
A function $g_q:\mathbb{R}^d\to\mathbb{R}$ is \emph{convex piecewise linear with
$q$ pieces} if there exist $(s_i,t_i)\in\mathbb{R}^d\times\mathbb{R}$,
$i=1,\dots,q$, such that
\begin{equation}
g_q(x) \;=\; \max_{1\le i\le q} \{\ell_i(x)\},
\qquad \ell_i(x) \;:=\; s_i^{\top}x + t_i.
\label{eq:cpwl}
\end{equation}
\end{definition}

\begin{theorem}[Exact ICNN representation of CPWL functions]
\label{thm:cpwl-icnn}
Let $g_q:\mathbb{R}^d\to\mathbb{R}$ be a CPWL function with $q\ge 1$ pieces, as
in \eqref{eq:cpwl}. Then there exists a $q$-layer ICNN with $\mathrm{ReLU}$ activations
and hidden width $1$ in every hidden layer, such that
\[
f_\phi(x) \;=\; g_q(x) \qquad \text{for all } x\in\mathbb{R}^d.
\]
\end{theorem}

\begin{proof}
The case $q=1$ is immediate: a one-layer ICNN with parameters
$W_0^{(x)}=s_1^{\top}$ and $b_0=t_1$ gives
$f_\theta(x)=s_1^{\top}x+t_1=\ell_1=g_1$. We assume $q\ge 2$ in the following.

With $z_0:=0$, we define
\begin{align}
z_i &\;=\; \mathrm{ReLU}\!\bigl(z_{i-1} + (s_i-s_{i+1})^{\top}x + (t_i-t_{i+1})\bigr),
&& i=1,\dots,q-1, \label{eq:hidden}\\
z_q &\;=\; z_{q-1} + s_q^{\top}x + t_q, \label{eq:output}
\end{align}
and set $f_\theta(x):=z_q$. The hidden-to-hidden weight in
\eqref{eq:hidden}--\eqref{eq:output} equals $1\ge 0$ at each layer, $\mathrm{ReLU}$
is convex and non-decreasing. Hence $f_\phi$ is a $q$-layer ICNN.

We prove by induction on $k$ that
\begin{equation}
z_{k}(x) + \ell_{k+1}(x) \;=\; g_{k+1}(x), \qquad k=0,\dots,q-1.
\label{eq:invariant}
\end{equation}

\emph{Base case ($k=0$).}
Since $z_0=0$, we have $z_0+\ell_1=\ell_1=g_1$.

\emph{Inductive step.}
Suppose \eqref{eq:invariant} holds for some $0 \le k \le q-2$, i.e.,
$z_k+\ell_{k+1}=g_{k+1}$. By \eqref{eq:hidden},
\[
z_{k+1}
\;=\; \mathrm{ReLU}\!\bigl(z_k+(s_{k+1}-s_{k+2})^{\top}x+(t_{k+1}-t_{k+2})\bigr)
\;=\; \mathrm{ReLU}\!\bigl(z_k+\ell_{k+1}-\ell_{k+2}\bigr).
\]
Substituting the inductive hypothesis $z_k+\ell_{k+1}=g_{k+1}$ gives
$z_{k+1}=\mathrm{ReLU}(g_{k+1}-\ell_{k+2})$. Applying the identity
$\max(a,b)=b+\mathrm{ReLU}(a-b)$ with $a=g_{k+1}$ and $b=\ell_{k+2}$,
\[
z_{k+1}+\ell_{k+2}
\;=\; \ell_{k+2}+\mathrm{ReLU}(g_{k+1}-\ell_{k+2})
\;=\; \max(g_{k+1},\ell_{k+2})
\;=\; g_{k+2},
\]
which establishes \eqref{eq:invariant} for index $k+1$.

We set $k=q-1$ in \eqref{eq:invariant}, which yields $z_{q-1}+\ell_q=g_q$.
Combining with \eqref{eq:output},
\[
f_\phi(x) \;=\; z_q \;=\; z_{q-1}+s_q^{\top}x+t_q
                       \;=\; z_{q-1}+\ell_q(x) \;=\; g_q(x),
\]
for every $x\in\mathbb{R}^d$.
\end{proof}

The result constructively shows that any CPWL function can be represented by a ReLU-ICNN. We further know that the least-squares estimator~\eqref{eq:estimator:cpwl} is a CPWL function, and that ReLU-ICNNs are convex CPWL functions. As such, ReLU-ICNNs with sufficient depth can represent the least-squares estimator. 

This equivalence shows that, when network depth is allowed to scale with the number of active affine pieces, ReLU-ICNNs can exactly represent the classical convex least-squares estimator, although this does not imply that nonconvex training recovers the estimator. This also highlights a fundamental limitation of ReLU-ICNNs for the setting considered in this paper. Although they are sufficiently expressive to reproduce the classical convex least-squares estimator exactly, the resulting functions are piecewise linear and hence generally nondifferentiable. This motivates our study of smooth ICNNs architectures and of the approximation, smoothness, and statistical properties that arise when ReLU is replaced by smooth convex and non-decreasing activation functions.

\subsection{Smoothness}\label{sec:smoothness}

We look now to extend the ReLU-ICNN architecture to capture smooth functions. A convex function is smooth if it is differentiable and its gradient is Lipschitz continuous. An ICNN with ReLU activation function is non-differentiable and therefore nonsmooth. Let us start by analyzing the case of Softplus activation functions and then extend it to other activation functions. 

\begin{theorem}[Smoothness of Softplus ICNN]\label{th:2} Consider an ICNN with $K$ hidden layers and Softplus activation function. Define $w_z = \max_k \| W_k^z \|$ and $w_x = \max_k \| W_k^x \|$, where $\|\cdot\|$
denotes the spectral norm. Then, the function $f_{\phi}(x)$ is Lipschitz with constant
\begin{align}
L_1^{(K)}
=
\begin{cases}
    \displaystyle
    w_x \frac{1-w_z^{K+1}}{1-w_z},
    & w_z\neq 1, \\[0.8em]
    w_x(K+1),
    & w_z=1.
\end{cases}
\end{align}
and its gradient is also Lipschitz, with constant
\begin{align}
L_2^{(K)}
=
\begin{cases}
    \displaystyle
    \frac{w_z w_x^2}{4}
    \left(\frac{1-w_z^K}{1-w_z}\right)^3,
    & w_z\neq 1, \\[1em]
    \displaystyle
    \frac{w_x^2 K^3}{4},
    & w_z=1.
\end{cases}
\end{align}
\end{theorem}

\begin{proof}
The proof is standard. One considers that each layer is Lipschitz continuous and smooth and then applies a recursion on all the layers. Our proof is a generalization and specification to our setting of the proof in~\cite[Proposition 3]{cheng2024input}. 

We consider a more general setting of an arbitrary twice differentiable activation function $\phi(x)$, whose gradient is bounded as $\|\nabla \phi(x)\| \leq \Lg$ and Hessian is bounded as $\|\nabla^2 \phi(x)\| \leq \Lh$. For Softplus, these values are $1$ and $1/4$, respectively. 

With this in place, $\phi_0(W_0^x x + b_0)$ has a bounded gradient as $\Lg w_x$, and a bounded Hessian as $\Lh w_x^2$. Suppose now that $\phi_k$ has a bounded gradient as $L_1^k$ and a bounded Hessian as $L_2^k$, then, 
\begin{eqnarray*}
\|\nabla \phi_{k+1}(W_{k+1}^z \phi_k(\cdot) + W_{k+1}^x x + b_{k+1})\| &\leq& \Lg \| W_{k+1}^z \nabla \phi_k(\cdot) + W_{k+1}^x \| \\ &\leq& \Lg L_1^k w_z + \Lg w_x. 
\end{eqnarray*}
Now we can do the inductive step by setting
$L_1^0=\Lg w_x$ and
$L_1^{k+1}=\Lg(L_1^k w_z+w_x)$:
\begin{eqnarray*}
\|\nabla \phi_{K-1}(x)\|
&\leq& L_1^{K-1}\\
&=& w_x \sum_{i=0}^{K-1} \Lg^{i+1} w_z^i.
\end{eqnarray*}
The first claim then follows by adding the last layer and considering the sum of geometric series for $\Lg =1$. 

Now we bound the Hessian by bounding the Lipschitz difference,
$$
\|\nabla \phi_{k+1}(W_{k+1}^z \phi_k(\cdot) + W_{k+1}^x x + b_{k+1}) - \nabla \phi_{k+1}(W_{k+1}^z \phi_k(\cdot') + W_{k+1}^x x' + b_{k+1})\|. 
$$
Let $r(\cdot) = \nabla \phi_{k+1}(\cdot)$ and $q(\cdot) = W_{k+1}^z \nabla \phi_k(\cdot) + W_{k+1}^x$. Then, the difference of gradients reads, 
\begin{eqnarray*}
\|r(\cdot)q(\cdot) - r(\cdot')q(\cdot')\| &\leq& \|r(\cdot)- r(\cdot')\| \|q(\cdot)\| +  \|r(\cdot')\|\|q(\cdot)- q(\cdot')\| \\&\leq& \Lh (w_z L_1^k + w_x)\|W_{k+1}^z \phi_k(\cdot) + W_{k+1}^x x \\ && \hskip1.5cm - W_{k+1}^z \phi_k(\cdot') - W_{k+1}^x x'\| + \Lg L_2^k w_z \|x-x'\| \\ &\leq& [\Lh (w_z L_1^k + w_x)(w_z L_1^k + w_x) + \Lg L_2^k w_z] \|x-x'\|,
\end{eqnarray*}
implying an Hessian bounded as $\Lh (w_z L_1^k + w_x)^2 + \Lg L_2^k w_z$. Doing the inductive steps on $L_2^k$:
\begin{eqnarray*}
&&\Lh (w_z L_1^k + w_x)^2 + \Lg L_2^k w_z \\ &&\leq  \Lh (w_z L_1^k + w_x)^2 + \Lg (\Lh (w_z L_1^{k-1} + w_x)^2 + \Lg L_2^{k-1} w_z ) w_z .
\end{eqnarray*}
Simplifying for the Softplus case with $\Lh<\Lg=1$,
using $L_1^{k+1}=w_zL_1^k+w_x$,
and noticing that $L_1^k\geq L_1^{k-1}$,
\begin{align*}
L_2^{K-1}
&\leq \frac{1}{4}(L_1^{K-1})^2
+ w_z L_2^{K-2} \\
&\leq \frac{1}{4}\sum_{k=0}^{K-1}
w_z^k(L_1^{K-1-k})^2 \\
&\leq \frac{1}{4}(L_1^{K-1})^2
\sum_{k=0}^{K-1} w_z^k \\
&=
\begin{cases}
    \displaystyle
    \frac{w_x^2}{4}
    \left(\frac{1-w_z^K}{1-w_z}\right)^3,
    & w_z\ne 1, \\[0.8em]
    \displaystyle
    \frac{w_x^2 K^3}{4},
    & w_z=1.
\end{cases}
\end{align*}
We can then add the last layer, which is affine and satisfies
$\|\nabla^2 f_\phi(x)\|\leq w_z L_2^{K-1}$,
from which the claim follows.
\end{proof}

The proof is constructive and allows us to extend the analysis to any activation function that is Lipschitz and smooth (by inserting the proper values for $\Lg$ and $\Lh$). In particular, we report in Table~\ref{tab:convex_activation_summary}, a summary of potential activation functions that render $f_{\phi}(x)$ convex and smooth. The proof does not give tight bounds, but this is not overly important, since specifying upper limits on the smoothness constant in the training phase would be hard. However, since the expression of $L_2^{(K)}$ increases with $w_x$ and $w_z$, one could think of a Tikhonov regularization on them to tune smoothness versus training error.

\begin{table}[htbp]
\centering
\caption{Examples of convex and non-decreasing activation functions with bounded derivatives and Hessians.}
\label{tab:convex_activation_summary}
\renewcommand{\arraystretch}{1.35}
\scriptsize
\begin{adjustbox}{max width=\linewidth}
\begin{tabular}{p{3.2cm} p{4.75cm} p{1.7cm} p{1.7cm}}
\toprule
\textbf{Name} & \textbf{Function} & $\Lg$ & $\Lh$ \\
\midrule

Softplus & $\phi(x)=\log(1+e^{x})$ 
& $1$ & $1/4$  \\

LogSumExp & $\phi(x)=\log(1+e^{x}+e^{2x})$
& $2$ & $2/3$ \\

Quadratic Softplus & $\phi(x)=\tfrac12 \log(1+e^{2x})$
& $1$ & $1/2$  \\



Smoothed ReLU & $\phi(x)=\tfrac{1}{2}(x + \sqrt{x^{2}+\epsilon}), \epsilon>0$
& $1$ & $1/(2\sqrt{\epsilon})$  \\


\bottomrule
\end{tabular}
\end{adjustbox}
\end{table}

\subsection{Error bound away from the training points}

We now turn to test error properties of a smooth $f_{\phi}(x)$, once the training error is specified. 
We will assume that on the training points the following holds.

\begin{assumption}\label{as.1}
Let $\mathcal{I} = \{x_1, \ldots, x_n\}$ the set of training points. The training error is bounded as 
$
\max_{i} |f_{\phi}(x_i) - f(x_i)| \leq \varepsilon.
$
\end{assumption}

Under this assumption, determining the worst-case testing error becomes a functional reasoning: how much can two functions belonging to the same class be different, if they are at most $\varepsilon$-distant on the training set? This question further simplifies on the set of smooth convex function.  

\begin{definition}[Supporting set and diameter]
\label{def:supporting-set}
For any $x \in \operatorname{conv}(\mathcal{I})$, let 
$S(x) = \{x_1,\dots,x_p\} \subseteq \mathcal{I}$ be a \emph{supporting set} (a set of affinely independent points forming a simplex) such that $x \in \operatorname{conv}(S(x))$, with $p \le d+1$. 
We write $x = \sum_{i=1}^p \lambda_i x_i$ with $\lambda_i \ge 0$ and $\sum_{i=1}^p \lambda_i = 1$.
The \emph{diameter} of $S(x)$ is defined as
\[
D := \operatorname{diam}(S(x)), \quad \text{where } \operatorname{diam}(S(x)) := \max_{x_i, x_j \in S(x)} \|x_i - x_j\|.
\]
\end{definition}

\begin{theorem}[Interpolation error bound]\label{thm:test-error}
Let $f_{\phi}(x)$ be a convex ICNN that is $\beta_1$-smooth, trained to estimate a convex target function $f(x)$ that is $\beta_2$-smooth. Set $L = \max\{\beta_1, \beta_2\}$. Let Assumption~\ref{as.1} hold. For any $x \in \operatorname{conv}(\mathcal{I})$ and any supporting set $S(x)$ with diameter $D$, the error is bounded as
$$
|f_{\phi}(x) - f(x)| \leq \frac{L}{2}D^2 + \varepsilon.
$$
\end{theorem}

\begin{proof}
Let $v_{1}$ and $v_2$ be convex and $L$-smooth and satisfying Assumption~\ref{as.1} (the absolute value in the assumption makes the role of the two functions interchangeable). Since $v_1$ is convex, by Jensen's inequality we have that,
\begin{equation}
v_1(x) \le \sum_{i=1}^p \lambda_i v_1(x_i)
           = \sum_{i=1}^p \lambda_i v_2(x_i) + \sum_{i=1}^p \lambda_i (v_1(x_i)-v_2(x_i)) \leq \sum_{i=1}^p \lambda_i v_2(x_i) + \varepsilon.
\label{eq:convexity_hatv}
\end{equation}
For each $x_i \in S(x)$, by $L$-smoothness of $v_2$,
$
v_2(x_i) \le v_2(x) + \nabla v_2(x)^\top (x_i - x)
+ \frac{L}{2}\|x_i - x\|^2 .
$
Taking a convex combination with weights $\lambda_i$ and using
$\sum_{i=1}^p \lambda_i (x_i - x) = 0$, we obtain
\begin{equation}
\sum_{i=1}^p \lambda_i v_2(x_i)
\le v_2(x) + \frac{L}{2} \sum_{i=1}^p \lambda_i \|x_i - x\|^2 .
\label{eq:smoothness_bound}
\end{equation}
Combining \eqref{eq:convexity_hatv} and \eqref{eq:smoothness_bound} yields
\[
v_1(x) - v_2(x)
\le \frac{L}{2} \sum_{i=1}^p \lambda_i \|x_i - x\|^2 + \varepsilon .
\]
Finally, since $\|x_i - x\| \le \operatorname{diam}(S(x)) = D$ for all $i$,
\[
v_1(x) - v_2(x) \le \frac{L}{2} D^2 + \varepsilon.
\]
Taking alternatively $f_{\phi}(x) = v_1(x), f(x) = v_2(x)$ and then $f_{\phi}(x) = v_2(x), f(x) = v_1(x)$, the claim is proven. 
\end{proof}

Since the bound holds for any supporting set, it can be minimized over $S(x)$. On a uniform grid of points, to obtain $D \leq e$, we would need $\sim (1/e)^d$ points, so that the first term scales as $n^{-2/d}$.
Theorem~\ref{thm:test-error} should, however, be read as a deterministic interpolation (stability) bound rather than as a statistical rate, for two reasons. First, Assumption~\ref{as.1} is stated with respect to the noiseless values $f(x_i)$, which are not observed. Bounding $\varepsilon$ through the training residuals $|f_\phi(x_i)-y_i|$ introduces the term $\max_i|\epsilon_i|$, which is of order $\sigma\sqrt{2\log n}$ for Gaussian noise and does not vanish as $n$ grows; controlling $\varepsilon$ itself is a statistical question that the theorem does not address. Second, the bound holds only inside $\operatorname{conv}(\mathcal{I})$; for points sampled in a high-dimensional box, the convex hull of the sample covers only a small fraction of the domain unless $n$ grows exponentially with $d$. Deriving statistical rates for smooth ICNN estimators, to be compared with those of the least-squares estimator recalled in Section~\ref{sec:related}, is left for future work.

\bigskip

We have seen that ReLU-ICNNs can be constructed to represent the least-squares estimator~\eqref{eq:estimator:cpwl} of convex regression. In general, it is not trivial to derive a similar result for Softplus or smooth ICNNs with respect to the smooth estimator~\eqref{eq:estimator:pwq}. One can naturally argue that, under standard conditions, convex functions can be approximated arbitrarily well by convex piecewise-affine functions, and convex piecewise-affine functions can be represented by ReLU ICNNs. Moreover, Softplus can approximate the ReLU activation arbitrarily well. Consequently, the approximation capabilities of ReLU ICNNs can, in an appropriate sense, be transferred to smooth ICNNs up to an arbitrarily small approximation error. However, this may come at a high complexity cost (e.g., to represent a smooth convex function, a convex piecewise-affine function with many pieces may be needed). In order to practically enlarge the functional space of smooth ICNNs, we introduce next a curvature-augmented variant.

\section{Curvature-augmented (CA) ICNN}\label{sec:ca-icnn}

We now introduce a new ICNN architecture that incorporates curvature information embedded in it. In particular, we add in each layer of the standard ICNN a convex feature map $g:\mathbb{R}^d\to\mathbb{R}^m$,
$g(x)=(g_1(x),\ldots,g_m(x))^\top$, where each $g_i(x)$ is convex. 

\begin{theorem}[Convexity of the curvature-augmented (CA) ICNN]
\label{thm:convexity}
Consider the network
\begin{align}
    z_1(x)
    &= \phi(U_0x+V_0g(x)+b_0),\\
    z_{k+1}(x)
    &= \phi(W_kz_k(x)+U_kx+V_kg(x)+b_k),
    \quad k=1,\ldots,K-1,\\
    f_{\phi,g}(x)
    &= W_Kz_K(x)+U_Kx+V_Kg(x)+b_K,
\end{align}
where $g:\mathbb{R}^d\to\mathbb{R}^m$ is a feature map,
$z_k(x)\in\mathbb{R}^{d_k}$, and
$f_{\phi,g}:\mathbb{R}^d\to\mathbb{R}$.

Assume that
\begin{enumerate}
    \item $\phi$ is convex and nondecreasing;
    \item $W_k\geq 0$ elementwise for $k=1,\ldots,K$;
    \item $V_k\geq 0$ elementwise for $k=0,\ldots,K$;
    \item each component $g_j$ is convex.
\end{enumerate}
Then every component of $z_k(x)$ is convex in $x$
for $k=1,\ldots,K$, and the scalar output
$f_{\phi,g}(x)$ is convex in $x$.
\end{theorem}

\begin{proof}
The result follows by induction using two standard
facts from convex analysis: (i) nonnegative linear
combinations of convex functions are convex, and
(ii) the composition of a convex nondecreasing
function with a convex function is convex.

Since $V_0\geq 0$, each component of
$U_0x+V_0g(x)+b_0$ is convex, and hence $z_1(x)$
is componentwise convex.

Assume that $z_k(x)$ is componentwise convex.
Since $W_k,V_k\geq 0$,
\[
    W_kz_k(x)+U_kx+V_kg(x)+b_k
\]
is componentwise convex, being the sum of convex
terms and an affine term. Applying $\phi$ preserves
convexity in each component of $z_{k+1}(x)$.

The output layer is a nonnegative linear combination
of the convex components of $z_K(x)$ and $g(x)$
plus an affine function of $x$ and is therefore convex.
\end{proof}

The proof shows that the new ICNN $f_{\phi, g}(x)$ is convex and a generalization of a standard ICNN. It is important to note that each $g_i(x)$ can contain parameters that are learned at training time. In this respect, CA-ICNN is also a generalization of a SOC-ICNN, which uses a convex map only on the last layer (in fact, akin to a convex regularization) of the special type quadratic plus conic. 

It is easy to see that if the activation function $\phi$ is chosen to be a ReLU, then the resulting convex function is not differentiable. In the case of $\phi$ chosen to be Softplus and $g_i(x)$ chosen to be at least twice differentiable, then $f_{\phi, g}(x)$ can be differentiated twice and its gradient is Lipschitz on a compact support. The latter can be proven analogously to the proof of Theorem~\ref{th:2}. In general, we cannot ensure smoothness on the whole domain. 

In the following, we will focus on a special minimalist map $g(x)$ for simplicity of training and to capture curvature explicitly. We define the following convex feature map. 

\begin{definition}[Learnable row-normalized curvature features]
\label{def:curvature-features}
Let
\[
A=
\begin{bmatrix}
a_1^\top\\
\vdots\\
a_m^\top
\end{bmatrix}
\in\mathbb{R}^{m\times d}
\]
be a learnable matrix whose rows satisfy
$
\|a_\ell\|_2=1, \ell=1,\ldots,m.
$
We define the learnable curvature feature map
\[
g_A:\mathbb{R}^d\rightarrow\mathbb{R}^m,
\qquad
g_A(x)
=
(Ax)^{\odot 2}
=
\big(
(a_1^\top x)^2,\ldots,(a_m^\top x)^2
\big)^\top.
\]
The matrices $V_k$ multiplying $g_A(x)$ are learnable and constrained
to be element-wise nonnegative,
\[
V_k\geq 0.
\]
Thus, $A$ specifies a shared set of learnable curvature directions,
while $V_k$ controls their contributions at each layer through
nonnegative weights.
\end{definition}   

We can interpret each $g_A$ as a rank-one curvature regularization of an affine term, which favors curvature in a specific direction. We then call the resulting CA-ICNN $f_{\phi, g_A}$ as Row-normalized curvature-augmented ICNN, or RoNCA-ICNN. We notice that the row-normalization of $A$ removes the scaling ambiguity between the curvature directions and their weights in $V_k$, allowing $A$ to primarily encode directional information. During training, row normalization and the nonnegative reparameterizations of $W_k$ and $V_k$ are applied at each forward pass to preserve the convexity constraints. We report in Algorithm~\ref{alg:RoNCA-ICNN} in Appendix~\ref{app.ronca} the actual implementation of the training step.

\section{Numerical examples}


All experiments were conducted in Python on a workstation, equipped with two Intel Xeon E5-2695 v2 processors (2.40 GHz, 24 physical cores in total) and 125 GB of RAM.

We organize the numerical experiments into three parts, all aiming to evaluate the statistical behavior and practical utility of convexity-preserving neural network architectures. First, we compare ICNNs with standard MLPs on synthetic convex regression problems to examine the effect of enforcing convexity by design, with particular attention to predictive accuracy, robustness to noise, and curvature preservation. Second, we evaluate MLP, ICNN, SOC-ICNN, RoNCA-ICNN, sparse convex regression, a novel smooth convex regression with a cutting-plane method (see Appendix~\ref{app.cuttingplane}) and a novel convexity constrained Kernel regression (see Appendix~\ref{app.1}) on a common quadratic regression benchmark to compare their predictive performance and computational scalability. Finally, we consider color transfer as a practical application of the learned gradient map, where we compare the proposed ICNN-based approach with SSNB \citep{paty2020regularity} in terms of both computational efficiency and transport quality. 

\subsection{Comparison with standard neural networks}\label{sec:nn-comparison}
\label{comparison_icnn_mlp}
We now evaluate ICNNs against a standard MLP on two {synthetic} convex regression benchmarks, examining how varying levels of additive noise affect predictive accuracy and the fidelity of curvature estimates. The idea here is to judge the effect of constrained learning in ICNN and its effectiveness. 

%
Inputs are drawn uniformly from $[-2,2]^d$ and
corrupted with additive Gaussian noise $\varepsilon\sim\mathcal{N}(0,\sigma^2)$.
We vary the input dimension $d\in\{1,2,3,5,8,10\}$ and noise level
$\sigma\in\{0.1,0.2,0.3,0.5,0.8,1.0,5.0,10.0\}$. Each configuration uses 2{,}000 training and 500 test points.
%
We consider the target function as $f(x)=\sum_{i=1}^{d}f_i(x_i)$, where each
component combines a quadratic and a softplus term,
\begin{equation}
    \label{eq:fi_sum}
    f_i(x_i) = \tfrac{a}{2}(x_i-c)^2 + \log\!\left(1+e^{b(x_i-h)}\right),
    \quad (a,b,c,h)=(1.0,\;1.5,\;-0.5,\;0.5).
\end{equation}
Both models use a $[64,64]$ hidden architecture. (In Appendix \ref{graph:square_target}, we report the results for $f(x)=\|x\|^2$, which are qualitatively very similar).

\begin{figure}[!tbp]
  \centering
  \includegraphics[width=0.70\textwidth,trim=4bp 6bp 4bp 3bp,clip]{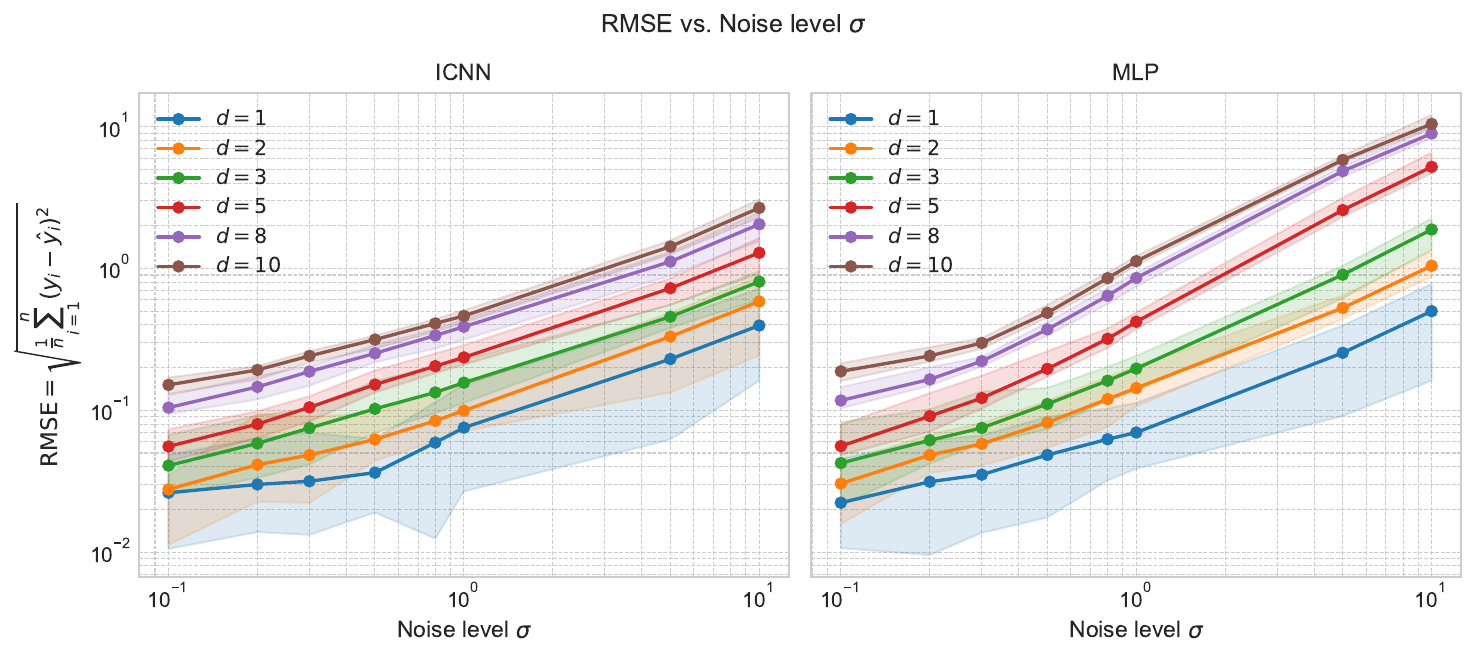}\\[2pt]
  \includegraphics[width=0.70\textwidth,trim=4bp 6bp 4bp 3bp,clip]{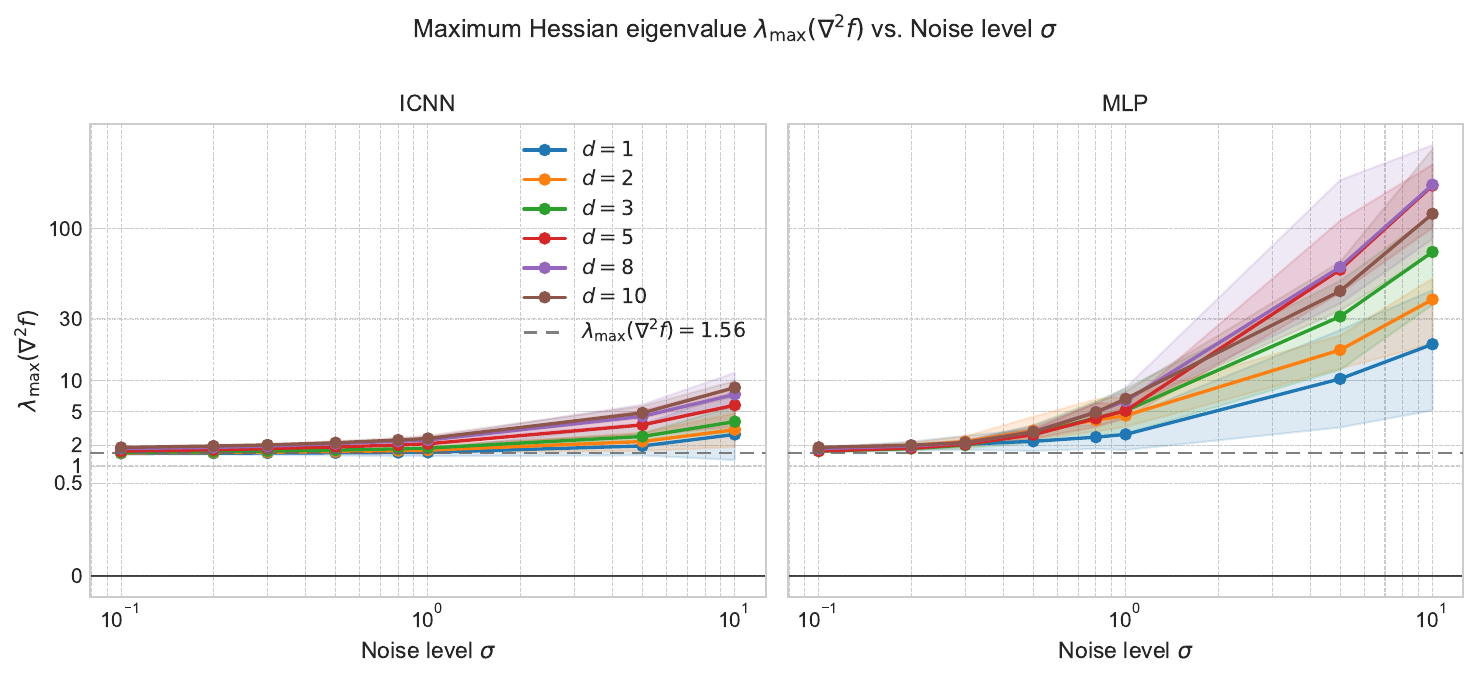}\\[2pt]
  \includegraphics[width=0.70\textwidth,trim=4bp 6bp 4bp 3bp,clip]{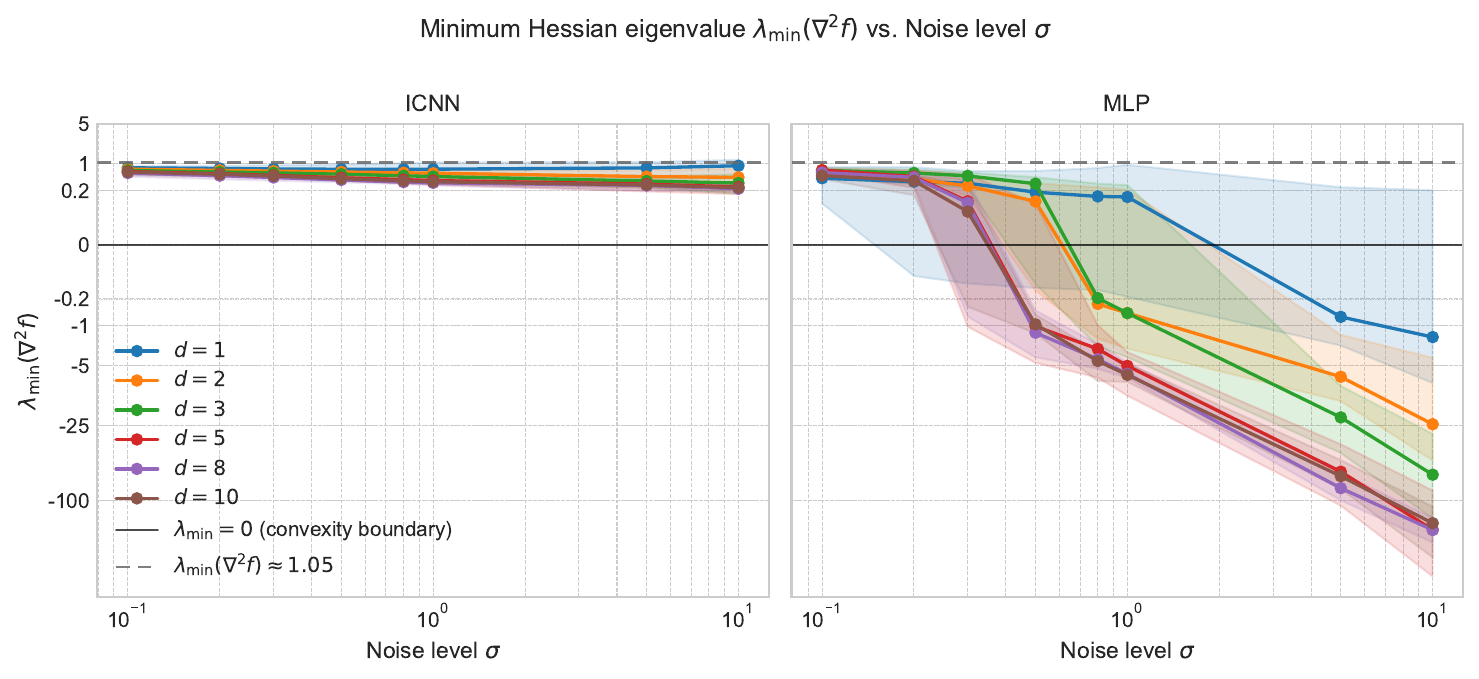}\\[2pt]
  \includegraphics[width=0.70\textwidth,trim=4bp 6bp 4bp 3bp,clip]{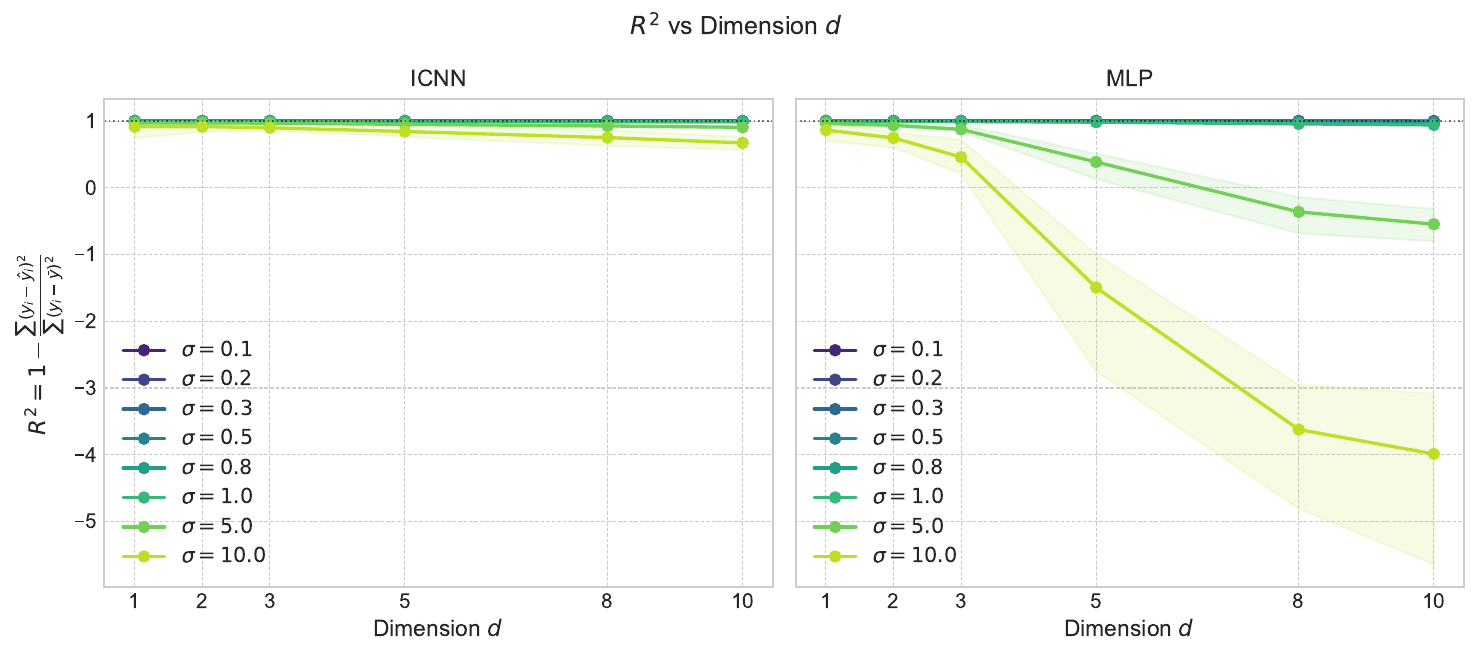}
  \caption{Performance comparison between ICNN and MLP under varying noise 
           levels $\sigma$ and dimensions $d$.}
  \label{fig:all-1}
\end{figure}

ICNN uses Softplus activations and MLP uses ReLU activations.
Both models are optimized with Adam ($\text{lr}=10^{-3}$, batch
size 32) for 1000 epochs using mean squared error loss, in
\texttt{float64} precision. Each $(d,\sigma)$ configuration is repeated
for $10$ independent seeds (42--51); we report the mean~$\pm$~std
(and min/max) of $R^2$ and RMSE on the test set.
To assess curvature faithfulness, we additionally compute the empirical
Hessian eigenvalue range $[\lambda_{\min}, \lambda_{\max}]$ over up to
$200$ randomly sampled test points via automatic differentiation.

In Figure~\ref{fig:all-1}, we observe the benefits of ICNN: they ensure convexity by design and they generalize better in noisy regimes and high dimensional spaces. 

\subsection{Detailed comparisons with other methods}

We now focus on a more detailed comparison with other methods, across different noise regimes. We compare 9 methods\footnote{We do not include the ADMM solver of \cite{siahkamari2022faster},
the $K$-nearest-neighbour relaxation of \cite{senapati2026convex}, the
sum-of-squares estimator of \cite{curmei2025shape}, or the log-sum-exp
networks of \cite{calafiore2020logsumexp}. The first two produce
non-smooth max-affine estimators with superlinear cost in $n$, the third
requires semidefinite programs whose size grows quickly with $d$, and the
fourth is a shallow instance of the smooth convex networks considered here.
A direct comparison is left for future work.} to approximate the convex target function $f(x)=\|x\|_2^2$, with $x\in[-2,2]^d$. These include five convex regression and kernel-based estimators: 
\begin{itemize}
\item Non-smooth convex regression, solving the estimation problem~\ref{eq.cvx.reg};
\item Sparse convex regression, which is the sparse algorithm proposed in~\cite{bertsimas2021sparse} to tackle non-smooth convex regression at scale;
\item Full smooth convex regression, solving the estimation problem~\ref{eq:smoothcr};
\item Smooth convex regression with cutting plane, our novel variant to the algorithm proposed in~\cite{bertsimas2021sparse} applied to solve problem~\ref{eq:smoothcr}, and reported in Appendix~\ref{app.cuttingplane};
\item Our novel constrained convex kernel estimator, reported in Appendix~\ref{app.1}.
\end{itemize}

We also consider four neural network architectures: MLP, ICNN with Softplus activation, SOC-ICNN, and the proposed RoNCA-ICNN (trained as in Appendix~\ref{app.ronca}).

This comparison allows us to assess the relative performance of classical convex regression methods and neural approaches. It also enables us to explore the benefits of incorporating convexity and curvature information into neural network architectures.

\begin{figure}[!htbp]
  \centering
    \includegraphics[width=\textwidth]{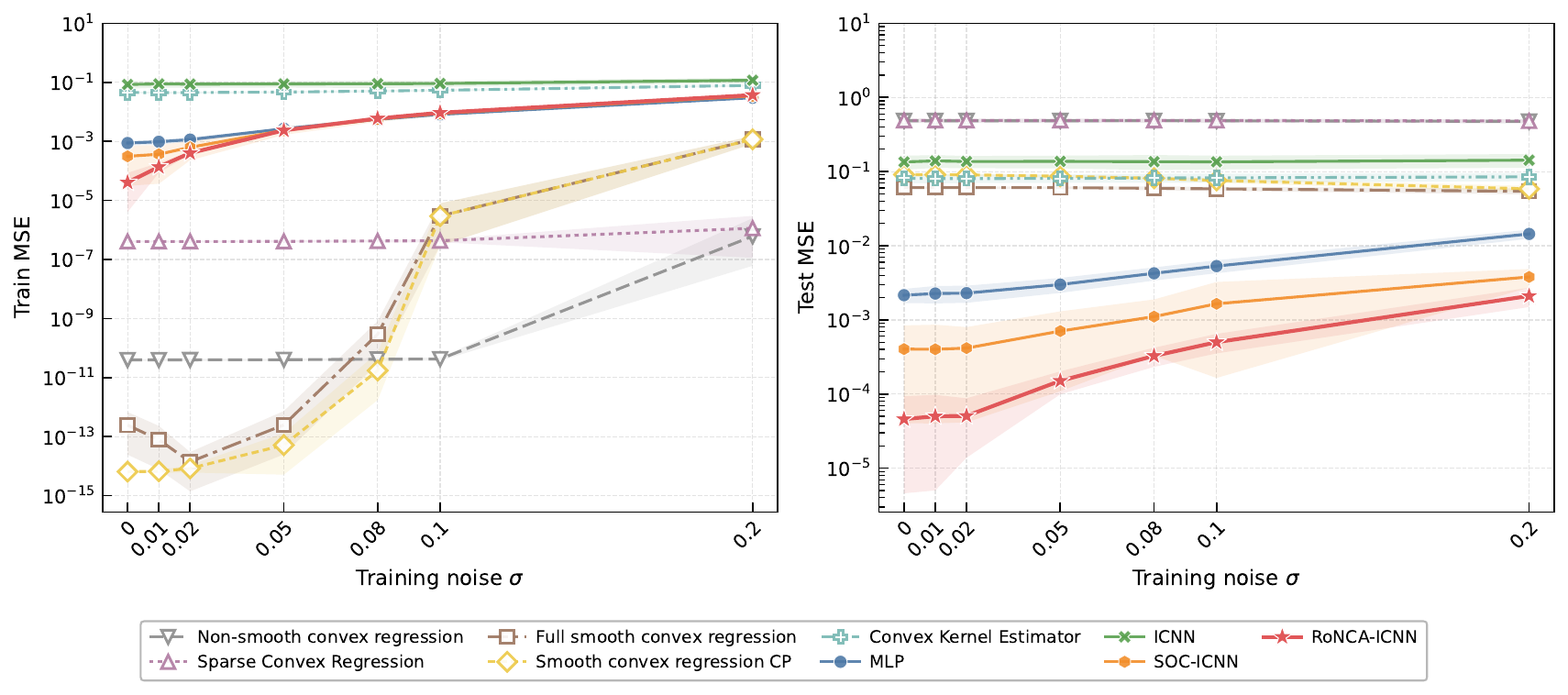}
    \caption{
    Comparison of training mean squared error (MSE) and test mean squared error (MSE) for various methods at different training noise levels $\sigma$ for $f(x)=\|x\|_2^2$ with $d=5$.
    }
  \label{fig:noise-sweep-sqnorm}
\end{figure}

We first investigate the robustness of these methods to observation noise in dimension $d=5$, using 500 training samples and 1000 test samples. For the neural network models, we use two hidden layers of width 32 and adopt a common two-stage training scheme: 300 epochs of AdamW optimization followed
by an optional L-BFGS refinement of up to 100 iterations. We vary the training noise level $\sigma$ to examine its effect on predictive accuracy.

We next investigate the scalability of the methods with respect to the number of training samples and the input dimension.
We focus on five methods: Sparse convex regression (CR-CP), Smooth convex regression with cutting plane (Smooth CR-CP), ICNN, SOC-ICNN, and RoNCA-ICNN. We consider two higher-dimensional settings ($d=50$ and $d=100$) and vary the number of training samples. 

For each setting, we compared prediction accuracy (measured by test mean squared error, MSE) and computational efficiency (measured by runtime). Results are reported as the mean and standard deviation over 10 independent runs. The full tables of the numerical results are provided in Appendix~\ref{app:long-tables} with additional experiments, along with several ablation studies in Appendices~\ref{sec:icnn-ablation}.

\begin{figure}[!htbp]
    \centering

    \begin{subfigure}[t]{0.48\textwidth}
        \centering
        \includegraphics[width=\linewidth]{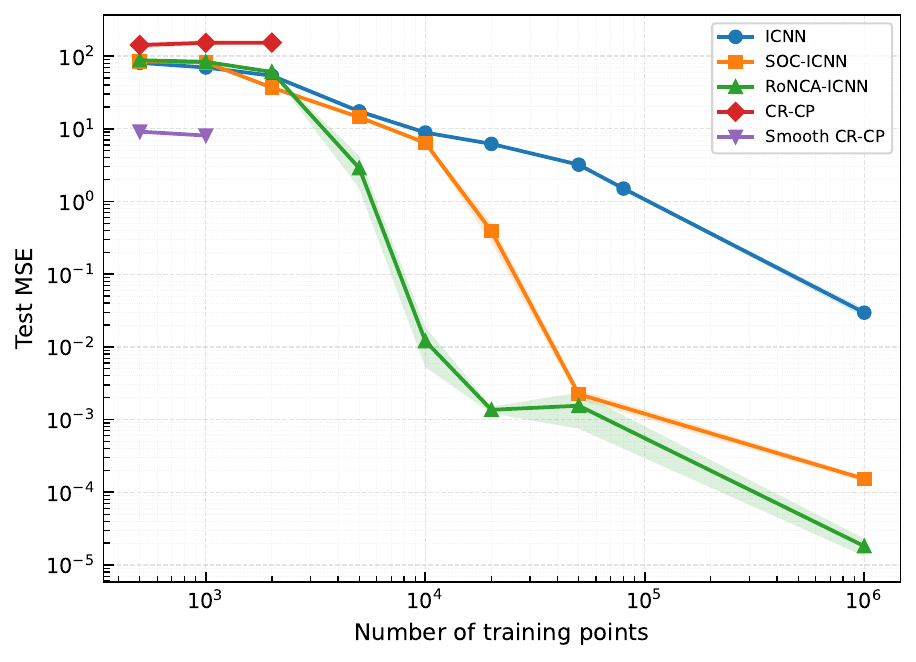}
        \caption{}
        \label{fig:dim50_test_mse}
    \end{subfigure}
    \hfill
    \begin{subfigure}[t]{0.48\textwidth}
        \centering
        \includegraphics[width=\linewidth]{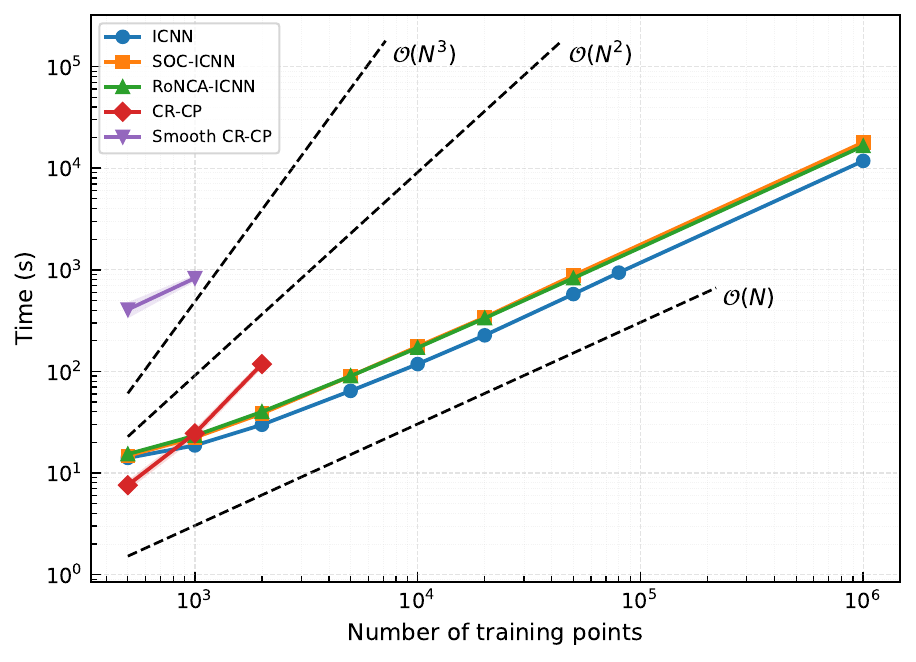}
        \caption{}
        \label{fig:dim50_time}
    \end{subfigure}

    \caption{
    Test MSE \ref{fig:dim50_test_mse} and runtime \ref{fig:dim50_time} versus the number of training samples for $d=50$. Solid curves represent the mean over runs, and shaded regions indicate $\pm$ one standard deviation. Both panels use logarithmic axes. 
    }
    \label{fig:dim50_comparison}
\end{figure}

\begin{figure}[!htbp]
    \centering

    \begin{subfigure}[t]{0.48\textwidth}
        \centering
        \includegraphics[width=\linewidth]{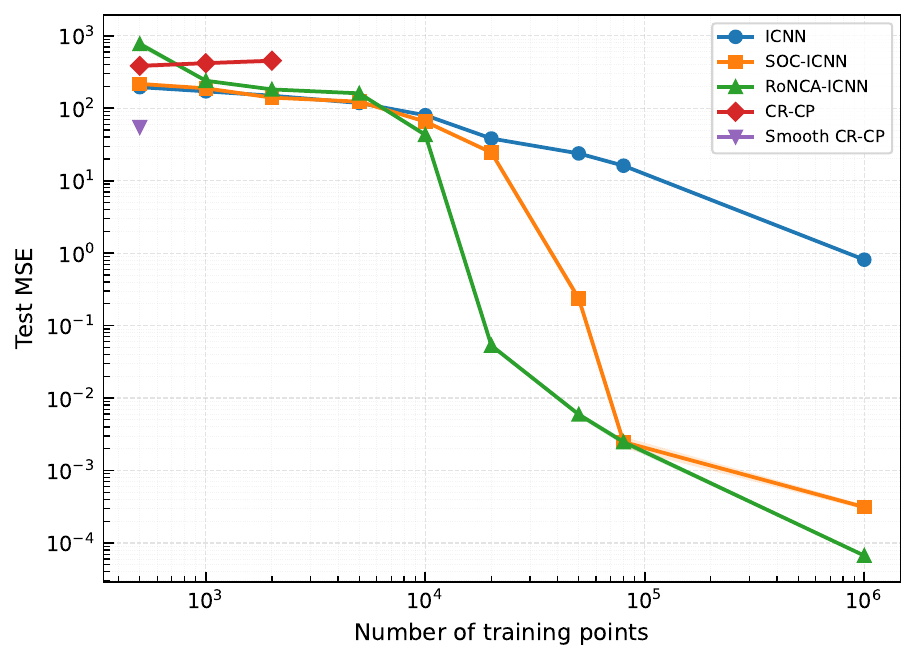}
        \caption{}
        \label{fig:dim100_test_mse}
    \end{subfigure}
    \hfill
    \begin{subfigure}[t]{0.48\textwidth}
        \centering
        \includegraphics[width=\linewidth]{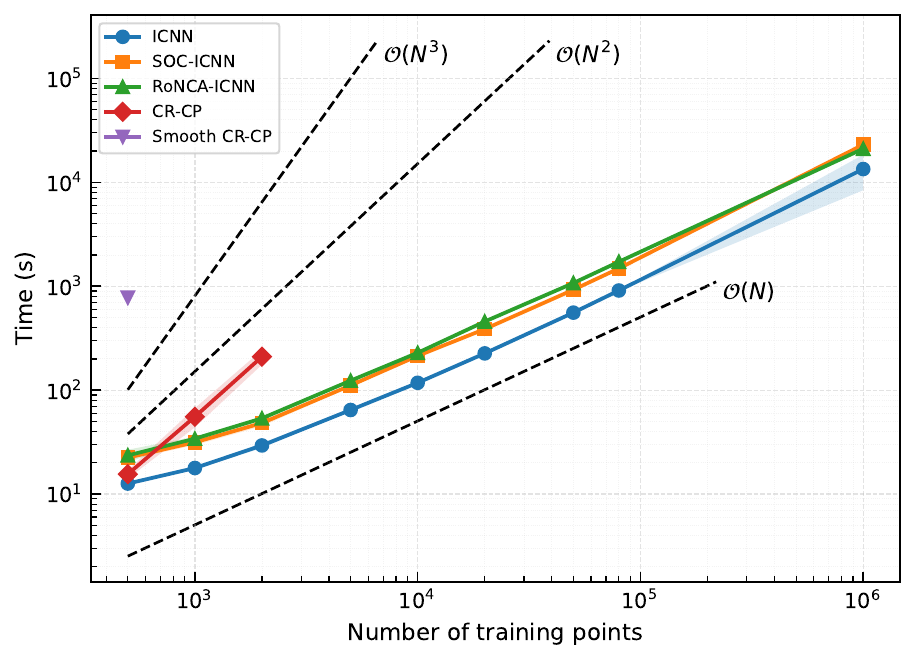}
        \caption{}
        \label{fig:dim100_time}
    \end{subfigure}

    \caption{
    Test MSE \ref{fig:dim100_test_mse} and runtime \ref{fig:dim100_time} versus the number of training samples for $d=100$. 
    }
    \label{fig:dim100_comparison}
\end{figure}

Figure~\ref{fig:noise-sweep-sqnorm} shows the performance of the different methods under varying noise levels. Although the test error of RoNCA-ICNN increases with
the noise level, its advantage over SOC-ICNN and MLP is maintained throughout the experiment.
Some classical convex regression methods achieve very low training errors, particularly in low noise settings, but exhibit substantially higher test errors. This indicates that achieving a precise fit to the training observation data does not necessarily lead to good generalization capability. The results show that incorporating curvature
information into the network architecture can improve
predictive accuracy and robustness to observation noise. We see that RoNCA-ICNN is on average better on the test MSE, even though this is dependent on the target function, and we explore other target functions~\footnote{The quadratic target is represented exactly in RoNCA-ICNN and SOC-ICNN. Other targets show that MLP can be better, but not guaranteed to be convex.} in Appendix~\ref{app:long-tables}.  

Figures~\ref{fig:dim50_comparison} and
\ref{fig:dim100_comparison} show that increasing the number of training samples substantially improves the predictive accuracy of the neural network models.
In particular, RoNCA-ICNN and SOC-ICNN exhibit a much faster reduction in test MSE than the standard ICNN once sufficiently many training samples are available.
RoNCA-ICNN achieves the lowest test MSE at the largest sample sizes in both dimensions, reaching errors below
$10^{-4}$ with $10^6$ training samples.
Traditional convex regression methods lead to a rapid increase in computational costs.

Regarding computational efficiency, the runtime of the neural network models increases approximately linearly with the number of training samples and is relatively insensitive to the input dimension. However, higher dimensions generally require more training samples to achieve comparable predictive accuracy.


\section{Color transfer}
\label{sec:color-transfer}

We next consider color transfer as an application of the learned gradient
map. RGB values are viewed as points in $\mathbb{R}^3$, and the objective is
to transport the empirical color distribution of a source image toward that
of a target image. A common approach is to formulate color transfer as a
discrete optimal transport problem between finitely quantized color distributions.

To obtain a regular transport map, \cite{paty2020regularity}
proposed the SSNB method, which represents the Brenier potential through its function values and gradients at finitely source points. By imposing interpolation constraints in a nonparametric least-squares sense, SSNB explicitly enforces
smoothness and strong convexity. 
However, solving the SSNB QCQP becomes computationally expensive as the
number of color samples increases. In practice, the potential is therefore
fitted on a coarsely quantized color distribution, while additional
out-of-sample QCQPs are required to evaluate the map at new colors\footnote{We do not plan here to give an extensive comparison with other color transfer techniques, e.g., ~\cite{pmlr-v84-blondel18a}, but to show how one can speed up a particular one based on solving smooth convex regression problems.}.

Our approach instead represents the transport potential by an input convex neural network, 
\begin{equation*}
f_\phi(x)
=
h_\phi(x)
+
\frac{\mu}{2}\|x\|_2^2,
\qquad
T_\phi(x)=\nabla f_\phi(x),
\end{equation*}
where the quadratic term imposes $\mu$-strong convexity. Here we consider $h_{\phi}$ to be a Softplus ICNN, so $f_\phi$ is smooth and strongly convex. This construction allows us to impose the strong convexity constant directly. We additionally
use an empirical $L$-smoothness penalty to control the Lipschitz behavior of
the learned gradient on sampled color pairs.  Since the ICNN defines the
potential as an explicit function over the RGB space, the resulting gradient
map can be evaluated directly at arbitrary RGB values and applied pixel-wise
to the source image without a separate out-of-sample extension.

\newcommand{\imgbox}[1]{%
    \begin{minipage}[c][2.0cm][c]{\linewidth}
        \centering
        \includegraphics[
            width=\linewidth,
            height=1.95cm,
            keepaspectratio
        ]{#1}
    \end{minipage}%
}

\newcommand{\imgcredit}[4]{%
    \parbox[t][0.72cm][t]{\linewidth}{%
        \centering
        \scriptsize
        \href{#2}{#1},%
        \ \href{#4}{#3}%
    }%
}

\newcommand{\emptycredit}{%
    \parbox[t][0.72cm][t]{\linewidth}{\strut}%
}

\begin{figure}[!tbp]
    \centering


    \begin{subfigure}[t]{0.24\textwidth}
        \centering
        \imgbox{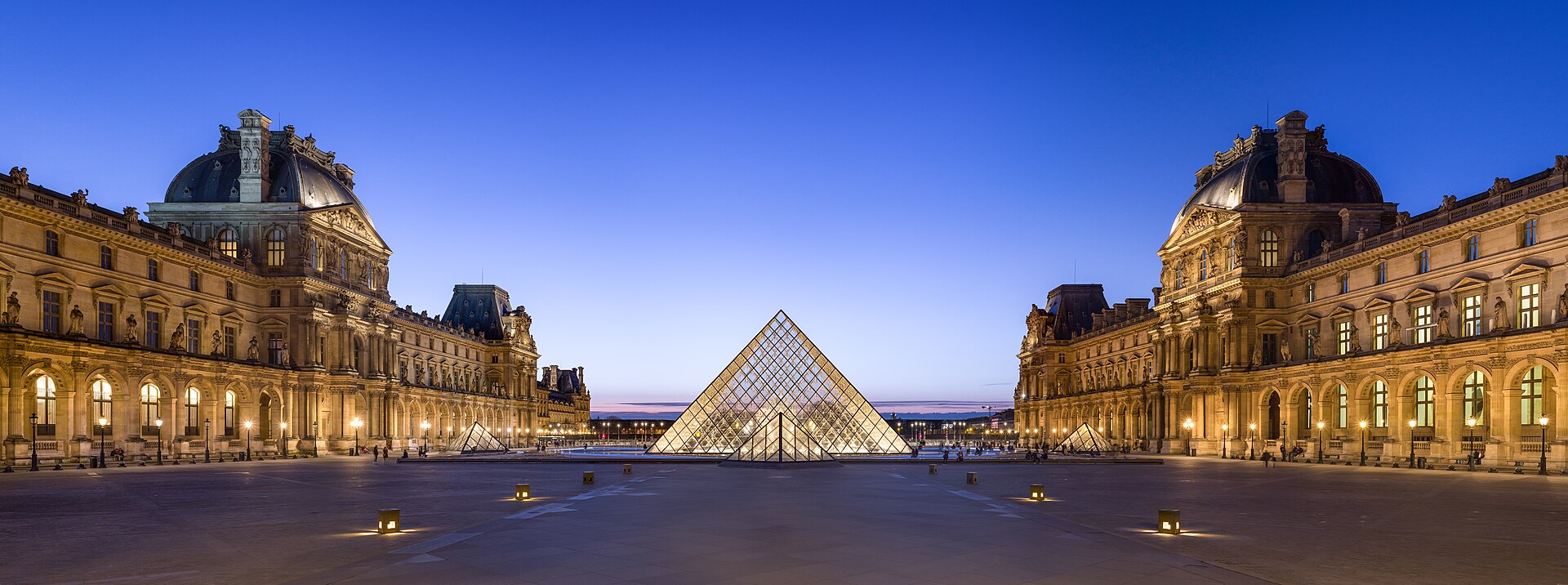}
        \caption{Target image}
        \imgcredit
            {Benh LIEU SONG}
            {https://commons.wikimedia.org/wiki/File:Louvre_Courtyard,_Looking_West.jpg}
            {CC BY-SA 4.0}
            {https://creativecommons.org/licenses/by-sa/4.0/}
    \end{subfigure}
    \hfill
    \begin{subfigure}[t]{0.24\textwidth}
        \centering
        \imgbox{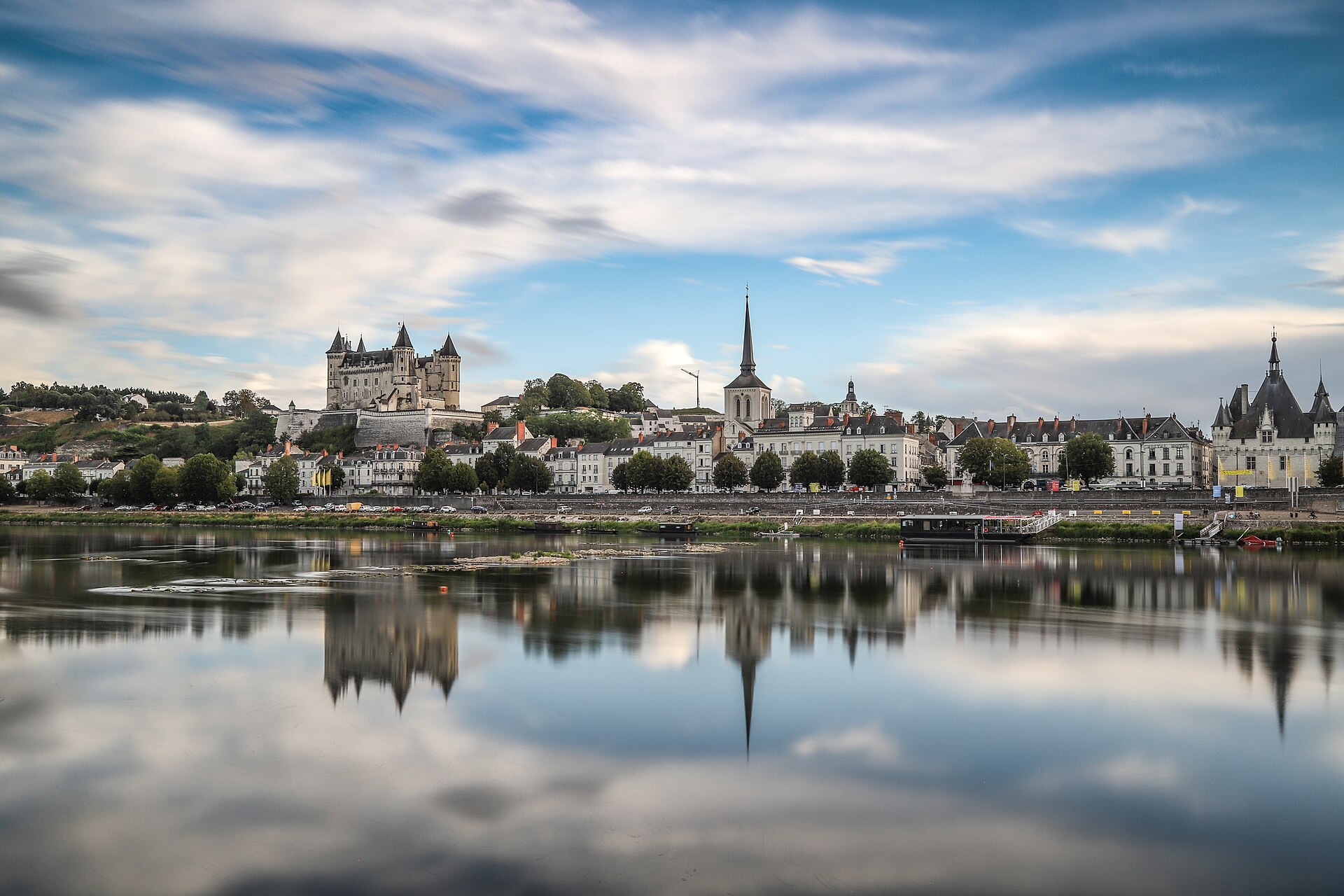}
        \caption{Original image}
        \imgcredit
            {Aurélien Fanni}
            {https://commons.wikimedia.org/wiki/File:Saumur_et_sa_Loire_-_Aur\%C3\%A9lien_FANNI.jpg}
            {CC BY-SA 4.0}
            {https://creativecommons.org/licenses/by-sa/4.0/}
    \end{subfigure}
    \hfill
    \begin{subfigure}[t]{0.24\textwidth}
        \centering
        \imgbox{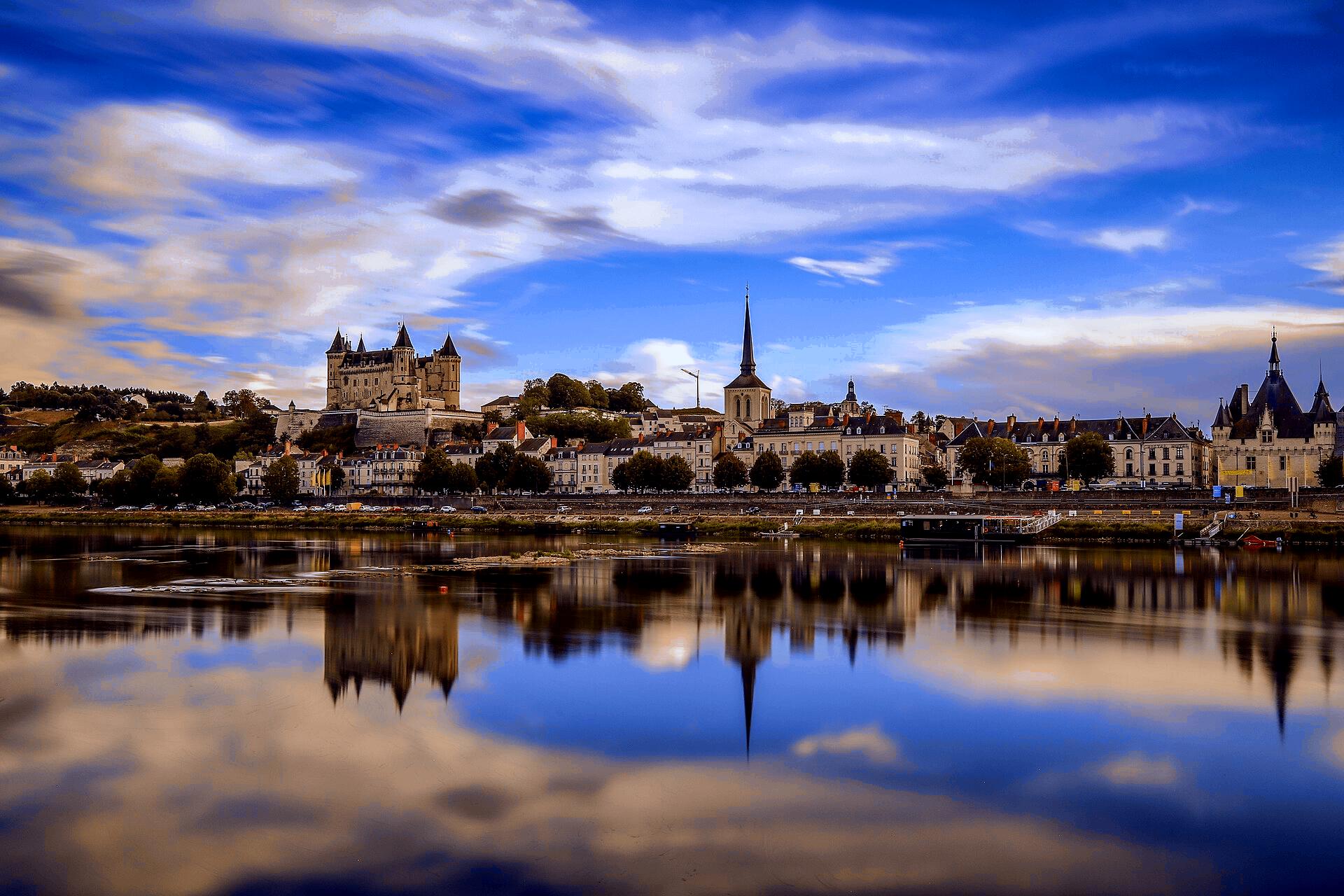}
        \caption{SSNB, MOSEK}
        \emptycredit
    \end{subfigure}
    \hfill
    \begin{subfigure}[t]{0.24\textwidth}
        \centering
        \imgbox{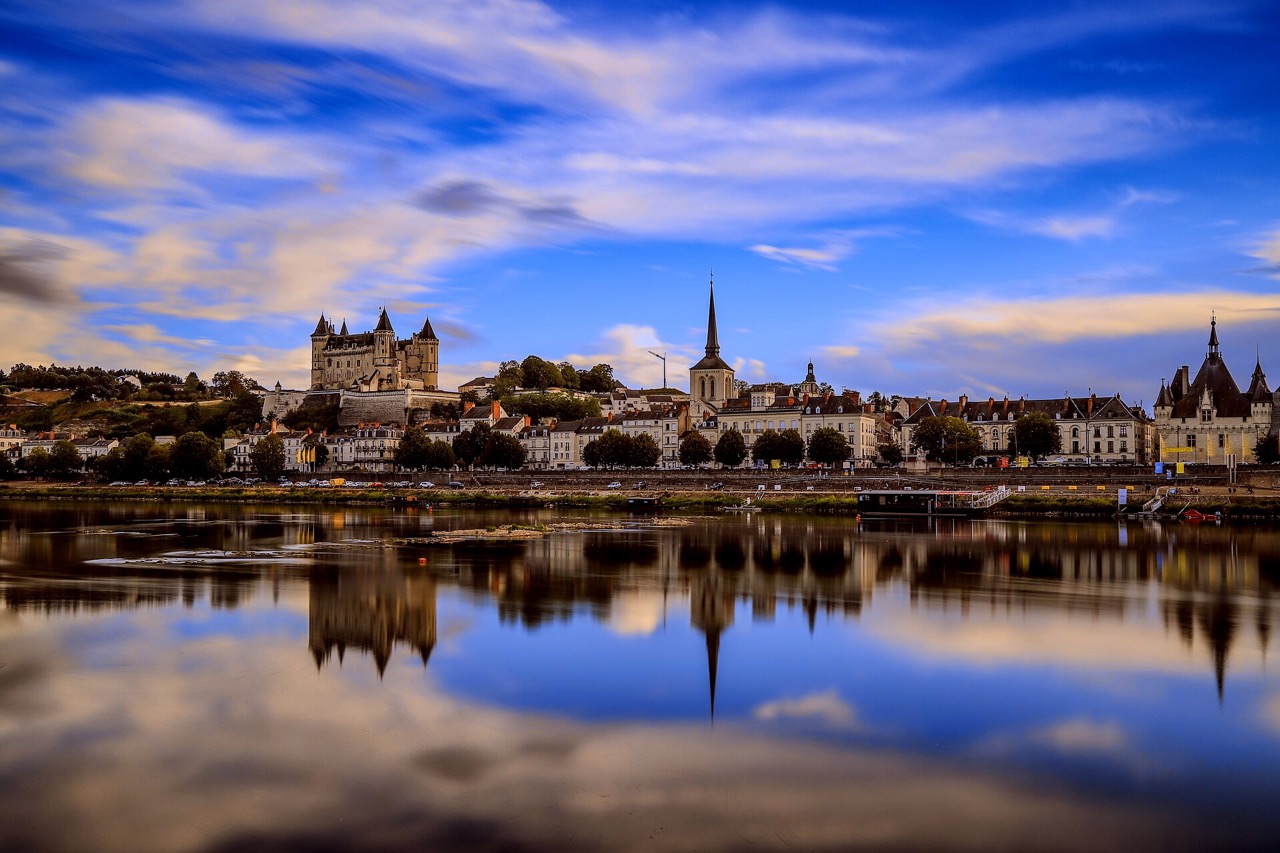}
        \caption{ICNN, $\mu=1$, $L=5$}
        \emptycredit
    \end{subfigure}


    \begin{subfigure}[t]{0.24\textwidth}
        \centering
        \imgbox{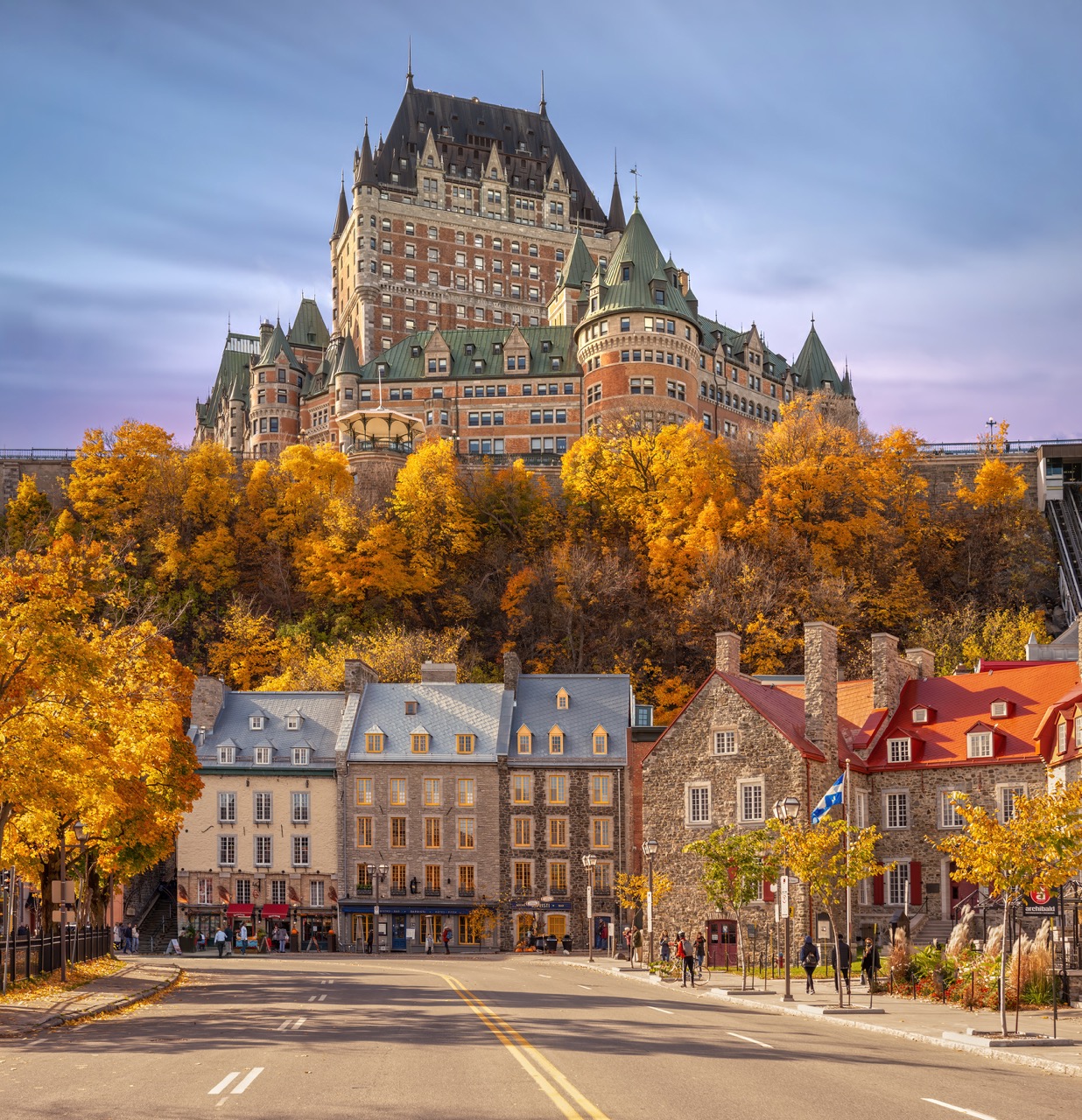}
        \caption{Target image}
        \imgcredit
            {Wilfredor}
            {https://commons.wikimedia.org/wiki/File:Ch\%C3\%A2teau_Frontenac,_Quebec_city,_Canada.jpg}
            {CC0 1.0}
            {https://creativecommons.org/publicdomain/zero/1.0/}
    \end{subfigure}
    \hfill
    \begin{subfigure}[t]{0.24\textwidth}
        \centering
        \imgbox{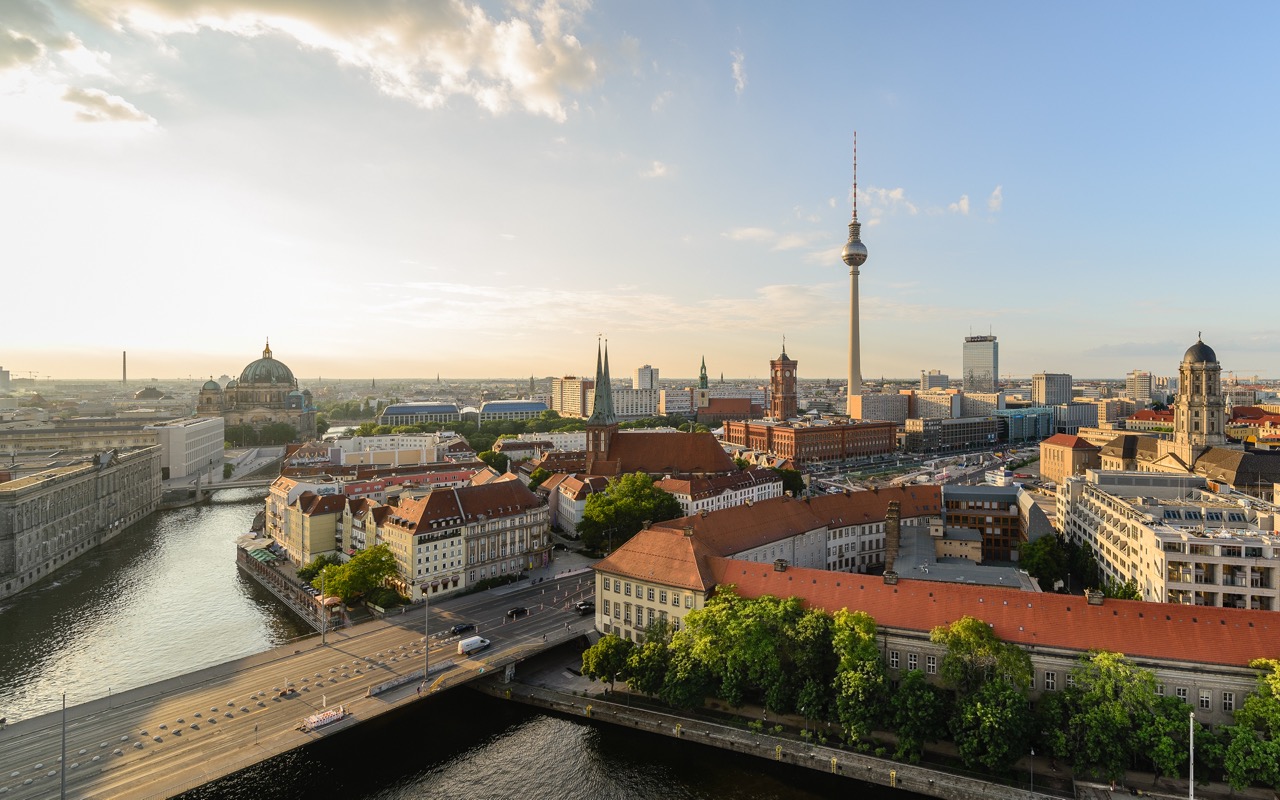}
        \caption{Original image}
        \imgcredit
            {ArildV}
            {https://commons.wikimedia.org/wiki/File:Berlin_Mitte_June_2023_01.jpg}
            {CC BY-SA 4.0}
            {https://creativecommons.org/licenses/by-sa/4.0/}
    \end{subfigure}
    \hfill
    \begin{subfigure}[t]{0.24\textwidth}
        \centering
        \imgbox{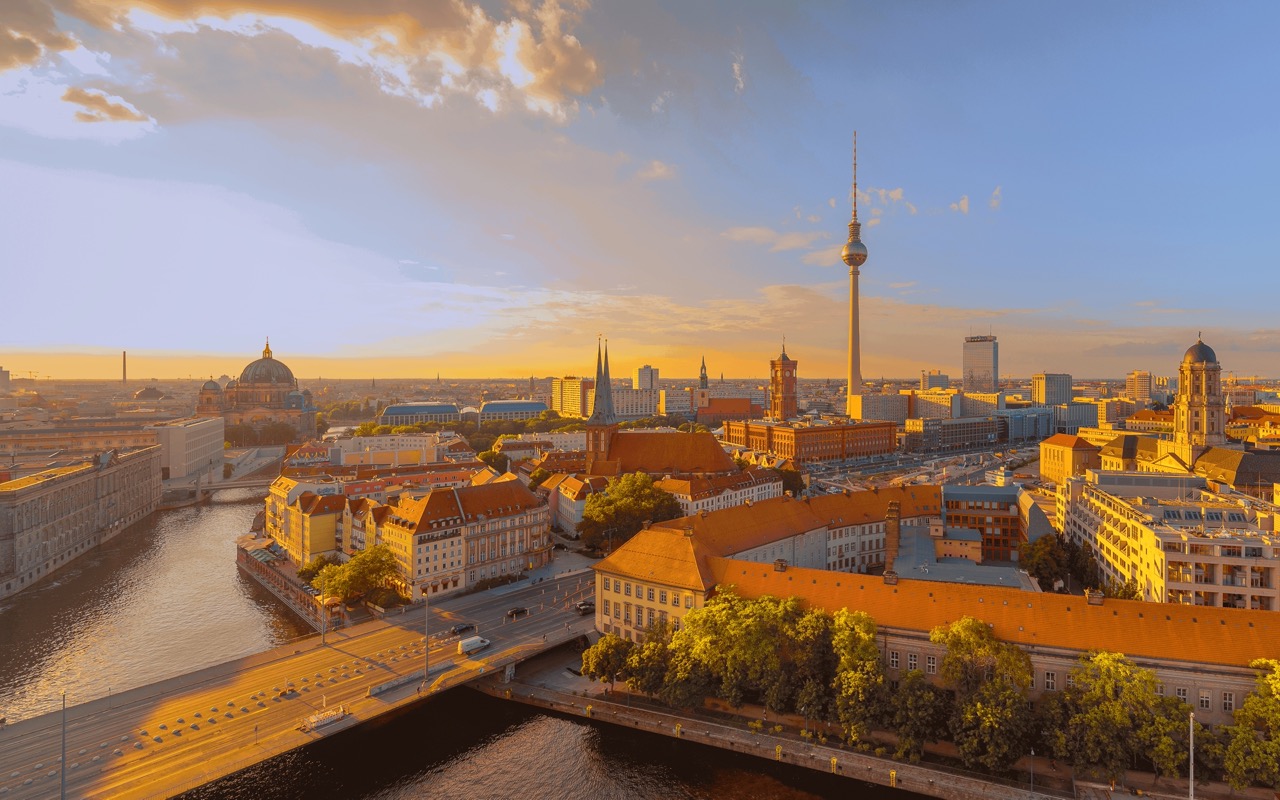}
        \caption{SSNB, MOSEK}
        \emptycredit
    \end{subfigure}
    \hfill
    \begin{subfigure}[t]{0.24\textwidth}
        \centering
        \imgbox{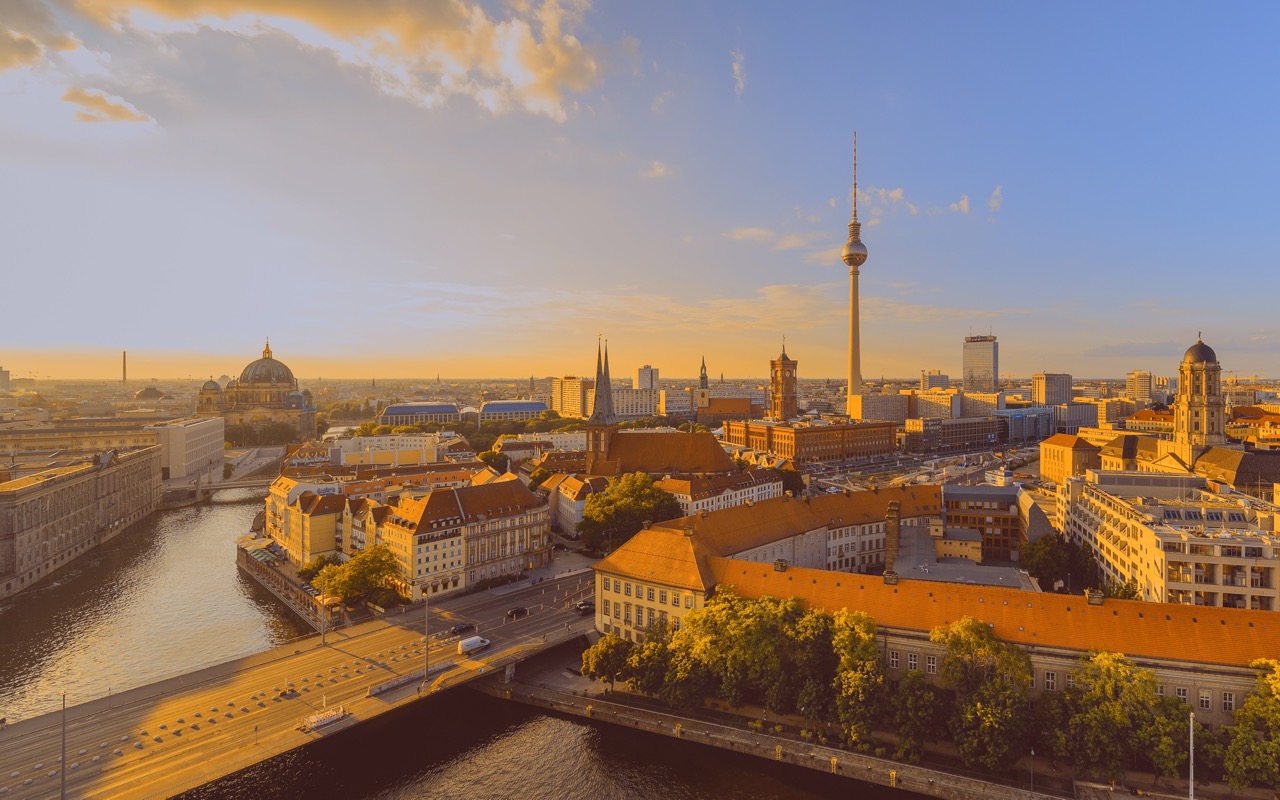}
        \caption{ICNN, $\mu=0.5$, $L=5$}
        \emptycredit
    \end{subfigure}
    \begin{subfigure}[t]{0.24\textwidth}
        \centering
        \imgbox{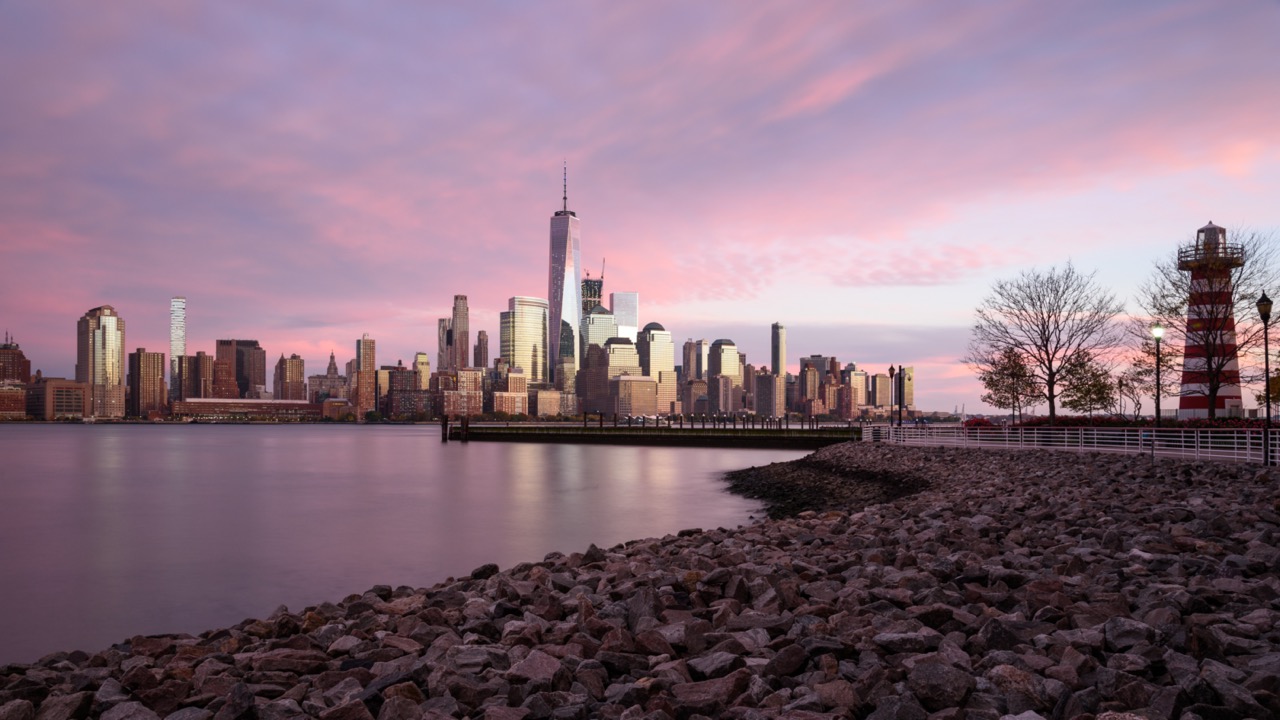}
        \caption{Target image}
        \imgcredit
            {King of Hearts}
            {https://commons.wikimedia.org/wiki/File:Lower_Manhattan_from_Jersey_City_November_2016_002.jpg}
            {CC BY-SA 4.0}
            {https://creativecommons.org/licenses/by-sa/4.0/}
    \end{subfigure}
    \hfill
    \begin{subfigure}[t]{0.24\textwidth}
        \centering
        \imgbox{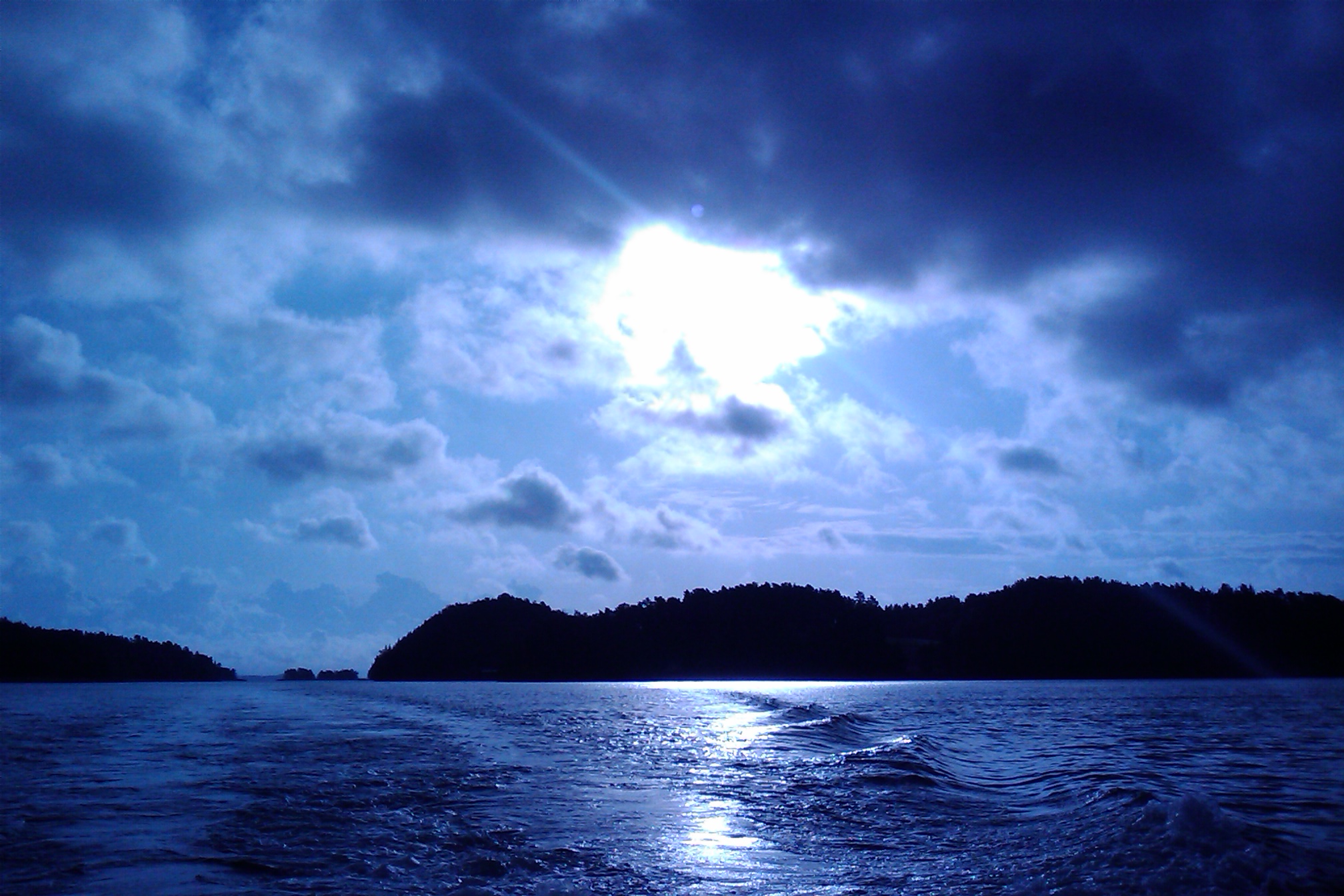}
        \caption{Original image}
        \imgcredit
            {Tero Saarni}
            {https://commons.wikimedia.org/wiki/File:Naantali,_Finland_-_panoramio.jpg}
            {CC BY 3.0}
            {https://creativecommons.org/licenses/by/3.0/}
    \end{subfigure}
    \hfill
    \begin{subfigure}[t]{0.24\textwidth}
        \centering
        \imgbox{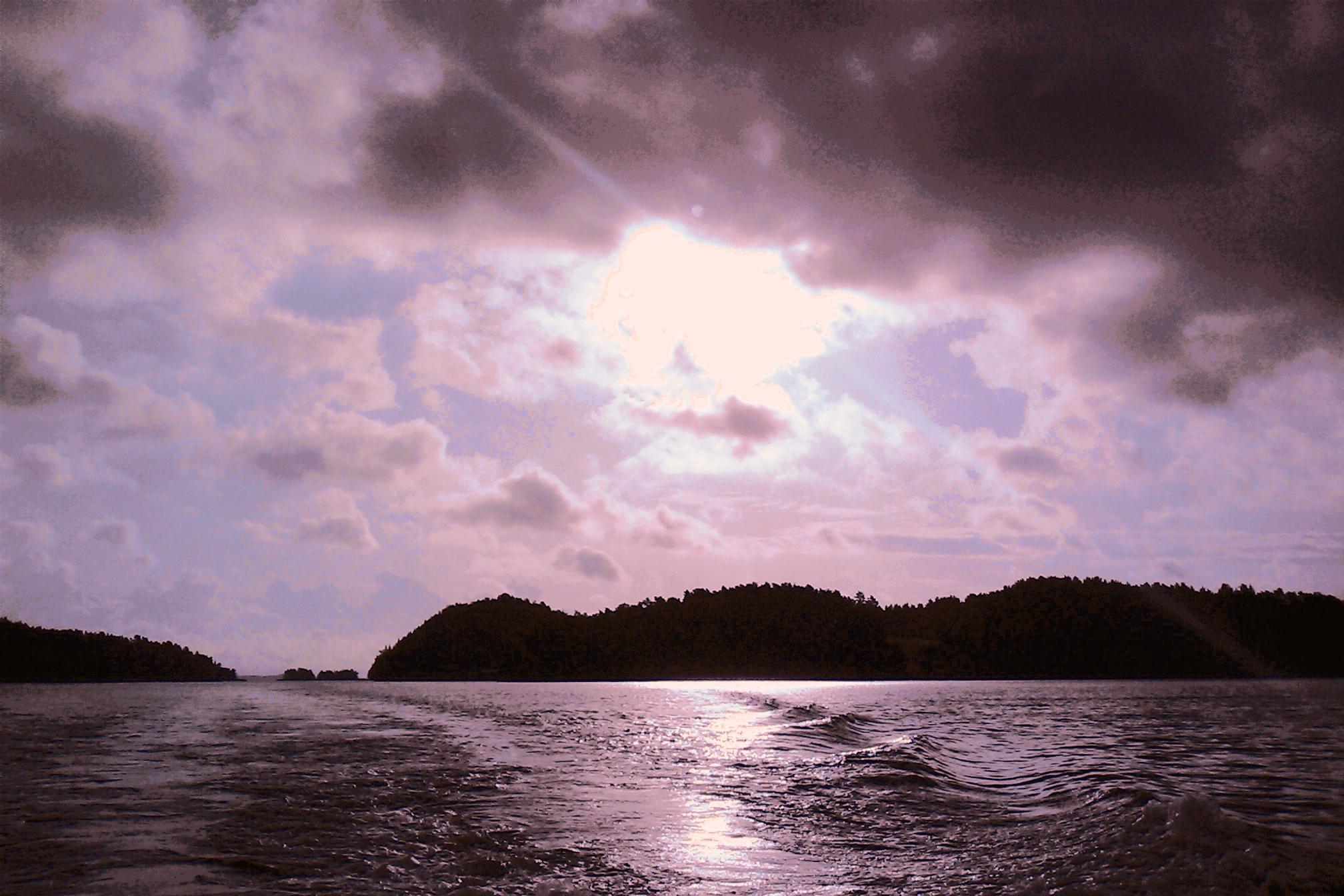}
        \caption{SSNB, MOSEK}
        \emptycredit
    \end{subfigure}
    \hfill
    \begin{subfigure}[t]{0.24\textwidth}
        \centering
        \imgbox{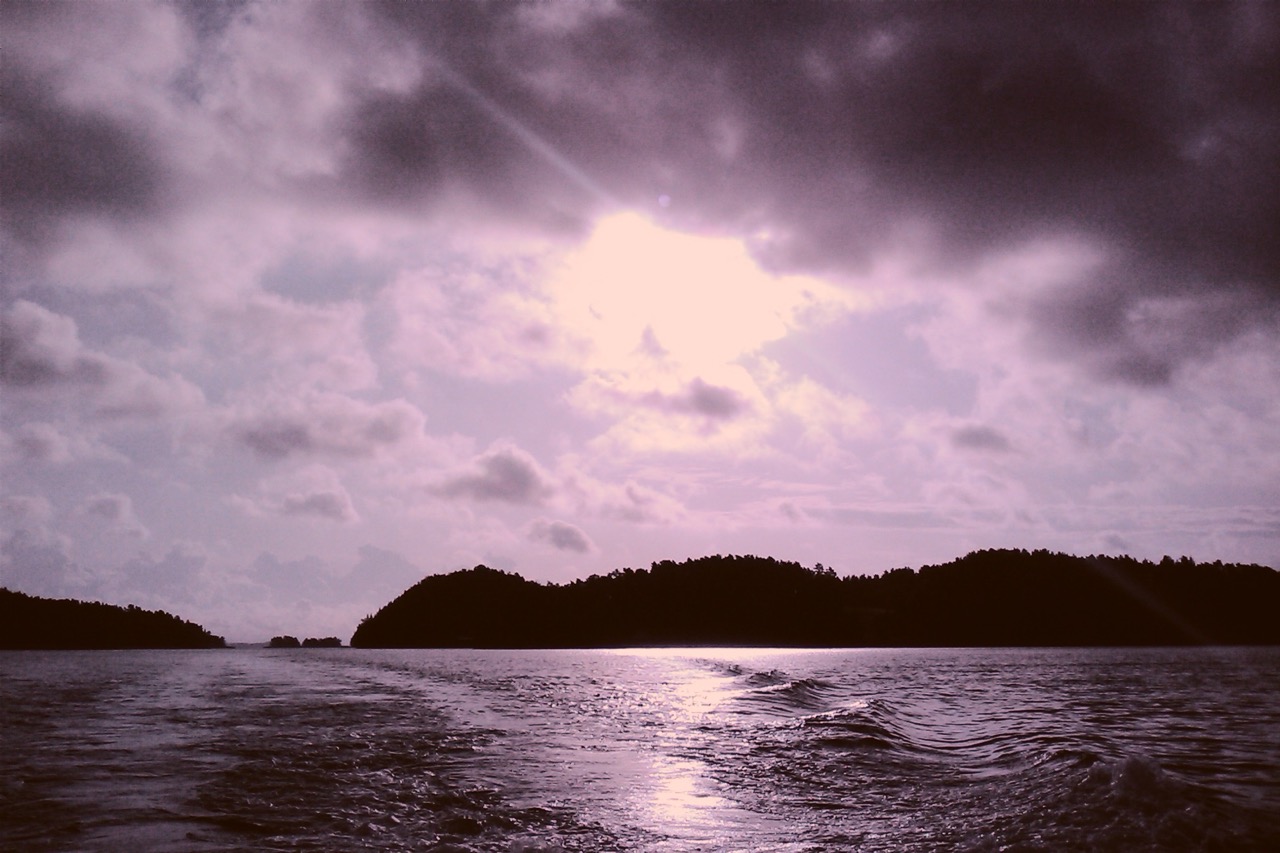}
        \caption{ICNN, $\mu=0.5$, $L=10$}
        \emptycredit
    \end{subfigure}

    \begin{subfigure}[t]{0.24\textwidth}
        \centering
        \imgbox{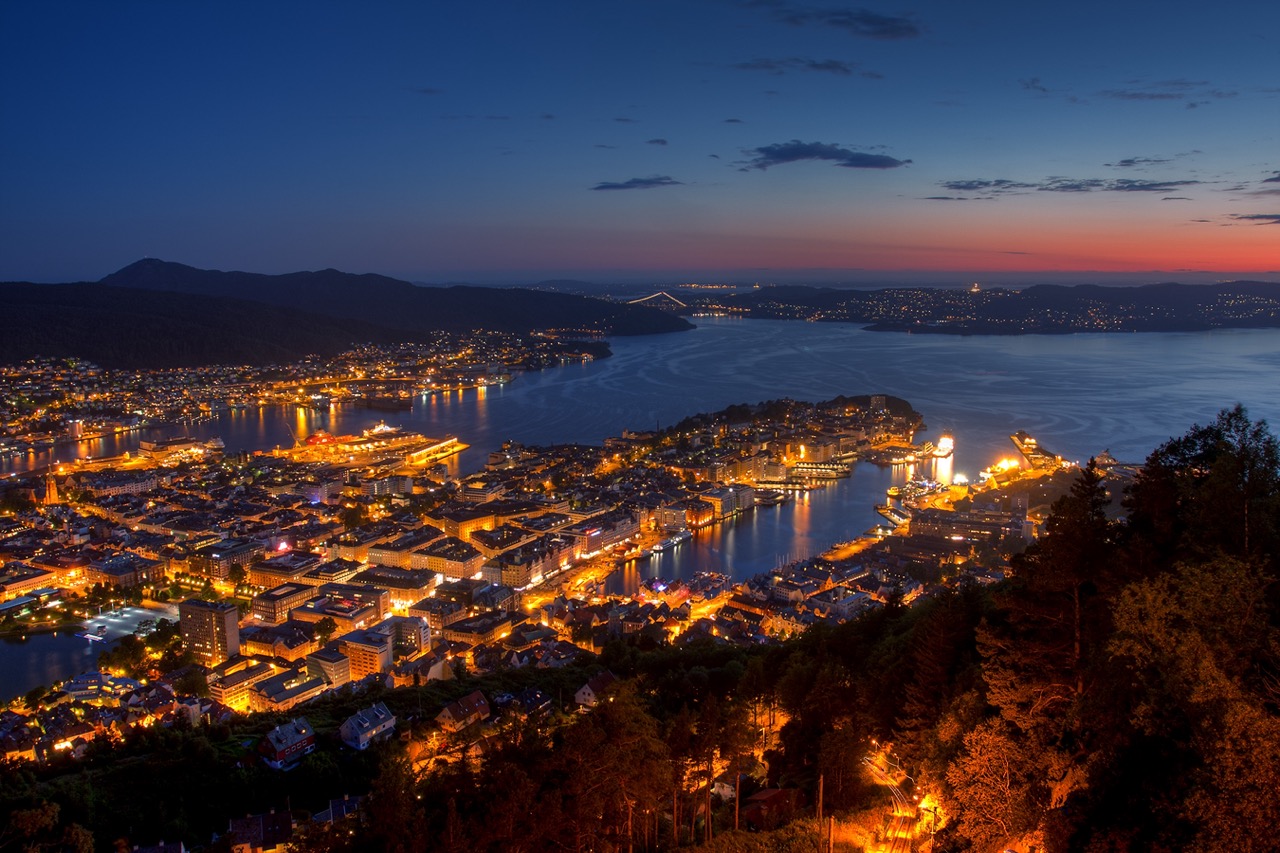}
        \caption{Target image}
        \imgcredit
            {Sergey Ashmarin}
            {https://commons.wikimedia.org/wiki/File:Night_view_from_Mount_Floyen_-_Bergen,_Norway.jpg}
            {CC BY-SA 3.0}
            {https://creativecommons.org/licenses/by-sa/3.0/}
    \end{subfigure}
    \hfill
    \begin{subfigure}[t]{0.24\textwidth}
        \centering
        \imgbox{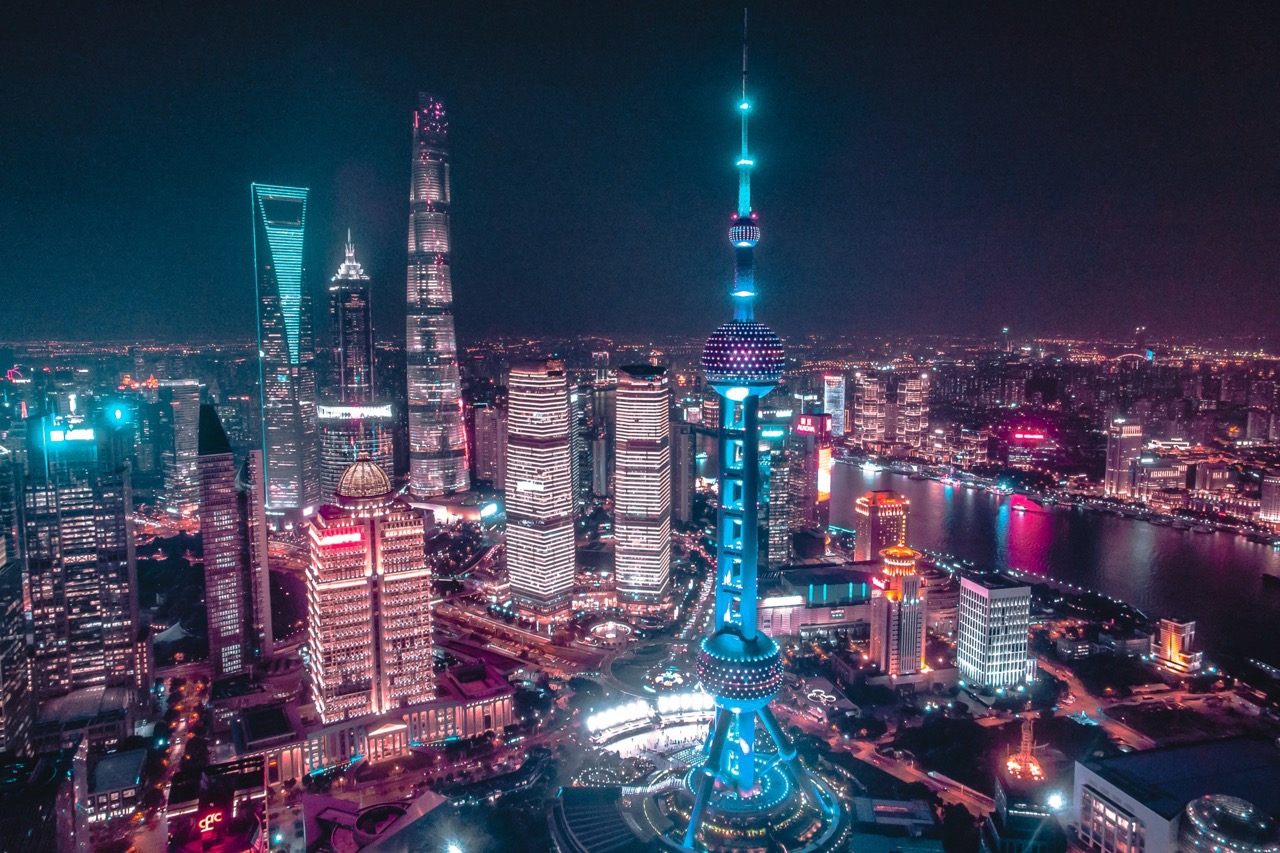}
        \caption{Original image}
        \imgcredit
            {Rodrigo.Argenton}
            {https://commons.wikimedia.org/wiki/File:Shanghai_skyline_2018(cropped).jpg}
            {CC BY-SA 4.0}
            {https://creativecommons.org/licenses/by-sa/4.0/}
    \end{subfigure}
    \hfill
    \begin{subfigure}[t]{0.24\textwidth}
        \centering
        \imgbox{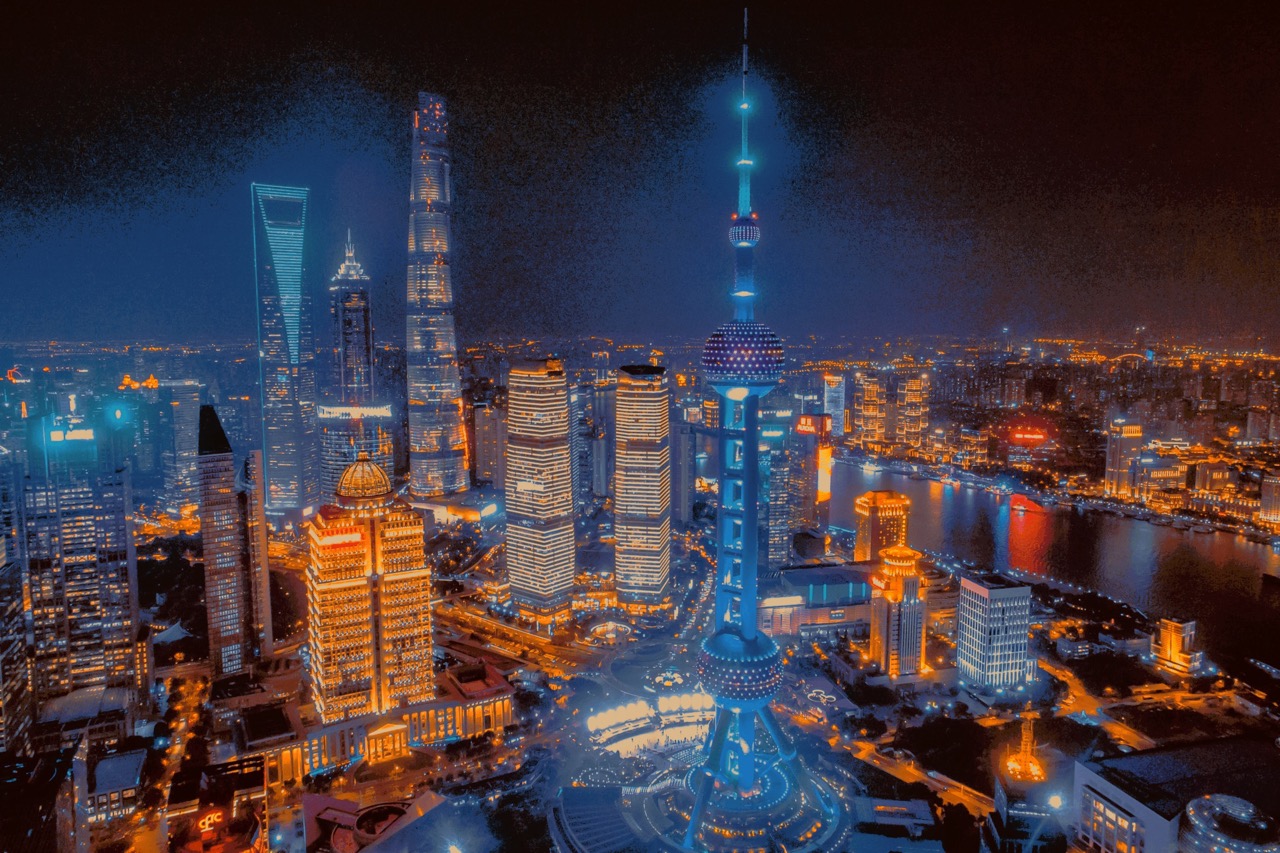}
        \caption{SSNB, MOSEK}
        \emptycredit
    \end{subfigure}
    \hfill
    \begin{subfigure}[t]{0.24\textwidth}
        \centering
        \imgbox{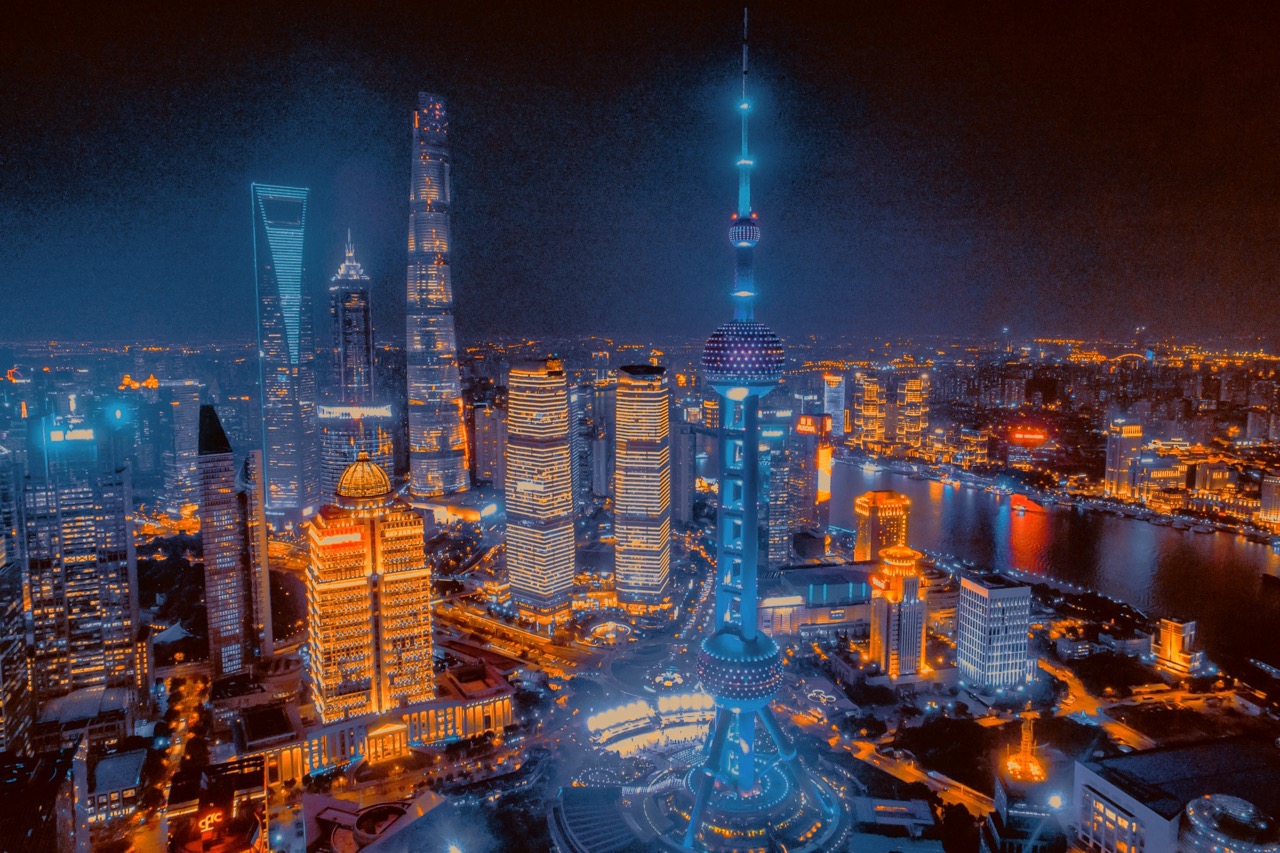}
        \caption{ICNN, $\mu=0.5$, $L=5$}
        \emptycredit
    \end{subfigure}

    \caption{
        Comparison of color transfer using SSNB and ICNN
        on four pairs of landscape images.
        The ICNN consists of five hidden layers with 128 neurons per layer
        and is trained for 2000 epochs in each experiment. The Softplus activation is employed in all hidden layers.
        Image credits and licenses are provided beneath the corresponding
        source images. Both methods are fitted using a \(k\)-means quantization with 30 clusters. SSNB then recomputes 1000 source centroids and solves an out-of-sample QCQP for each, whereas the ICNN  map is evaluated directly on all source pixels. 
 }
    \label{fig:color_transfer}
\end{figure}

All experiments are conducted in dimension $d=3$, corresponding
to the RGB color space, with pixel values normalized to $[0,1]^3$.
We quantize the source and target color distributions into 30
centroids each using $k$-means, with cluster weights determined
by the proportion of assigned pixels. Both SSNB and ICNN use
the same coarse quantization. For out-of-sample evaluation,
SSNB employs an additional finer quantization with 1000 color
centroids, whereas the ICNN transport map can be evaluated
directly at each source pixel. Finally, color transfer quality
is assessed using 4000 randomly sampled pixels from each of
the transferred and target images, by computing the transport
cost associated with an entropically regularized optimal
transport plan obtained via Sinkhorn.

Further details on the formulation, training procedure, color quantization, and out-of-sample evaluation are provided in Appendix~\ref{app.ct} (along with additional experiments with RoNCA-ICNN). 

We report in Figure~\ref{fig:color_transfer} an example of color transfer on four different landscape images, showing very similar visual results in both the SSNB algorithm and our approach. We further study running times and cost level in Table~\ref{tab:ssnb_icnn}. There, 4000 pixels are randomly sampled without replacement from both the output image and the target image. The reported total computation times are averaged over 10 independent runs. We observe that the ICNN with Softplus activation is markedly faster at training, but slightly slower at inference time. The total time is however significantly favorable to ICNN, with a comparable final cost (slightly higher than SSNB in three of the four image pairs). This, once again, advocates for ICNN to achieve smooth convex regression at scale in practical applications.

\begin{table}[!htbp]
\centering
\small
\setlength{\tabcolsep}{2.5pt}
\caption{Computation time (s) and cost for SSNB and ICNN over 10 independent runs. }
\label{tab:ssnb_icnn}
\begin{adjustbox}{max width=\linewidth}
\begin{tabular}{l l c c c c c}
\toprule
Image pair & Method & Quantization & QCQP solve / Training & Inference & Total & cost ($\times10^{-2}$) \\
\midrule
\multirow{2}{*}{Saumur $\rightarrow$ Louvre}
  & SSNB & \multirow{2}{*}{$3.08 \pm 0.71$} & $84.49 \pm 1.04$ & $1.36 \pm 0.07$ & $88.93 \pm 1.16$ & $5.467 \pm 0.088$ \\
  & ICNN &                                  & $23.39 \pm 1.01$ & $4.99 \pm 0.42$ & $31.45 \pm 1.65$ & $5.257 \pm 0.189$ \\
\midrule
\multirow{2}{*}{Berlin $\rightarrow$ Qu\'ebec}
  & SSNB & \multirow{2}{*}{$3.31 \pm 0.63$} & $81.09 \pm 1.71$ & $7.42 \pm 0.15$  & $91.82 \pm 1.82$ & $3.867 \pm 0.033$ \\
  & ICNN &                                  & $23.93 \pm 1.30$ & $30.01 \pm 1.10$ & $57.25 \pm 1.34$ & $4.028 \pm 0.049$ \\
\midrule
\multirow{2}{*}{Naantali $\rightarrow$ Manhattan}
  & SSNB & \multirow{2}{*}{$3.18 \pm 0.57$} & $81.64 \pm 2.31$ & $1.66 \pm 0.07$ & $86.48 \pm 2.15$ & $2.495 \pm 0.022$ \\
  & ICNN &                                  & $24.57 \pm 0.81$ & $6.14 \pm 0.66$ & $33.90 \pm 1.51$ & $2.559 \pm 0.028$ \\
\midrule
\multirow{2}{*}{Shanghai $\rightarrow$ Bergen}
  & SSNB & \multirow{2}{*}{$3.39 \pm 1.24$} & $169.46 \pm 52.57$ & $3.62 \pm 1.23$ & $176.47 \pm 53.63$ & $3.675 \pm 0.041$ \\
  & ICNN &                                  & $24.60 \pm 3.42$   & $5.59 \pm 0.45$ & $33.58 \pm 3.87$   & $3.699 \pm 0.038$ \\
\bottomrule
\end{tabular}
\end{adjustbox}
\end{table}

\FloatBarrier
\section{Conclusions}

In this paper, we investigated smooth input convex neural networks (ICNNs) as a scalable approach to convex regression. We established a connection between classical convex least squares estimation and
ReLU-ICNNs through an exact representation result. Furthermore, we derive explicit smoothness bounds for ICNNs utilizing appropriate activation functions and provide a deterministic interpolation error bound under a uniform error assumption at the training points. We also introduced curvature-augmented ICNNs (CA-ICNNs) which incorporate convex features into the network architecture while preserving global convexity. In particular, the proposed RoNCA-ICNN
uses learnable, row-normalized quadratic features to capture directional curvature.

Our numerical results demonstrate that smooth ICNNs provide a competitive alternative to classical convex regression methods, particularly scaling well as the number of training samples and input dimensions grow. Incorporating curvature information further improves predictive accuracy on the quadratic benchmarks, while retaining the
computational scalability of neural network training. Large-scale experiments illustrate
the applicability of these architectures to large scale convex
regression problems. In the color transfer application, ICNNs
reduce the total computation time relative to the SSNB approach
while achieving comparable transport costs. Moreover, they naturally yield a smooth gradient map that can be evaluated directly on unseen data.

These findings highlight the potential of smooth, curvature-aware ICNNs for large scale convex regression. Further research could investigate sharper approximation and generalization guarantees, more effective curvature representations, and applications beyond the settings considered here.

\backmatter

\section*{Acknowledgements}

This work was partly supported by the Agence Nationale de la Recherche (ANR) with the project ANR-23-CE48-0011-01. 

\bigskip
\begin{center}
$-$
\end{center}
\bigskip


\FloatBarrier
\begin{appendices}
\renewcommand{\theHfigure}{appendix.\arabic{figure}}
\renewcommand{\theHtable}{appendix.\arabic{table}}
\renewcommand{\theHequation}{appendix.\arabic{equation}}

\section{A Kernel method variant}\label{app.1}

We present here a variant of the constrained Kernel methods reported, e.g., in~\citep{aubin2022handling,muzellec2021learning}. We also take the opportunity to review the original works briefly and discuss constrained Gaussian Processes. 

Let $f: \reals^d \to \reals$ be the convex function to estimate. Let $f_i$ denote the function value at $x_i\in\reals^d$. Further, let $y_i = f(x_i) + \epsilon_i$, $\epsilon_i \sim \mathcal{N}(0, \sigma^2)$ be the noisy measurements of the function at $x_i$ (with zero-mean Gaussian noise with variance $\sigma^2$). We consider $n$ data points $\{x_i, y_i\}$. 

Constrained Gaussian Processes relax the convexity constraints at every point and interpret the unknown function as a sample path of a Gaussian process (GP)~\citep{Wang2016}. In one dimension, the approach consists of deriving the kernel representation twice to expose the second derivative of the sample path, \emph{at selected locations}. Then, one generates a truncated normal distribution (with lower bound $\mu$ and upper bound $L$) to impose the functional constraints at these selected points.  From there, one can generate an estimator that is ``practically'' convex. The details are reported in~\cite{Wang2016}. The approach is reasonable in one dimension. In higher dimensions, generating a truncated normal distribution of the eigenvalues of the Hessian at selected locations is rather cumbersome and not computationally viable. 

\begin{figure}[!t]
\centering
\includegraphics[width=0.76\textwidth,trim=8bp 9bp 7bp 8bp,clip]{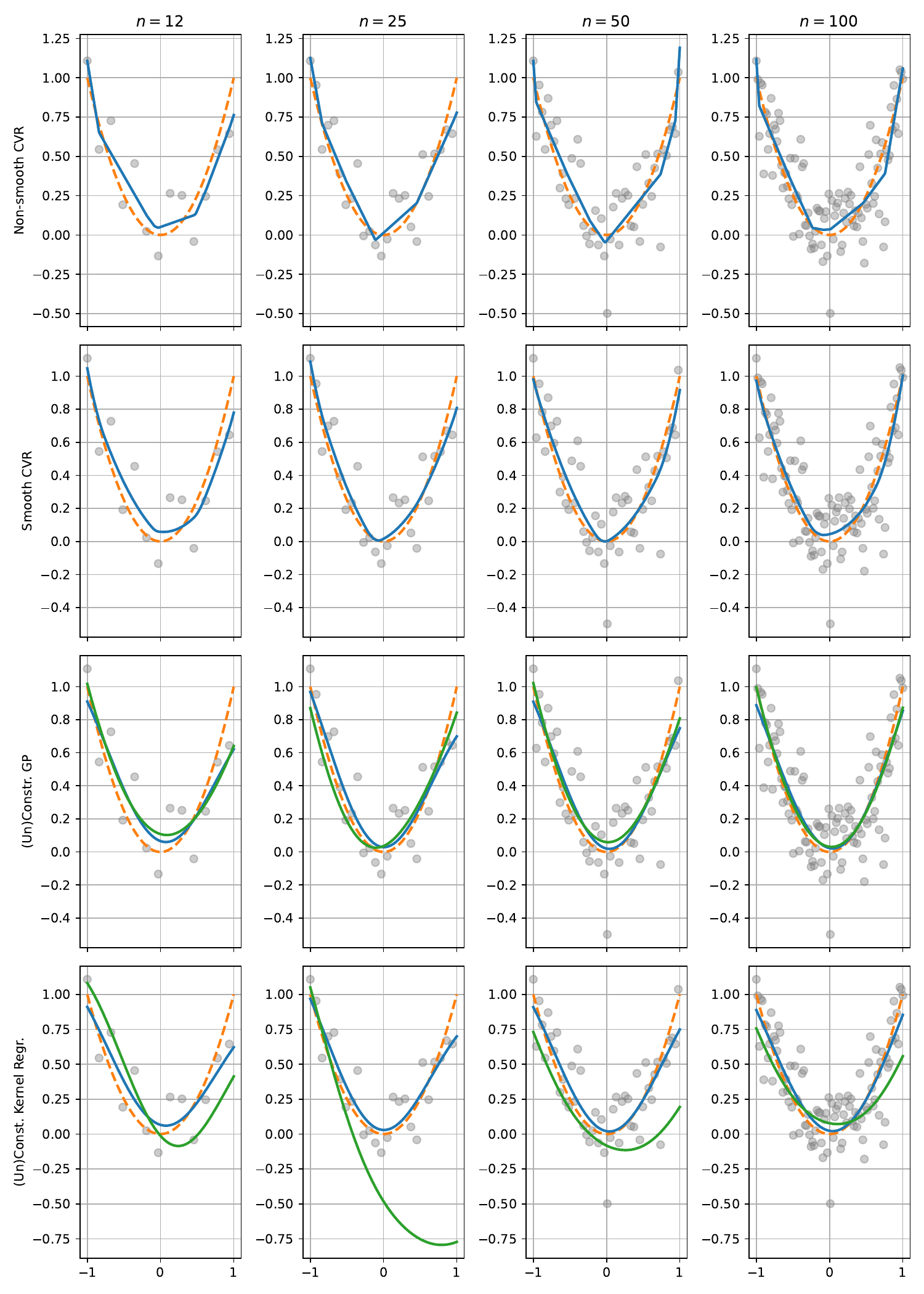}
\caption{Reconstruction of the convex function $f(x) = x^2$ in one dimension with $n$ noisy points $\sigma = 0.2$. For smooth strongly convex regression $\mu=1, L = 5$. GPs and kernel methods use a square exponential kernel, in both cases the number of constraint points is $s = \lfloor \sqrt{n} \rfloor$, for both GP and kernels blue lines are unconstrained, green are constrained. }
\label{fig.kernel.1}
\end{figure}

\begin{figure}[!t]
\centering
\includegraphics[width=0.76\textwidth,trim=8bp 9bp 7bp 8bp,clip]{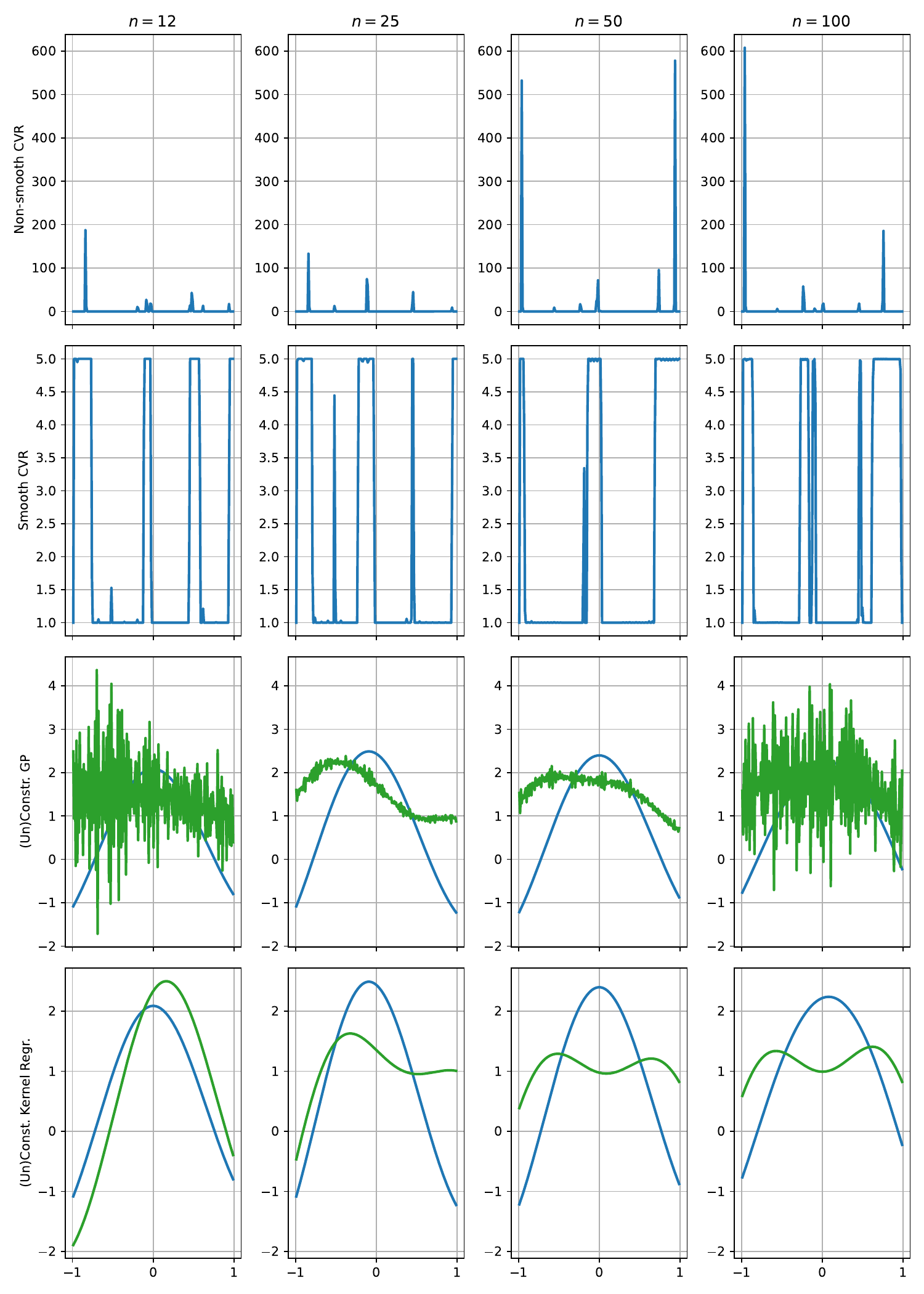}
\caption{Hessian of the reconstructed convex function $f(x) = x^2$ in one dimension with $n$ noisy points $\sigma = 0.2$.  For smooth strongly convex regression $\mu=1, L = 5$. GPs and kernel methods use a square exponential kernel, in both cases the number of constraint points is $s = \lfloor \sqrt{n} \rfloor$, for both GP and kernels blue lines are unconstrained, green are constrained. }
\label{fig.kernel.2}
\end{figure}

Kernel methods assume that the function $f$ to be estimated belongs to a Reproducing Kernel Hilbert Space (RKHS) with a given kernel $\kappa$, i.e., $f \in \mathcal{H}_\kappa$. The problem of finding $f$ can be then formulated as a Kernel Ridge Regression (KRR),
\begin{equation*}
    \min_{f \in \mathcal{H}_\kappa} \, \mathcal{L}(f, \{x_i, y_i\}) + \lambda \Omega(\|f\|_{\mathcal{H}_k}), \quad \textrm{subject to: } f \in \mathcal{C},   
\end{equation*}
where $\mathcal{L}$ represents a suitable loss function, $\lambda>0$, $\Omega$ a suitable regularizer, and $\mathcal{C}$ the set of convex constraints. In fact, $\mathcal{C}$ has been modeled as 
$$
\mathcal{C} := \{f \in \mathcal{H}_\kappa | \mathrm{eig} (\nabla^2 f(x)) \in [\mu, L], \forall x \in \mathbb{R}^d\}.
$$ 
This constraint is infinite dimensional, and the KRR too. For computational considerations, we select a finite set of points \(\mathcal S=\{z_1,\ldots,z_s\}, z_i \in \mathbb R^d\), with \(s\ll n\), not necessarily coinciding with the training points. We impose convexity constraints on all distinct points in \(\mathcal S\). Further, we can decide to leave the constraint as an inequality (with possibly some tightening~\citep{aubin2022handling}), or imposing that the Hessian at selected points is a kernel sum-of-squares~\citep{muzellec2021learning}. In both cases, we can then transform the KRR as a finite-dimensional problem with a suitable representer theorem.  In both cases, the resulting problem is a large-scale semidefinite program, which does not scale well.  

In order to go beyond the semidefinite program curse of dimensionality, one can start from the constraint,
$$
\mathcal{C}' := \{f \in \mathcal{H}_\kappa | f(x) - f(y) - \langle D f(y), x- y\rangle \geq 0, \forall x, y \in \mathbb{R}^d\}.
$$
Here, we have indicated with $D$ the derivative operator acting on $f$. This constraint can also be modified to explicitly add $\mu$ and $L$, as in~\eqref{eq:smooth}. The problem with $\mathcal{C}'$ is that it features both $x, y$, and it is not trivial to adapt existing representer theorems based on $x$ only to it. 

For computational consideration, we propose here a kernel parametrization as,
$$
\hat{f}_{\alpha}(x) = \sum_{i=1}^{n} \alpha_i \kappa(x_i, x),
$$
and the finite-dimensional problem QP,

\begin{subequations}\label{qpk}
\begin{align}
\min_{\alpha \in \mathbb{R}^n}\quad &\sum_{i=1}^n \left[y_i-\sum_{j=1}^n\kappa(x_i,x_j)\alpha_j\right]^2+\frac{\lambda}{2}\alpha^\top K\alpha \\
\mathrm{subject~to:}\quad &\sum_{\ell=1}^n\kappa(x_j,x_\ell)\alpha_\ell
+\left\langle\sum_{\ell=1}^n\nabla_x\kappa(x_j,x_\ell)\alpha_\ell,x_i-x_j\right\rangle \notag\\
&\leq \sum_{\ell=1}^n\kappa(x_i,x_\ell)\alpha_\ell,\quad \forall\, i,j\in\mathcal{S},\ i\neq j.\label{base-constr_2}
\end{align} 
\end{subequations}
This is a QP in $n$ dimensions and $s(s-1)$ constraints (with $s$ the cardinality of $\mathcal{S})$. We have indicated with $K$ the kernel matrix. Importantly, since the kernel approximation is differentiable, we do not require (necessarily) to impose quadratic constraints to obtain a differentiable estimator, and we obtain a computationally cheap alternative to the smooth QCQP. If a Nystr\"om approximation is used with $m \ll n$ dimensions and $s \ll n$ constraints are used, then this is a QP in $m$ dimensions in $s(s-1)$ constraints. 

Although this could be attractive from a computational complexity angle, the practicality (and not strictness) of the convexity is still a major bottleneck in application. Note that (as said) the tightening of~\cite{aubin2022handling} is not easy to translate in our formulation. 

In Figures~\ref{fig.kernel.1}-\ref{fig.kernel.2}, we report simple numerical results to appreciate the different methods. We observe how kernel methods may be quite sensitive at the selection of hyper-parameters, constrained GPs quite noisy, and the optimal smooth convex regression rather assertive (almost either $\mu$ or $L$) in imposing upper and lower curvature bounds. The latter fact also suggests that, while it minimizes the empirical squared loss, smooth convex regression may not be the best \emph{on average} in noisy environments.

\FloatBarrier
\section{A Cutting plane algorithm for smooth strongly convex regression}\label{app.cuttingplane}

We briefly present here our adaptation of an algorithm presented in~\cite{bertsimas2021sparse} to smooth convex regression. The original algorithm was applied to general convex regression and its QP. Here we adapt it to the QCQP of smooth convex regression. Besides changing the constraints, we introduce a new method to initialize the constraint set via $k$-nearest neighbors search.

We start by recalling our setting. Let
$
\mathcal D := \{(x_i,y_i)\}_{i=1}^n, x_i\in\mathbb R^d, y_i\in\mathbb R
$,  be a collection of observed samples.
We seek a function $
f\in\mathcal F_{\mu,L}(\mathbb R^d)$, where $\mathcal F_{\mu,L}(\mathbb R^d)$ denotes the class of $L$-smooth and $\mu$-strongly convex functions.

For each sample point $x_i$, define the variables $
f_i := f(x_i), g_i := \nabla f(x_i), i=1,\dots,n$. 

The smooth strongly convex regression problem with squared loss is
\begin{equation}
\label{eq:reg-qcqp}
\begin{aligned}
\min_{\{f_i,g_i\}_{i=1}^n}
\quad &
\sum_{i=1}^n (f_i-y_i)^2
\\
\mathrm{s.t.}
\quad &
f_i - f_j - g_j^\top (x_i-x_j)
\\
&\qquad \ge\;\frac{1}{2(1-\mu/L)}
\Biggl(\frac{1}{L}\|g_i-g_j\|_2^2+\mu\|x_i-x_j\|_2^2 \\
&\hspace{35mm}-\frac{2\mu}{L}(g_j-g_i)^\top(x_j-x_i)\Biggr),
\\
&\qquad\forall\; (i,j)\in\{1,\dots,n\}^2,\; i\neq j.
\end{aligned}
\end{equation}

Directly solving \eqref{eq:reg-qcqp} requires imposing
$O(n^2)$ interpolation constraints. To reduce the size of the optimization
problem, we use a lazy constraint generation strategy that maintains only a
subset of active constraints and adds violated constraints when needed. This strategy is inspired by~\cite{bertsimas2021sparse}.

For each ordered pair $(i,j)$, define the interpolation residual
\begin{equation*}
\begin{aligned}
r_{ij}(f,g)
:={}&
f_i-f_j-g_j^\top(x_i-x_j)
\\
&-
\frac{1}{2(1-\mu/L)}
\left(
\frac{1}{L}\|g_i-g_j\|_2^2
+\mu\|x_i-x_j\|_2^2
-\frac{2\mu}{L}(g_j-g_i)^\top(x_j-x_i)
\right).
\end{aligned}
\end{equation*}
Thus, the interpolation constraint associated with $(i,j)$ is satisfied if
$r_{ij}(f,g)\geq0$.

Algorithm~\ref{alg:ssc-cutting-plane} starts from a small active constraint
set and repeatedly solves the corresponding restricted QCQP. At each
iteration, for every $i$, we identify the most violated constraint over
$j\neq i$ and add it to the active set whenever its residual is below
$-\varepsilon$. The procedure terminates when no such violated constraint
remains, yielding an $\varepsilon$-feasible solution to the full problem.

\begin{algorithm}[!htbp]
\caption{Lazy constraint generation for smooth strongly convex regression}
\label{alg:ssc-cutting-plane}
\footnotesize
\setlength{\abovedisplayskip}{2pt}
\setlength{\belowdisplayskip}{2pt}
\setlength{\abovedisplayshortskip}{2pt}
\setlength{\belowdisplayshortskip}{2pt}
\setlength{\jot}{2pt}
\begin{algorithmic}[1]

\Require
Data $\{(x_i,y_i)\}_{i=1}^n$,
smoothness $L$,
strong convexity $\mu$,
tolerance $\varepsilon>0$.

\Ensure
An $\varepsilon$-feasible solution
$(f^\star,g^\star)$.

\State Initialize the active set $\mathcal T_0\subset\{(i,j):i\neq j\}$ using
Algorithm~\ref{alg:knn-initialization}.
\State Set $k\gets0$, success $\gets 0$.

\While{success $=0$}

    \State Solve the restricted master problem:
    \begin{equation*}
    \begin{aligned}
    (f^k,g^k)\in
    \arg\min_{\{f_i,g_i\}}
    \quad &
    \sum_{i=1}^n (f_i-y_i)^2
    \\
    \mathrm{s.t.}
    \quad &
    r_{ij}(f,g)\ge0,
    \qquad
    \forall (i,j)\in\mathcal T_k.
    \end{aligned}
    \end{equation*}

    \State Set $\mathcal V_k\gets\emptyset$.
    \For{$i=1,\dots,n$}
        \State Solve the separation problem
        \[
        j(i) \in \arg\min_{j\neq i} r_{ij}(f^k,g^k).
        \]
        \If{$r_{i\,j(i)}(f^k,g^k)<-\varepsilon$}
            \State Add violated constraint:
            \[
            \mathcal V_k \gets \mathcal V_k \cup \{(i,j(i))\}.
            \]
        \EndIf
    \EndFor
    \If{$\mathcal V_k=\emptyset$}
        \State success $\gets1$.
    \Else
        \State Update active set:
        \[
        \mathcal T_{k+1} \gets \mathcal T_k \cup \mathcal V_k.
        \]
        \State $k\gets k+1$.
    \EndIf
\EndWhile
\State \Return $(f^k,g^k)$.

\end{algorithmic}
\end{algorithm}

As long as all violated constraints are eventually generated, the initial active set does not affect the feasible set or the optimal value of full problem. However, its choice can affect the number of restricted QCQPs solved before termination, as well as the size of these subproblems. In the paper of~\cite{bertsimas2021sparse}, several techniques are proposed and evaluated to generate such set. All define a notion of distance and span the space in some way (e.g., via a spanning path). Here, we have found that a (not originally proposed) $k$-nearest-neighbor search performs best in terms of both running time and accuracy with respect to other techniques. We note that \cite{senapati2026convex} use $K$-nearest-neighbour
constraints in a different role: there, the restricted constraint set
defines the estimator itself (a relaxation, with statistical guarantees),
whereas here it only initializes the active set, and the cutting-plane loop
keeps adding violated constraints until the full smooth strongly convex
problem is solved to tolerance $\varepsilon$. 

We therefore initialize the active set using local neighborhoods in the input space. Specifically, 
Algorithm~\ref{alg:knn-initialization} constructs the initial active set from local neighborhoods in the input space. For each sample $x_i$, it selects the $k$-nearest neighbors and adds the ordered pairs $(i,j)$ and $(j,i)$ for every selected neighbor $x_j$. The resulting set provides the initial interpolation constraints for subsequent constraint generation iterations.

\begin{algorithm}[!htbp]
\caption{$k$-Nearest Neighbors initialization of active set}
\label{alg:knn-initialization}
\footnotesize
\setlength{\abovedisplayskip}{2pt}
\setlength{\belowdisplayskip}{2pt}
\setlength{\abovedisplayshortskip}{2pt}
\setlength{\belowdisplayshortskip}{2pt}
\setlength{\jot}{2pt}
\begin{algorithmic}[1]
\Require Data points $\{x_i\}_{i=1}^n$, neighborhood size $k$
\Ensure Initial active pair set $\mathcal{P}$

\State $k \leftarrow \min(k, n-1)$

\For{$i = 1$ to $n$}
    \State Compute distances $d_{ij} = \|x_i - x_j\|$ for all $j \neq i$
    \State Sort $\{d_{ij}\}_{j \neq i}$ in ascending order
    \State Define:
    \[
    \mathcal{N}_k(i)
    =
    \{ j_1,\dots,j_k \mid d_{i j_1} \le \cdots \le d_{i j_k} \}
    \]
\EndFor

\State $\mathcal{P} \leftarrow \emptyset$

\For{$i = 1$ to $n$}
    \For{$j \in \mathcal{N}_k(i)$}
        \State $\mathcal{P} \leftarrow \mathcal{P} \cup \{(i,j), (j,i)\}$
    \EndFor
\EndFor

\State $\mathcal{P} \leftarrow \text{unique}(\mathcal{P})$

\State \Return $\mathcal{P}$
\end{algorithmic}
\end{algorithm}

\FloatBarrier
\section{RoNCA-ICNN training Algorithm}
\label{app.ronca}

We explain here more in detail the training procedure for RoNCA-ICNN. In particular, we specifically mention that we use Softplus to enforce the nonnegativity constraints. 

We describe the training procedure for the row-normalized curvature-augmented ICNN (RoNCA-ICNN).  The curvature features are defined by $g_A(x)=(Ax)^{\odot 2}$ where the rows of the trainable matrix $A$ are normalized to have unit Euclidean norm. This normalization controls the scale of the quadratic features while allowing their directions to be learned from data. Moreover, the weight matrices $W_k$ and $V_k$ are parameterized through the elementwise Softplus function to ensure nonnegativity, whereas the affine parameters remain unrestricted.

The model is then trained by minimizing the empirical loss via first-order optimization, while maintaining the row-normalization and nonnegativity constraints throughout training. The complete procedure is summarized in Algorithm~\ref{alg:RoNCA-ICNN}.

\begin{algorithm}[!htbp]
\caption{Training of the row-normalized RoNCA-ICNN}
\label{alg:RoNCA-ICNN}
\footnotesize
\setlength{\abovedisplayskip}{2pt}
\setlength{\belowdisplayskip}{2pt}
\setlength{\abovedisplayshortskip}{2pt}
\setlength{\belowdisplayshortskip}{2pt}
\setlength{\jot}{2pt}
\begin{algorithmic}[1]

\Require
Dataset $\mathcal{D}=\{(x_i,y_i)\}_{i=1}^M$,
loss function $\ell(\cdot, \cdot)$,
learning rate $\eta$,
mini-batch size $B$

\Ensure
Trained RoNCA-ICNN $f_{\phi}$

\State Initialize unconstrained parameters
$\widetilde{\theta}=\{\widetilde{W}_k,\widetilde{V}_k,U_k,b_k,\widetilde{A}\}$,
with nonzero rows of $\widetilde{A}$.

\For{each optimization step}

    \State Sample a mini-batch
    $\mathcal{B}\subset\mathcal{D}$ with
    $|\mathcal{B}|=B$.

    \State Normalize the rows of $\widetilde{A}$:
    \[a_\ell\leftarrow\frac{\widetilde{a}_\ell}{\|\widetilde{a}_\ell\|_2},
    \quad \ell=1,\ldots,m,\qquad
    \text{and set } A=\begin{bmatrix}a_1^\top\\\vdots\\a_m^\top\end{bmatrix}.\]

    \State Enforce nonnegativity through the softplus reparameterization:\newline
    $W_k\leftarrow\operatorname{softplus}(\widetilde{W}_k),\qquad
    V_k\leftarrow\operatorname{softplus}(\widetilde{V}_k)$.

    \State For each $x_i$ in the mini-batch, compute $g_A(x_i)=(Ax_i)^{\odot 2}$.

    \State Evaluate the RoNCA-ICNN:
    $\hat y_i=f_{\phi}^{\theta}(x_i)=\operatorname{RoNCA\mbox{-}ICNN}\big(x_i;A,\{W_k,V_k,U_k,b_k\}\big)$.

    \State Compute the mini-batch empirical loss:
    $\mathcal{L}_{\mathcal B}(\widetilde{\theta})=\frac{1}{|\mathcal B|}
    \sum_{(x_i,y_i)\in\mathcal B}\ell\big(f_{\widetilde{\theta}}(x_i),y_i\big)$.
    
    \State Update the unconstrained parameters:
    $\widetilde{\theta}\leftarrow\operatorname{OptimizerStep}\left(
    \widetilde{\theta},\nabla_{\widetilde{\theta}}\mathcal{L}_{\mathcal B}(\widetilde{\theta}),\eta\right)$.

\EndFor

\State \Return $f_{\phi}$

\end{algorithmic}
\end{algorithm}

\clearpage
\section[Extra plots for the squared-norm target function]{Extra plots for Section~\ref{sec:nn-comparison} for \texorpdfstring{$\|x\|^2$}{||x||²} target function}
\label{graph:square_target}

\begin{figure}[!htbp]
  \centering
  \includegraphics[width=0.66\textwidth,trim=4bp 6bp 4bp 3bp,clip]{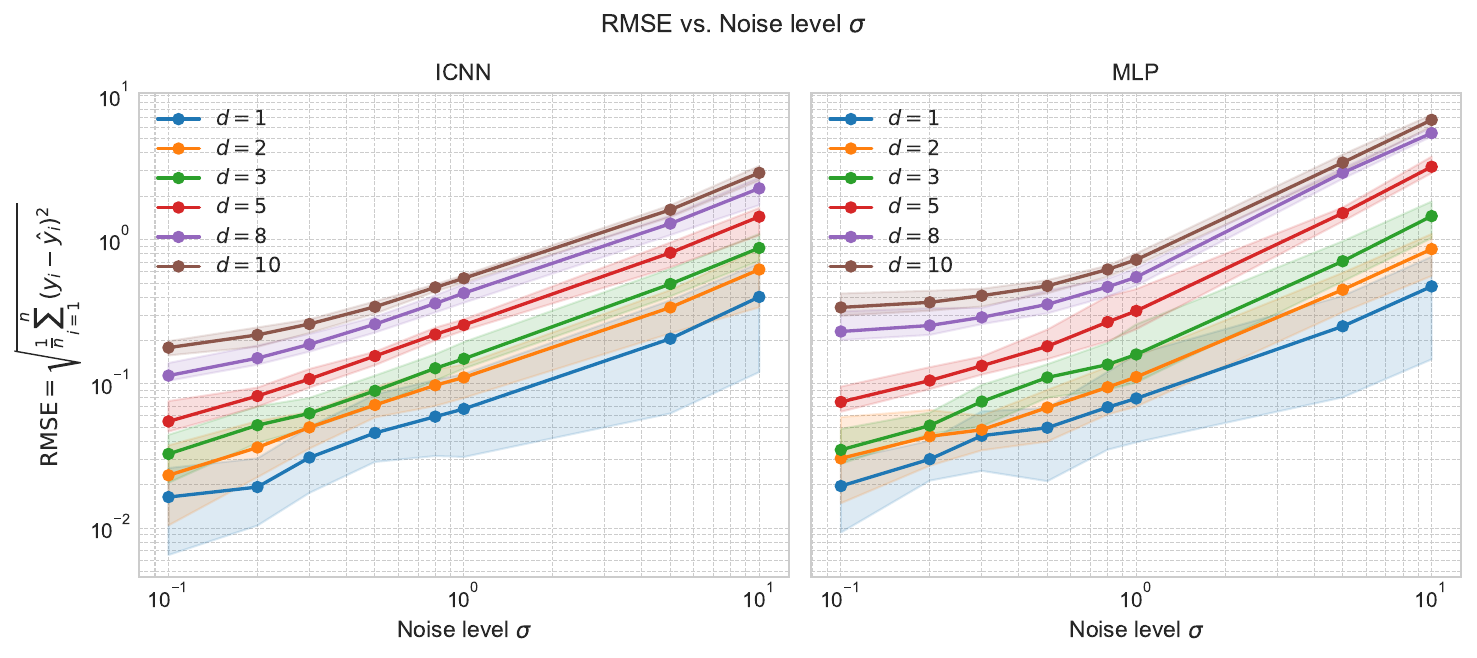}\\[2pt]
  \includegraphics[width=0.66\textwidth,trim=4bp 6bp 4bp 3bp,clip]{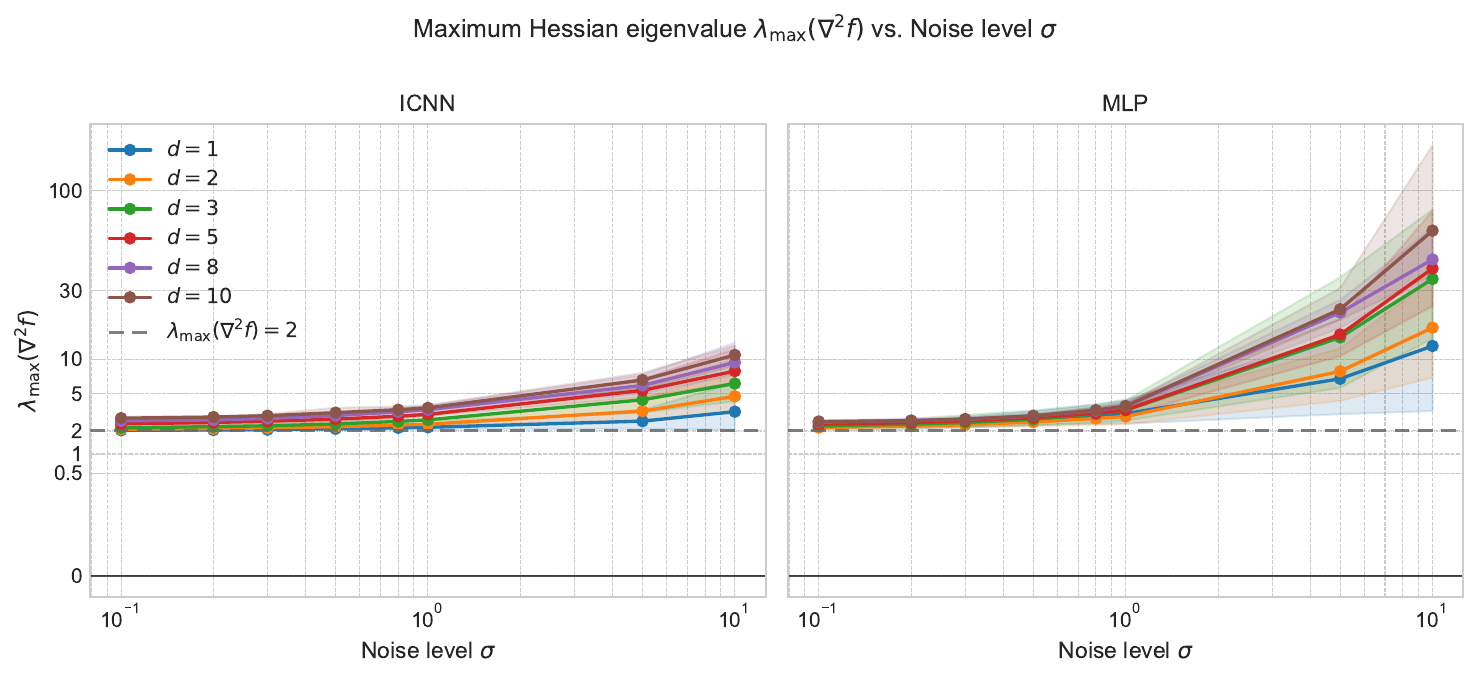}\\[2pt]
  \includegraphics[width=0.66\textwidth,trim=4bp 6bp 4bp 3bp,clip]{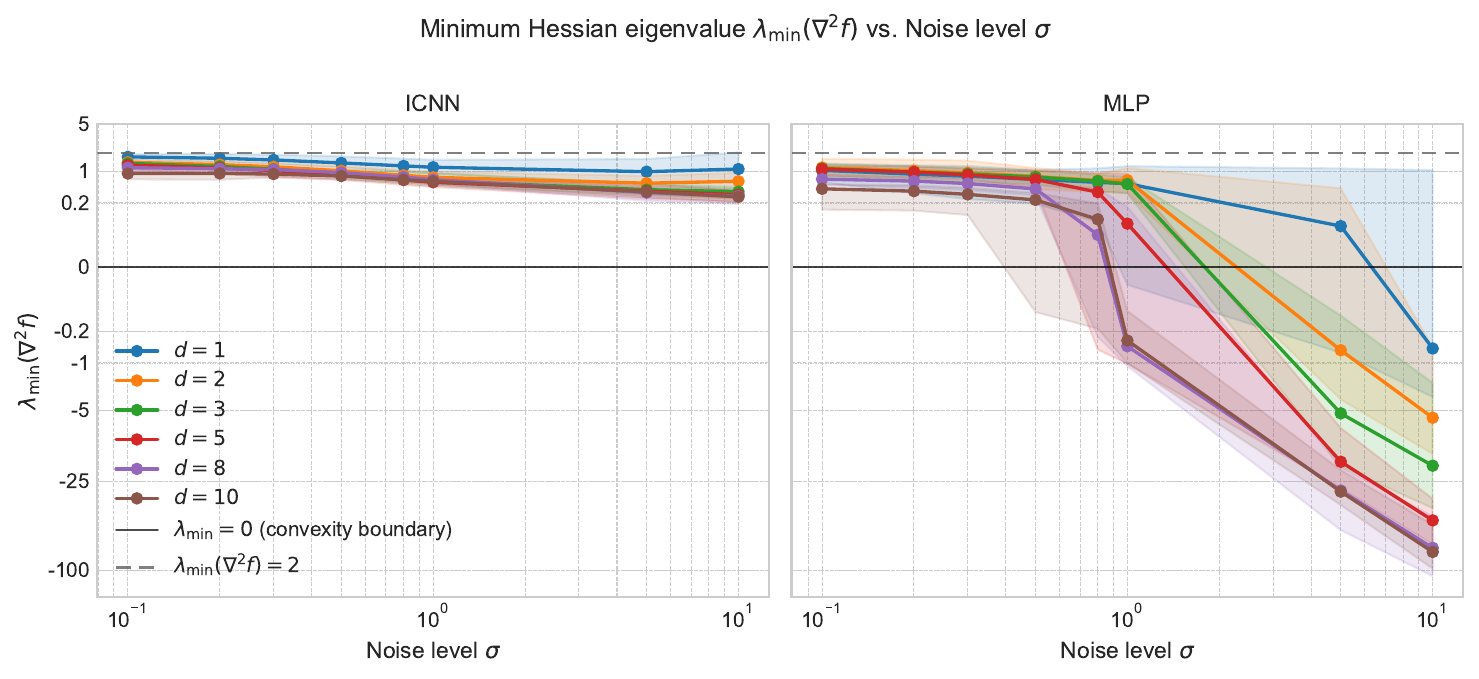}\\[2pt]
  \includegraphics[width=0.66\textwidth,trim=4bp 6bp 4bp 3bp,clip]{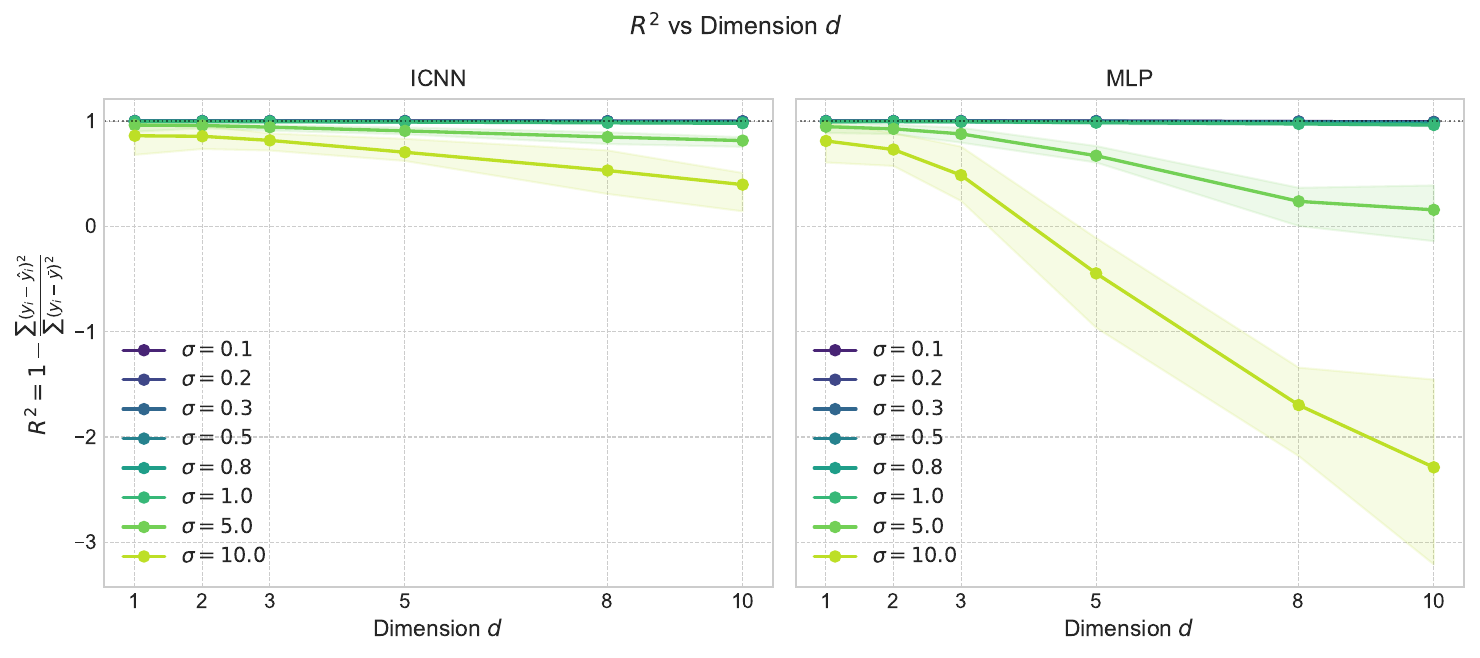}
  \caption{Performance comparison between ICNN and MLP under varying noise 
           levels $\sigma$ and dimensions $d$ for $f(x) = \|x\|^2$.}
  \label{fig:all}
\end{figure}

See Figure~\ref{fig:all}. 

\FloatBarrier
\section{Comparison tables}
\label{app:long-tables}


This section provides detailed numerical comparisons of the methods considered in our experiments. We report the results for different target functions and input dimensions, using 10000 test points for each setting. The RoNCA-ICNN results correspond
to the row-normalized variant (RoNCA-ICNN). 



\begingroup
\footnotesize
\setlength{\tabcolsep}{1pt}
\renewcommand{\arraystretch}{1.08}
\setlength\LTleft{\fill}
\setlength\LTright{\fill}
\begin{longtable}{@{}c c l c c c c@{}}
\caption{
Comparison of ICNN, SOC-ICNN, RoNCA-ICNN, Sparse Convex Regression (Sparse CR), and Smooth Convex Regression
(Smooth CR--CP) for the quadratic target $f(x)=\|x\|_2^2$.
Results are reported as mean $\pm$ standard deviation across successful runs out of 10 independent trials (listed under the "Success" column). Success means that the estimation was achieved within the imparted time budget of 1000 seconds.  
The gradient metric measures
$\max_{x\in\mathcal{D}_{\mathrm{test}}}
\|\nabla\hat f(x)\|_2$.
A dash ($-$) indicates that no successful run was obtained.
}

\label{tab:five_method_comparison_portrait} \\
\toprule
Dimension & $n_{\mathrm{train}}$ & Method & Success & Test MSE & Time (s) & $\sup\|\nabla\hat f\|_2$ \\
\midrule
\endfirsthead
\multicolumn{7}{c}{\tablename~\thetable\ -- continued from previous page} \\
\toprule
Dimension & $n_{\mathrm{train}}$ & Method & Success & Test MSE & Time (s) & $\sup\|\nabla\hat f\|_2$ \\
\midrule
\endhead
\midrule
\multicolumn{7}{r}{Continued on next page} \\
\endfoot
\bottomrule
\endlastfoot

\multirow{5}{*}{$1$} & \multirow{5}{*}{500} & ICNN & $10/10$ & $4.412\times10^{-4}\pm4.524\times10^{-4}$ & $\mathbf{18.51\pm4.076}$ & $3.811\pm0.1502$ \\*
& & SOC-ICNN & $10/10$ & $1.445\times10^{-4}\pm7.085\times10^{-5}$ & $19.35\pm6.437$ & $3.957\pm0.05795$ \\*
& & RoNCA-ICNN & $10/10$ & $\mathbf{9.647\times10^{-5}\pm6.525\times10^{-5}}$ & $18.52\pm5.232$ & $3.974\pm0.02259$ \\*
& & Sparse CR & $10/10$ & $3.779\times10^{-4}\pm6.438\times10^{-5}$ & $52.92\pm16.37$ & $5.333\pm1.101$ \\*
& & Smooth CR--CP & $10/10$ & $1.190\times10^{-4}\pm6.409\times10^{-5}$ & $258.4\pm46.06$ & $4.015\pm0.03786$ \\
\cmidrule(lr){1-7}

\multirow{5}{*}{$1$} & \multirow{5}{*}{1000} & ICNN & $10/10$ & $2.177\times10^{-4}\pm1.356\times10^{-4}$ & $36.96\pm12.03$ & $3.832\pm0.1067$ \\*
& & SOC-ICNN & $10/10$ & $1.134\times10^{-4}\pm3.372\times10^{-5}$ & $\mathbf{32.19\pm9.307}$ & $3.934\pm0.1131$ \\*
& & RoNCA-ICNN & $10/10$ & $\mathbf{6.360\times10^{-5}\pm2.296\times10^{-5}}$ & $33.36\pm6.588$ & $3.982\pm0.02135$ \\*
& & Sparse CR & $10/10$ & $2.140\times10^{-4}\pm5.104\times10^{-5}$ & $203.8\pm36.05$ & $5.022\pm1.792$ \\*
& & Smooth CR--CP & $8/10$ & $7.227\times10^{-5}\pm2.179\times10^{-5}$ & $773.9\pm66.82$ & $4.008\pm0.04321$ \\
\cmidrule(lr){1-7}

\multirow{5}{*}{$1$} & \multirow{5}{*}{2000} & ICNN & $10/10$ & $1.162\times10^{-4}\pm1.016\times10^{-4}$ & $\mathbf{53.63\pm11.80}$ & $3.919\pm0.08349$ \\*
& & SOC-ICNN & $10/10$ & $7.789\times10^{-5}\pm1.817\times10^{-5}$ & $59.38\pm7.830$ & $3.854\pm0.09749$ \\*
& & RoNCA-ICNN & $10/10$ & $\mathbf{3.988\times10^{-5}\pm1.993\times10^{-5}}$ & $60.96\pm9.836$ & $3.985\pm0.04929$ \\*
& & Sparse CR & $10/10$ & $1.131\times10^{-4}\pm2.566\times10^{-5}$ & $629.6\pm76.61$ & $4.664\pm1.611$ \\*
& & Smooth CR--CP & $0/10$ & $-$ & $-$ & $-$ \\
\cmidrule(lr){1-7}

\multirow{5}{*}{$1$} & \multirow{5}{*}{5000} & ICNN & $10/10$ & $3.593\times10^{-5}\pm2.090\times10^{-5}$ & $\mathbf{128.2\pm17.22}$ & $3.970\pm0.1032$ \\*
& & SOC-ICNN & $10/10$ & $5.240\times10^{-5}\pm1.033\times10^{-5}$ & $134.4\pm13.98$ & $3.800\pm0.08253$ \\*
& & RoNCA-ICNN & $10/10$ & $\mathbf{2.128\times10^{-5}\pm1.359\times10^{-5}}$ & $138.4\pm18.35$ & $3.993\pm0.02065$ \\*
& & Sparse CR & $0/10$ & $-$ & $-$ & $-$ \\*
& & Smooth CR--CP & $0/10$ & $-$ & $-$ & $-$ \\
\cmidrule(lr){1-7}

\multirow{5}{*}{$1$} & \multirow{5}{*}{10000} & ICNN & $10/10$ & $\mathbf{1.452\times10^{-5}\pm8.871\times10^{-6}}$ & $186.6\pm40.35$ & $3.952\pm0.05519$ \\*
& & SOC-ICNN & $10/10$ & $2.782\times10^{-5}\pm7.482\times10^{-6}$ & $\mathbf{177.7\pm17.66}$ & $3.828\pm0.06000$ \\*
& & RoNCA-ICNN & $10/10$ & $1.711\times10^{-5}\pm1.830\times10^{-5}$ & $220.4\pm33.15$ & $3.989\pm0.05245$ \\*
& & Sparse CR & $0/10$ & $-$ & $-$ & $-$ \\*
& & Smooth CR--CP & $0/10$ & $-$ & $-$ & $-$ \\
\cmidrule(lr){1-7}

\multirow{5}{*}{$1$} & \multirow{5}{*}{20000} & ICNN & $10/10$ & $\mathbf{1.093\times10^{-5}\pm4.870\times10^{-6}}$ & $\mathbf{336.8\pm36.67}$ & $3.932\pm0.04134$ \\*
& & SOC-ICNN & $10/10$ & $1.460\times10^{-5}\pm2.785\times10^{-6}$ & $339.6\pm29.80$ & $3.882\pm0.07105$ \\*
& & RoNCA-ICNN & $10/10$ & $1.610\times10^{-5}\pm1.194\times10^{-5}$ & $428.3\pm40.03$ & $3.965\pm0.06019$ \\*
& & Sparse CR & $0/10$ & $-$ & $-$ & $-$ \\*
& & Smooth CR--CP & $0/10$ & $-$ & $-$ & $-$ \\

\midrule
\multirow{5}{*}{$2$} & \multirow{5}{*}{500} & ICNN & $10/10$ & $1.054\times10^{-2}\pm4.404\times10^{-3}$ & $14.63\pm3.264$ & $4.804\pm0.2018$ \\*
& & SOC-ICNN & $10/10$ & $3.997\times10^{-4}\pm2.708\times10^{-4}$ & $12.92\pm1.990$ & $5.541\pm0.07404$ \\*
& & RoNCA-ICNN & $10/10$ & $\mathbf{1.471\times10^{-4}\pm5.557\times10^{-5}}$ & $14.96\pm1.974$ & $5.604\pm0.02805$ \\*
& & Sparse CR & $10/10$ & $2.898\times10^{-3}\pm2.959\times10^{-4}$ & $\mathbf{7.315\pm3.321}$ & $7.907\pm1.284$ \\*
& & Smooth CR--CP & $10/10$ & $2.412\times10^{-4}\pm6.586\times10^{-5}$ & $523.8\pm43.68$ & $5.676\pm0.03562$ \\
\cmidrule(lr){1-7}

\multirow{5}{*}{$2$} & \multirow{5}{*}{1000} & ICNN & $10/10$ & $7.301\times10^{-3}\pm4.944\times10^{-3}$ & $24.60\pm6.732$ & $4.798\pm0.3763$ \\*
& & SOC-ICNN & $10/10$ & $3.137\times10^{-4}\pm6.680\times10^{-5}$ & $\mathbf{19.92\pm4.084}$ & $5.510\pm0.08273$ \\*
& & RoNCA-ICNN & $10/10$ & $\mathbf{1.119\times10^{-4}\pm8.829\times10^{-5}}$ & $22.61\pm3.197$ & $5.617\pm0.02918$ \\*
& & Sparse CR & $10/10$ & $1.630\times10^{-3}\pm2.645\times10^{-4}$ & $54.58\pm29.63$ & $8.869\pm1.104$ \\*
& & Smooth CR--CP & $0/10$ & $-$ & $-$ & $-$ \\
\cmidrule(lr){1-7}

\multirow{5}{*}{$2$} & \multirow{5}{*}{2000} & ICNN & $10/10$ & $2.872\times10^{-3}\pm1.917\times10^{-3}$ & $36.56\pm4.981$ & $5.029\pm0.2303$ \\*
& & SOC-ICNN & $10/10$ & $3.522\times10^{-4}\pm1.351\times10^{-4}$ & $\mathbf{35.80\pm4.678}$ & $5.445\pm0.1041$ \\*
& & RoNCA-ICNN & $10/10$ & $\mathbf{8.189\times10^{-5}\pm5.341\times10^{-5}}$ & $48.39\pm3.063$ & $5.592\pm0.04026$ \\*
& & Sparse CR & $10/10$ & $9.226\times10^{-4}\pm1.086\times10^{-4}$ & $218.7\pm54.33$ & $9.798\pm1.005$ \\*
& & Smooth CR--CP & $0/10$ & $-$ & $-$ & $-$ \\
\cmidrule(lr){1-7}

\multirow{5}{*}{$2$} & \multirow{5}{*}{5000} & ICNN & $10/10$ & $1.166\times10^{-3}\pm6.965\times10^{-4}$ & $\mathbf{87.95\pm7.270}$ & $5.119\pm0.1200$ \\*
& & SOC-ICNN & $10/10$ & $2.587\times10^{-4}\pm6.465\times10^{-5}$ & $91.89\pm12.07$ & $5.340\pm0.1425$ \\*
& & RoNCA-ICNN & $10/10$ & $\mathbf{1.005\times10^{-4}\pm4.324\times10^{-5}}$ & $100.5\pm10.16$ & $5.585\pm0.07206$ \\*
& & Sparse CR & $0/10$ & $-$ & $-$ & $-$ \\*
& & Smooth CR--CP & $0/10$ & $-$ & $-$ & $-$ \\
\cmidrule(lr){1-7}

\multirow{5}{*}{$2$} & \multirow{5}{*}{10000} & ICNN & $10/10$ & $2.445\times10^{-4}\pm6.449\times10^{-5}$ & $\mathbf{134.8\pm12.94}$ & $5.338\pm0.07577$ \\*
& & SOC-ICNN & $10/10$ & $1.547\times10^{-4}\pm3.817\times10^{-5}$ & $144.3\pm21.66$ & $5.399\pm0.1517$ \\*
& & RoNCA-ICNN & $10/10$ & $\mathbf{5.097\times10^{-5}\pm1.790\times10^{-5}}$ & $174.7\pm15.02$ & $5.597\pm0.03162$ \\*
& & Sparse CR & $0/10$ & $-$ & $-$ & $-$ \\*
& & Smooth CR--CP & $0/10$ & $-$ & $-$ & $-$ \\
\cmidrule(lr){1-7}

\multirow{5}{*}{$2$} & \multirow{5}{*}{20000} & ICNN & $10/10$ & $1.037\times10^{-4}\pm2.355\times10^{-5}$ & $278.0\pm29.80$ & $5.435\pm0.07909$ \\*
& & SOC-ICNN & $10/10$ & $1.013\times10^{-4}\pm2.762\times10^{-5}$ & $\mathbf{273.7\pm32.44}$ & $5.409\pm0.1099$ \\*
& & RoNCA-ICNN & $10/10$ & $\mathbf{3.148\times10^{-5}\pm2.693\times10^{-5}}$ & $335.5\pm44.70$ & $5.595\pm0.09030$ \\*
& & Sparse CR & $0/10$ & $-$ & $-$ & $-$ \\*
& & Smooth CR--CP & $0/10$ & $-$ & $-$ & $-$ \\

\midrule
\multirow{5}{*}{$5$} & \multirow{5}{*}{500} & ICNN & $10/10$ & $1.070\times10^{-1}\pm2.052\times10^{-2}$ & $16.64\pm3.345$ & $5.836\pm0.1504$ \\*
& & SOC-ICNN & $10/10$ & $1.830\times10^{-3}\pm4.342\times10^{-4}$ & $14.16\pm3.984$ & $8.037\pm0.1610$ \\*
& & RoNCA-ICNN & $10/10$ & $\mathbf{5.234\times10^{-4}\pm1.108\times10^{-4}}$ & $15.70\pm2.438$ & $8.220\pm0.1597$ \\*
& & Sparse CR & $10/10$ & $4.784\times10^{-1}\pm2.439\times10^{-2}$ & $\mathbf{1.284\pm0.4530}$ & $6.010\pm0.1601$ \\*
& & Smooth CR--CP & $10/10$ & $1.257\times10^{-3}\pm1.226\times10^{-4}$ & $510.1\pm19.75$ & $8.326\pm0.1691$ \\
\cmidrule(lr){1-7}

\multirow{5}{*}{$5$} & \multirow{5}{*}{1000} & ICNN & $10/10$ & $8.990\times10^{-2}\pm1.109\times10^{-2}$ & $24.28\pm5.565$ & $5.868\pm0.08020$ \\*
& & SOC-ICNN & $10/10$ & $1.364\times10^{-3}\pm4.015\times10^{-4}$ & $26.04\pm5.753$ & $8.055\pm0.1770$ \\*
& & RoNCA-ICNN & $10/10$ & $\mathbf{2.600\times10^{-4}\pm7.788\times10^{-5}}$ & $29.54\pm6.357$ & $8.224\pm0.1631$ \\*
& & Sparse CR & $10/10$ & $2.739\times10^{-1}\pm6.751\times10^{-3}$ & $\mathbf{3.988\pm1.251}$ & $6.396\pm0.1968$ \\*
& & Smooth CR--CP & $0/10$ & $-$ & $-$ & $-$ \\
\cmidrule(lr){1-7}

\multirow{5}{*}{$5$} & \multirow{5}{*}{2000} & ICNN & $10/10$ & $7.098\times10^{-2}\pm2.710\times10^{-2}$ & $41.87\pm8.044$ & $6.184\pm0.4147$ \\*
& & SOC-ICNN & $10/10$ & $6.264\times10^{-3}\pm4.865\times10^{-3}$ & $42.01\pm9.804$ & $7.862\pm0.08780$ \\*
& & RoNCA-ICNN & $10/10$ & $\mathbf{1.927\times10^{-4}\pm5.099\times10^{-5}}$ & $48.48\pm7.891$ & $8.233\pm0.1042$ \\*
& & Sparse CR & $10/10$ & $1.588\times10^{-1}\pm4.299\times10^{-3}$ & $\mathbf{15.35\pm2.307}$ & $6.828\pm0.3142$ \\*
& & Smooth CR--CP & $0/10$ & $-$ & $-$ & $-$ \\
\cmidrule(lr){1-7}

\multirow{5}{*}{$5$} & \multirow{5}{*}{5000} & ICNN & $10/10$ & $1.248\times10^{-2}\pm4.900\times10^{-3}$ & $\mathbf{81.77\pm7.742}$ & $7.281\pm0.1520$ \\*
& & SOC-ICNN & $10/10$ & $6.380\times10^{-3}\pm5.300\times10^{-3}$ & $89.58\pm9.965$ & $7.859\pm0.3847$ \\*
& & RoNCA-ICNN & $10/10$ & $\mathbf{1.649\times10^{-4}\pm5.925\times10^{-5}}$ & $99.24\pm10.74$ & $8.373\pm0.2083$ \\*
& & Sparse CR & $10/10$ & $7.415\times10^{-2}\pm1.033\times10^{-3}$ & $133.5\pm13.67$ & $7.333\pm0.2652$ \\*
& & Smooth CR--CP & $0/10$ & $-$ & $-$ & $-$ \\
\cmidrule(lr){1-7}

\multirow{5}{*}{$5$} & \multirow{5}{*}{10000} & ICNN & $10/10$ & $4.524\times10^{-3}\pm7.814\times10^{-4}$ & $\mathbf{137.3\pm6.337}$ & $7.494\pm0.2080$ \\*
& & SOC-ICNN & $10/10$ & $2.722\times10^{-3}\pm1.935\times10^{-3}$ & $146.3\pm16.53$ & $8.102\pm0.1712$ \\*
& & RoNCA-ICNN & $10/10$ & $\mathbf{1.344\times10^{-4}\pm1.071\times10^{-4}}$ & $163.6\pm14.86$ & $8.387\pm0.2224$ \\*
& & Sparse CR & $0/10$ & $-$ & $-$ & $-$ \\*
& & Smooth CR--CP & $0/10$ & $-$ & $-$ & $-$ \\
\cmidrule(lr){1-7}

\multirow{5}{*}{$5$} & \multirow{5}{*}{20000} & ICNN & $10/10$ & $1.483\times10^{-3}\pm1.822\times10^{-4}$ & $\mathbf{240.8\pm22.78}$ & $8.000\pm0.2418$ \\*
& & SOC-ICNN & $10/10$ & $1.267\times10^{-3}\pm6.705\times10^{-4}$ & $247.2\pm17.84$ & $8.203\pm0.1743$ \\*
& & RoNCA-ICNN & $10/10$ & $\mathbf{8.478\times10^{-5}\pm1.406\times10^{-5}}$ & $295.1\pm15.29$ & $8.339\pm0.1890$ \\*
& & Sparse CR & $0/10$ & $-$ & $-$ & $-$ \\*
& & Smooth CR--CP & $0/10$ & $-$ & $-$ & $-$ \\

\midrule
\multirow{5}{*}{$10$} & \multirow{5}{*}{500} & ICNN & $10/10$ & $1.417\times10^{0}\pm9.975\times10^{-1}$ & $12.97\pm2.931$ & $7.916\pm0.5243$ \\*
& & SOC-ICNN & $10/10$ & $4.576\times10^{-3}\pm1.517\times10^{-3}$ & $13.15\pm5.763$ & $10.55\pm0.1602$ \\*
& & RoNCA-ICNN & $10/10$ & $\mathbf{1.564\times10^{-3}\pm3.060\times10^{-4}}$ & $15.02\pm2.288$ & $10.72\pm0.1936$ \\*
& & Sparse CR & $10/10$ & $6.218\times10^{0}\pm2.686\times10^{-1}$ & $\mathbf{2.108\pm0.2367}$ & $5.907\pm0.3012$ \\*
& & Smooth CR--CP & $0/10$ & $-$ & $-$ & $-$ \\
\cmidrule(lr){1-7}

\multirow{5}{*}{$10$} & \multirow{5}{*}{1000} & ICNN & $10/10$ & $5.204\times10^{-1}\pm1.327\times10^{-1}$ & $21.47\pm6.556$ & $8.778\pm0.2328$ \\*
& & SOC-ICNN & $10/10$ & $4.183\times10^{-3}\pm1.270\times10^{-3}$ & $21.77\pm5.777$ & $10.58\pm0.2051$ \\*
& & RoNCA-ICNN & $10/10$ & $\mathbf{8.726\times10^{-4}\pm1.133\times10^{-4}}$ & $21.55\pm2.340$ & $10.76\pm0.1894$ \\*
& & Sparse CR & $10/10$ & $4.847\times10^{0}\pm1.772\times10^{-1}$ & $\mathbf{6.350\pm0.7830}$ & $6.448\pm0.3820$ \\*
& & Smooth CR--CP & $0/10$ & $-$ & $-$ & $-$ \\
\cmidrule(lr){1-7}

\multirow{5}{*}{$10$} & \multirow{5}{*}{2000} & ICNN & $10/10$ & $4.034\times10^{-1}\pm7.114\times10^{-2}$ & $30.83\pm4.777$ & $9.307\pm0.1968$ \\*
& & SOC-ICNN & $10/10$ & $4.696\times10^{-2}\pm3.117\times10^{-2}$ & $31.70\pm5.812$ & $10.25\pm0.3222$ \\*
& & RoNCA-ICNN & $10/10$ & $\mathbf{4.639\times10^{-4}\pm2.044\times10^{-4}}$ & $36.07\pm2.519$ & $10.77\pm0.1954$ \\*
& & Sparse CR & $10/10$ & $3.657\times10^{0}\pm8.745\times10^{-2}$ & $\mathbf{23.60\pm1.402}$ & $6.696\pm0.2484$ \\*
& & Smooth CR--CP & $0/10$ & $-$ & $-$ & $-$ \\
\cmidrule(lr){1-7}

\multirow{5}{*}{$10$} & \multirow{5}{*}{5000} & ICNN & $10/10$ & $1.663\times10^{-1}\pm3.007\times10^{-2}$ & $\mathbf{65.28\pm4.508}$ & $9.703\pm0.2646$ \\*
& & SOC-ICNN & $10/10$ & $1.897\times10^{-2}\pm1.201\times10^{-2}$ & $76.08\pm10.99$ & $10.37\pm0.2217$ \\*
& & RoNCA-ICNN & $10/10$ & $\mathbf{2.397\times10^{-4}\pm1.191\times10^{-4}}$ & $83.35\pm7.263$ & $10.78\pm0.2097$ \\*
& & Sparse CR & $10/10$ & $2.499\times10^{0}\pm5.672\times10^{-2}$ & $284.3\pm17.58$ & $7.054\pm0.1176$ \\*
& & Smooth CR--CP & $0/10$ & $-$ & $-$ & $-$ \\
\cmidrule(lr){1-7}

\multirow{5}{*}{$10$} & \multirow{5}{*}{10000} & ICNN & $10/10$ & $6.931\times10^{-2}\pm7.126\times10^{-3}$ & $\mathbf{125.7\pm11.13}$ & $9.998\pm0.2018$ \\*
& & SOC-ICNN & $10/10$ & $3.678\times10^{-3}\pm1.931\times10^{-3}$ & $136.3\pm10.24$ & $10.52\pm0.1442$ \\*
& & RoNCA-ICNN & $10/10$ & $\mathbf{1.136\times10^{-4}\pm2.686\times10^{-5}}$ & $160.5\pm12.34$ & $10.66\pm0.1188$ \\*
& & Sparse CR & $0/10$ & $-$ & $-$ & $-$ \\*
& & Smooth CR--CP & $0/10$ & $-$ & $-$ & $-$ \\
\cmidrule(lr){1-7}

\multirow{5}{*}{$10$} & \multirow{5}{*}{20000} & ICNN & $10/10$ & $3.097\times10^{-2}\pm3.953\times10^{-3}$ & $\mathbf{219.0\pm7.229}$ & $10.04\pm0.1093$ \\*
& & SOC-ICNN & $10/10$ & $1.716\times10^{-3}\pm3.819\times10^{-4}$ & $260.0\pm19.56$ & $10.72\pm0.1829$ \\*
& & RoNCA-ICNN & $10/10$ & $\mathbf{3.754\times10^{-4}\pm1.037\times10^{-4}}$ & $300.6\pm7.826$ & $10.80\pm0.1839$ \\*
& & Sparse CR & $0/10$ & $-$ & $-$ & $-$ \\*
& & Smooth CR--CP & $0/10$ & $-$ & $-$ & $-$ \\

\midrule
\multirow{5}{*}{$50$} & \multirow{5}{*}{500} & ICNN & $10/10$ & $8.084\times10^{1}\pm3.059\times10^{0}$ & $14.07\pm0.6904$ & $14.82\pm0.8841$ \\*
& & SOC-ICNN & $10/10$ & $8.483\times10^{1}\pm3.216\times10^{0}$ & $14.74\pm1.286$ & $19.71\pm1.571$ \\*
& & RoNCA-ICNN & $10/10$ & $8.784\times10^{1}\pm3.138\times10^{0}$ & $15.33\pm0.2088$ & $21.10\pm1.442$ \\*
& & Sparse CR & $10/10$ & $1.419\times10^{2}\pm1.356\times10^{1}$ & $\mathbf{7.586\pm0.8325}$ & $5.313\pm0.3390$ \\*
& & Smooth CR--CP & $10/10$ & $\mathbf{9.137\times10^{0}\pm7.541\times10^{-2}}$ & $405.9\pm72.83$ & $20.82\pm0.3030$ \\
\cmidrule(lr){1-7}

\multirow{5}{*}{$50$} & \multirow{5}{*}{1000} & ICNN & $10/10$ & $6.966\times10^{1}\pm1.961\times10^{0}$ & $\mathbf{18.67\pm0.6104}$ & $14.93\pm0.8093$ \\*
& & SOC-ICNN & $10/10$ & $8.190\times10^{1}\pm2.981\times10^{0}$ & $22.33\pm0.9583$ & $22.14\pm1.294$ \\*
& & RoNCA-ICNN & $10/10$ & $8.332\times10^{1}\pm2.821\times10^{0}$ & $23.27\pm0.8249$ & $22.03\pm1.270$ \\*
& & Sparse CR & $10/10$ & $1.524\times10^{2}\pm1.006\times10^{1}$ & $24.55\pm2.788$ & $5.703\pm0.3372$ \\*
& & Smooth CR--CP & $8/10$ & $\mathbf{8.066\times10^{0}\pm5.387\times10^{-2}}$ & $826.8\pm62.52$ & $20.85\pm0.3230$ \\
\cmidrule(lr){1-7}

\multirow{5}{*}{$50$} & \multirow{5}{*}{2000} & ICNN & $10/10$ & $5.376\times10^{1}\pm1.893\times10^{0}$ & $\mathbf{29.82\pm0.3384}$ & $15.06\pm0.7649$ \\*
& & SOC-ICNN & $10/10$ & $\mathbf{3.682\times10^{1}\pm1.279\times10^{0}}$ & $38.50\pm1.630$ & $17.03\pm0.5590$ \\*
& & RoNCA-ICNN & $10/10$ & $6.051\times10^{1}\pm1.700\times10^{0}$ & $39.98\pm0.6048$ & $20.72\pm0.7125$ \\*
& & Sparse CR & $10/10$ & $1.531\times10^{2}\pm6.568\times10^{0}$ & $118.0\pm10.10$ & $6.040\pm0.2485$ \\*
& & Smooth CR--CP & $0/10$ & $-$ & $-$ & $-$ \\
\cmidrule(lr){1-7}

\multirow{5}{*}{$50$} & \multirow{5}{*}{5000} & ICNN & $10/10$ & $1.736\times10^{1}\pm1.280\times10^{0}$ & $\mathbf{64.24\pm1.181}$ & $18.51\pm0.7969$ \\*
& & SOC-ICNN & $10/10$ & $1.444\times10^{1}\pm5.612\times10^{-1}$ & $89.87\pm2.239$ & $19.30\pm0.4913$ \\*
& & RoNCA-ICNN & $10/10$ & $\mathbf{2.876\times10^{0}\pm1.368\times10^{0}}$ & $89.99\pm1.228$ & $20.34\pm0.4847$ \\*
& & Sparse CR & $0/10$ & $-$ & $-$ & $-$ \\*
& & Smooth CR--CP & $0/10$ & $-$ & $-$ & $-$ \\
\cmidrule(lr){1-7}

\multirow{5}{*}{$50$} & \multirow{5}{*}{10000} & ICNN & $10/10$ & $8.872\times10^{0}\pm2.683\times10^{-1}$ & $\mathbf{118.0\pm1.959}$ & $19.53\pm0.3952$ \\*
& & SOC-ICNN & $10/10$ & $6.404\times10^{0}\pm3.407\times10^{-1}$ & $175.8\pm8.074$ & $19.78\pm0.4953$ \\*
& & RoNCA-ICNN & $10/10$ & $\mathbf{1.205\times10^{-2}\pm6.749\times10^{-3}}$ & $171.0\pm1.354$ & $20.26\pm0.2329$ \\*
& & Sparse CR & $0/10$ & $-$ & $-$ & $-$ \\*
& & Smooth CR--CP & $0/10$ & $-$ & $-$ & $-$ \\
\cmidrule(lr){1-7}

\multirow{5}{*}{$50$} & \multirow{5}{*}{20000} & ICNN & $9/10$ & $6.198\times10^{0}\pm9.220\times10^{-2}$ & $\mathbf{226.3\pm3.388}$ & $19.59\pm0.2996$ \\*
& & SOC-ICNN & $10/10$ & $3.917\times10^{-1}\pm1.201\times10^{-1}$ & $340.2\pm11.50$ & $20.07\pm0.2623$ \\*
& & RoNCA-ICNN & $9/10$ & $\mathbf{1.362\times10^{-3}\pm1.440\times10^{-4}}$ & $333.8\pm3.095$ & $20.07\pm0.2072$ \\*
& & Sparse CR & $0/10$ & $-$ & $-$ & $-$ \\*
& & Smooth CR--CP & $0/10$ & $-$ & $-$ & $-$ \\
\cmidrule(lr){1-7}

\multirow{5}{*}{$50$} & \multirow{5}{*}{50000} & ICNN & $10/10$ & $3.209\times10^{0}\pm1.150\times10^{-1}$ & $\mathbf{576.1\pm13.31}$ & $19.34\pm0.3165$ \\*
& & SOC-ICNN & $10/10$ & $2.234\times10^{-3}\pm3.463\times10^{-4}$ & $879.9\pm10.21$ & $20.03\pm0.2144$ \\*
& & RoNCA-ICNN & $10/10$ & $\mathbf{1.551\times10^{-3}\pm8.007\times10^{-4}}$ & $827.1\pm5.981$ & $20.09\pm0.2295$ \\*
& & Sparse CR & $0/10$ & $-$ & $-$ & $-$ \\*
& & Smooth CR--CP & $0/10$ & $-$ & $-$ & $-$ \\
\cmidrule(lr){1-7}

\multirow{5}{*}{$50$} & \multirow{5}{*}{80000} & ICNN & $10/10$ & $\mathbf{1.506\times10^{0}\pm5.206\times10^{-2}}$ & $\mathbf{937.5\pm15.31}$ & $19.53\pm0.3071$ \\*
& & SOC-ICNN & $0/10$ & $-$ & $-$ & $-$ \\*
& & RoNCA-ICNN & $0/10$ & $-$ & $-$ & $-$ \\*
& & Sparse CR & $0/10$ & $-$ & $-$ & $-$ \\*
& & Smooth CR--CP & $0/10$ & $-$ & $-$ & $-$ \\
\midrule
\multirow{5}{*}{$100$} & \multirow{5}{*}{500} & ICNN & $10/10$ & $1.957\times10^{2}\pm8.873\times10^{0}$ & $\mathbf{12.62\pm0.3888}$ & $19.94\pm1.346$ \\*
& & SOC-ICNN & $10/10$ & $2.167\times10^{2}\pm1.596\times10^{1}$ & $22.46\pm1.055$ & $19.90\pm2.007$ \\*
& & RoNCA-ICNN & $10/10$ & $7.737\times10^{2}\pm8.094\times10^{1}$ & $23.55\pm3.180$ & $50.28\pm5.951$ \\*
& & Sparse CR & $10/10$ & $3.851\times10^{2}\pm3.083\times10^{1}$ & $15.54\pm1.415$ & $5.381\pm0.4746$ \\*
& & Smooth CR--CP & $10/10$ & $\mathbf{5.474\times10^{1}\pm3.230\times10^{-1}}$ & $776.9\pm32.03$ & $27.89\pm0.1894$ \\
\cmidrule(lr){1-7}

\multirow{5}{*}{$100$} & \multirow{5}{*}{1000} & ICNN & $10/10$ & $\mathbf{1.713\times10^{2}\pm5.503\times10^{0}}$ & $\mathbf{17.81\pm0.4899}$ & $20.53\pm2.029$ \\*
& & SOC-ICNN & $10/10$ & $1.885\times10^{2}\pm6.167\times10^{0}$ & $31.50\pm1.928$ & $23.12\pm1.584$ \\*
& & RoNCA-ICNN & $9/10$ & $2.400\times10^{2}\pm9.346\times10^{0}$ & $34.14\pm1.441$ & $30.60\pm2.153$ \\*
& & Sparse CR & $10/10$ & $4.196\times10^{2}\pm2.388\times10^{1}$ & $55.49\pm11.62$ & $5.705\pm0.4732$ \\*
& & Smooth CR--CP & $0/10$ & $-$ & $-$ & $-$ \\
\cmidrule(lr){1-7}

\multirow{5}{*}{$100$} & \multirow{5}{*}{2000} & ICNN & $8/10$ & $1.491\times10^{2}\pm9.751\times10^{-1}$ & $\mathbf{29.36\pm1.660}$ & $20.68\pm1.466$ \\*
& & SOC-ICNN & $10/10$ & $\mathbf{1.402\times10^{2}\pm2.839\times10^{0}}$ & $48.25\pm3.268$ & $19.49\pm1.094$ \\*
& & RoNCA-ICNN & $9/10$ & $1.821\times10^{2}\pm4.205\times10^{0}$ & $53.58\pm1.129$ & $26.32\pm1.273$ \\*
& & Sparse CR & $10/10$ & $4.535\times10^{2}\pm3.628\times10^{1}$ & $209.8\pm33.93$ & $6.050\pm0.3945$ \\*
& & Smooth CR--CP & $0/10$ & $-$ & $-$ & $-$ \\
\cmidrule(lr){1-7}

\multirow{5}{*}{$100$} & \multirow{5}{*}{5000} & ICNN & $10/10$ & $\mathbf{1.183\times10^{2}\pm2.199\times10^{0}}$ & $\mathbf{64.45\pm1.264}$ & $24.69\pm1.154$ \\*
& & SOC-ICNN & $10/10$ & $1.234\times10^{2}\pm2.972\times10^{0}$ & $111.1\pm3.329$ & $26.21\pm0.6032$ \\*
& & RoNCA-ICNN & $10/10$ & $1.607\times10^{2}\pm2.815\times10^{0}$ & $123.5\pm2.275$ & $26.91\pm1.038$ \\*
& & Sparse CR & $0/10$ & $-$ & $-$ & $-$ \\*
& & Smooth CR--CP & $0/10$ & $-$ & $-$ & $-$ \\
\cmidrule(lr){1-7}

\multirow{5}{*}{$100$} & \multirow{5}{*}{10000} & ICNN & $10/10$ & $8.015\times10^{1}\pm2.090\times10^{0}$ & $\mathbf{117.7\pm1.555}$ & $27.13\pm1.618$ \\*
& & SOC-ICNN & $10/10$ & $6.546\times10^{1}\pm1.723\times10^{0}$ & $214.2\pm11.02$ & $28.42\pm1.020$ \\*
& & RoNCA-ICNN & $10/10$ & $\mathbf{4.303\times10^{1}\pm3.965\times10^{0}}$ & $228.9\pm4.494$ & $28.40\pm0.4912$ \\*
& & Sparse CR & $0/10$ & $-$ & $-$ & $-$ \\*
& & Smooth CR--CP & $0/10$ & $-$ & $-$ & $-$ \\
\cmidrule(lr){1-7}

\multirow{5}{*}{$100$} & \multirow{5}{*}{20000} & ICNN & $10/10$ & $3.823\times10^{1}\pm4.491\times10^{-1}$ & $\mathbf{225.9\pm3.008}$ & $27.26\pm0.3154$ \\*
& & SOC-ICNN & $10/10$ & $2.449\times10^{1}\pm8.277\times10^{-1}$ & $387.0\pm11.08$ & $30.21\pm0.6379$ \\*
& & RoNCA-ICNN & $9/10$ & $\mathbf{5.304\times10^{-2}\pm3.163\times10^{-3}}$ & $457.5\pm5.287$ & $27.74\pm0.2791$ \\*
& & Sparse CR & $0/10$ & $-$ & $-$ & $-$ \\*
& & Smooth CR--CP & $0/10$ & $-$ & $-$ & $-$ \\
\cmidrule(lr){1-7}

\end{longtable}
\endgroup

\subsection{Experiments with varying noise level}

We report the full comparison of methods (mean $\pm$ std over 10 runs) with different noise levels for target function: $f(x)=\|x\|_2^2$ in dimension $d=5$ and $x \in [-2.0,2.0]^5$. 
Training data: 500; test data: 1000; epochs: 300; hidden layers: [32,32].
All neural models (MLP, ICNN, SOC-ICNN, and RoNCA-ICNN) follow the same two-stage training protocol.  First, AdamW is run for 300 epochs with a batch size of 256, fixed learning rate, weight decay, and gradient-norm constraints. 
The model achieving the lowest full-batch training loss is retained. 
Second, the retained model is further refined using full-batch L-BFGS for up to 100 iterations.
Since L-BFGS has its own stopping criteria, early termination is possible. 
The refined model is kept only if it further reduces the training loss; otherwise, the AdamW solution is used.

\begin{table}[!htbp]
\centering
\caption{Number of optimized or trainable variables and explicit constraints
for the compared methods. The reported counts correspond to the
configuration $n=500$, $d=5$, and $s=32$ kernel constraint points.}
\label{tab:model_size}
\renewcommand{\arraystretch}{1.0}
\begin{adjustbox}{max width=\linewidth}
\begin{tabular}{lcc}
\toprule
\textbf{Method}
& \textbf{Optimized variables}
& \textbf{Explicit constraints} \\
\midrule
Non-smooth CR
& $3000$
& $n(n-1)=249{,}500$ \\
Sparse CR
& $3000$
& $|\mathcal{A}_{\mathrm{final}}|
   \leq n(n-1)$ \\
Full smooth CR
& $3000$
& $n(n-1)=249{,}500$ \\
Smooth CR--CP
& $3000$
& $|\mathcal{A}_{\mathrm{final}}|
   \leq n(n-1)$ \\
Kernel
& $500$
& $s(s-1)=992$ \\
MLP
& $1281$
& $0$ \\
ICNN
& $1446$
& $0^\dagger$ \\
SOC-ICNN
& $1508$
& $0^\dagger$ \\
RoNCA-ICNN
& $2146$
& $0^\dagger$ \\
\bottomrule
\end{tabular}
\end{adjustbox}
\end{table}
\begin{minipage}{0.94\linewidth}
\footnotesize
$\dagger$ Convexity is enforced by the network architecture and
parameterization rather than by explicit optimization constraints.
For the cutting-plane methods, $|\mathcal{A}_{\mathrm{final}}|$ denotes
the final number of generated constraints and is data dependent.
\end{minipage}

\begin{table}[htbp]
\centering
\caption{Comparison of methods (mean $\pm$ std over 10 runs) with training noise $\sigma=0.00$.}
\label{tab:square_noise_000}
\resizebox{\textwidth}{!}{%
\begin{tabular}{lcccccc}
\toprule
Method
& Train MSE
& Test MSE
& Grad MSE
& $R^2$
& Train Time (s)
& Test Time (s) \\
\midrule

Non-smooth convex regression
& $3.960\times10^{-11}\pm2.662\times10^{-12}$
& $0.485\pm0.032$
& $0.874\pm0.019$
& $0.9318\pm0.0040$
& $299.18\pm68.36$
& $0.004\pm0.001$ \\

Sparse Convex Regression
& $4.062\times10^{-7}\pm2.938\times10^{-8}$
& $0.490\pm0.031$
& $0.876\pm0.019$
& $0.9310\pm0.0039$
& $\mathbf{1.38\pm0.28}$
& $0.005\pm0.000$ \\

Full smooth convex regression
& $2.440\times10^{-13}\pm4.328\times10^{-13}$
& $6.083\times10^{-2}\pm2.296\times10^{-3}$
& $3.951\times10^{-2}\pm7.850\times10^{-4}$
& $0.9914\pm3.564\times10^{-4}$
& $287.01\pm9.01$
& $61.586\pm3.486$ \\

Smooth convex regression CP
& $6.457\times10^{-15}\pm5.197\times10^{-16}$
& $9.114\times10^{-2}\pm3.559\times10^{-3}$
& $4.214\times10^{-2}\pm1.387\times10^{-3}$
& $0.9872\pm5.635\times10^{-4}$
& $1.74\pm0.04$
& $47.397\pm3.288$ \\

Convex Kernel Estimator
& $4.531\times10^{-2}\pm2.054\times10^{-3}$
& $8.134\times10^{-2}\pm1.197\times10^{-2}$
& $1.300\times10^{-1}\pm1.415\times10^{-2}$
& $0.9886\pm0.0015$
& $3.68\pm0.40$
& $0.017\pm0.002$ \\

MLP
& $8.772\times10^{-4}\pm1.510\times10^{-4}$
& $2.154\times10^{-3}\pm4.642\times10^{-4}$
& $3.593\times10^{-3}\pm5.402\times10^{-4}$
& $0.9997\pm6.105\times10^{-5}$
& $2.68\pm1.04$
& $\mathbf{0.003\pm0.000}$ \\

ICNN
& $8.463\times10^{-2}\pm2.369\times10^{-2}$
& $1.351\times10^{-1}\pm2.892\times10^{-2}$
& $2.140\times10^{-1}\pm3.994\times10^{-2}$
& $0.9810\pm0.0038$
& $3.61\pm0.06$
& $0.005\pm0.000$ \\

SOC-ICNN
& $3.118\times10^{-4}\pm4.018\times10^{-4}$
& $4.038\times10^{-4}\pm4.384\times10^{-4}$
& $5.529\times10^{-4}\pm5.358\times10^{-4}$
& $0.9999\pm6.659\times10^{-5}$
& $4.20\pm0.09$
& $0.005\pm0.000$ \\

RoNCA-ICNN
& $4.066\times10^{-5}\pm4.504\times10^{-5}$
& $\mathbf{4.588\times10^{-5}\pm4.769\times10^{-5}}$
& $\mathbf{4.647\times10^{-5}\pm4.752\times10^{-5}}$
& $\mathbf{1.0000\pm6.843\times10^{-6}}$
& $4.66\pm0.30$
& $0.007\pm0.000$ \\

\bottomrule
\end{tabular}%
}
\end{table}

\begin{table}[htbp]
\centering
\caption{Comparison of methods (mean $\pm$ std over 10 runs) with training noise $\sigma=0.01$.}
\resizebox{\textwidth}{!}{%
\begin{tabular}{lcccccc}
\toprule
Method
& Train MSE
& Test MSE
& Grad MSE
& $R^2$
& Train Time (s)
& Test Time (s) \\
\midrule

Non-smooth convex regression
& $3.961\times10^{-11}\pm3.105\times10^{-12}$
& $0.485\pm0.030$
& $0.873\pm0.018$
& $0.9318\pm0.0040$
& $279.39\pm7.81$
& $0.004\pm0.001$ \\

Sparse Convex Regression
& $4.058\times10^{-7}\pm2.966\times10^{-8}$
& $0.490\pm0.030$
& $0.876\pm0.019$
& $0.9311\pm0.0039$
& $\mathbf{1.38\pm0.15}$
& $0.006\pm0.001$ \\

Full smooth convex regression
& $7.800\times10^{-14}\pm1.520\times10^{-13}$
& $6.090\times10^{-2}\pm2.361\times10^{-3}$
& $3.951\times10^{-2}\pm7.898\times10^{-4}$
& $0.9914\pm3.504\times10^{-4}$
& $283.92\pm8.73$
& $62.549\pm3.861$ \\

Smooth convex regression CP
& $6.645\times10^{-15}\pm7.374\times10^{-16}$
& $9.092\times10^{-2}\pm3.462\times10^{-3}$
& $4.222\times10^{-2}\pm1.438\times10^{-3}$
& $0.9872\pm5.388\times10^{-4}$
& $1.73\pm0.05$
& $45.634\pm1.706$ \\

Convex Kernel Estimator
& $4.475\times10^{-2}\pm3.056\times10^{-3}$
& $8.058\times10^{-2}\pm1.083\times10^{-2}$
& $1.291\times10^{-1}\pm1.287\times10^{-2}$
& $0.9887\pm0.0013$
& $3.68\pm0.39$
& $0.018\pm0.003$ \\

MLP
& $9.696\times10^{-4}\pm1.849\times10^{-4}$
& $2.267\times10^{-3}\pm5.978\times10^{-4}$
& $3.758\times10^{-3}\pm6.004\times10^{-4}$
& $0.9997\pm8.110\times10^{-5}$
& $2.31\pm0.07$
& $\mathbf{0.003\pm0.000}$ \\

ICNN
& $8.836\times10^{-2}\pm2.203\times10^{-2}$
& $1.394\times10^{-1}\pm2.719\times10^{-2}$
& $2.180\times10^{-1}\pm3.749\times10^{-2}$
& $0.9804\pm0.0035$
& $3.56\pm0.12$
& $0.005\pm0.000$ \\

SOC-ICNN
& $3.667\times10^{-4}\pm3.837\times10^{-4}$
& $4.011\times10^{-4}\pm4.600\times10^{-4}$
& $5.776\times10^{-4}\pm5.726\times10^{-4}$
& $0.9999\pm6.998\times10^{-5}$
& $4.13\pm0.16$
& $0.005\pm0.000$ \\

RoNCA-ICNN
& $1.367\times10^{-4}\pm4.980\times10^{-5}$
& $\mathbf{5.011\times10^{-5}\pm4.740\times10^{-5}}$
& $\mathbf{4.754\times10^{-5}\pm4.702\times10^{-5}}$
& $\mathbf{0.999993\pm6.799\times10^{-6}}$
& $4.59\pm0.27$
& $0.007\pm0.000$ \\

\bottomrule
\end{tabular}%
}
\end{table}

\begin{table}[htbp]
\centering
\caption{Comparison of methods (mean $\pm$ std over 10 runs) with training noise $\sigma=0.02$.}
\label{tab:results_noise002}
\resizebox{\textwidth}{!}{%
\begin{tabular}{lcccccc}
\toprule
Method
& Train MSE
& Test MSE
& Grad MSE
& $R^2$
& Train Time (s)
& Test Time (s) \\
\midrule

Non-smooth convex regression
& $3.977\times10^{-11}\pm3.251\times10^{-12}$
& $0.485\pm0.031$
& $0.873\pm0.019$
& $0.9318\pm0.0041$
& $278.92\pm7.51$
& $0.005\pm0.001$ \\

Sparse Convex Regression
& $4.063\times10^{-7}\pm2.994\times10^{-8}$
& $0.490\pm0.030$
& $0.875\pm0.019$
& $0.9311\pm0.0039$
& $\mathbf{1.35\pm0.19}$
& $0.006\pm0.001$ \\

Full smooth convex regression
& $1.394\times10^{-14}\pm1.592\times10^{-14}$
& $6.089\times10^{-2}\pm2.419\times10^{-3}$
& $3.962\times10^{-2}\pm8.207\times10^{-4}$
& $0.9914\pm3.428\times10^{-4}$
& $287.69\pm7.97$
& $62.289\pm5.016$ \\

Smooth convex regression CP
& $8.336\times10^{-15}\pm2.299\times10^{-15}$
& $9.056\times10^{-2}\pm3.347\times10^{-3}$
& $4.250\times10^{-2}\pm1.494\times10^{-3}$
& $0.9873\pm5.164\times10^{-4}$
& $1.73\pm0.05$
& $45.651\pm2.546$ \\

Convex Kernel Estimator
& $4.499\times10^{-2}\pm3.133\times10^{-3}$
& $8.061\times10^{-2}\pm1.072\times10^{-2}$
& $1.291\times10^{-1}\pm1.284\times10^{-2}$
& $0.9887\pm0.0013$
& $3.66\pm0.33$
& $0.019\pm0.003$ \\

MLP
& $1.151\times10^{-3}\pm1.891\times10^{-4}$
& $2.295\times10^{-3}\pm5.961\times10^{-4}$
& $3.731\times10^{-3}\pm6.164\times10^{-4}$
& $0.9997\pm8.074\times10^{-5}$
& $2.26\pm0.06$
& $\mathbf{0.002\pm0.000}$ \\

ICNN
& $8.697\times10^{-2}\pm2.204\times10^{-2}$
& $1.368\times10^{-1}\pm2.575\times10^{-2}$
& $2.167\times10^{-1}\pm3.764\times10^{-2}$
& $0.9808\pm0.0033$
& $3.44\pm0.10$
& $0.005\pm0.000$ \\

SOC-ICNN
& $6.294\times10^{-4}\pm3.999\times10^{-4}$
& $4.161\times10^{-4}\pm3.838\times10^{-4}$
& $5.819\times10^{-4}\pm4.796\times10^{-4}$
& $0.9999\pm5.846\times10^{-5}$
& $4.04\pm0.14$
& $0.005\pm0.000$ \\

RoNCA-ICNN
& $4.019\times10^{-4}\pm4.216\times10^{-5}$
& $\mathbf{5.072\times10^{-5}\pm3.688\times10^{-5}}$
& $\mathbf{3.882\times10^{-5}\pm3.516\times10^{-5}}$
& $\mathbf{1.0000\pm5.102\times10^{-6}}$
& $4.49\pm0.30$
& $0.007\pm0.000$ \\

\bottomrule
\end{tabular}%
}
\end{table}

\begin{table}[!htbp]
\centering
\caption{Comparison of methods (mean $\pm$ std over 10 runs) with training noise $\sigma=0.05$.}
\label{tab:results_noise005}
\resizebox{\textwidth}{!}{%
\begin{tabular}{lcccccc}
\toprule
Method
& Train MSE
& Test MSE
& Grad MSE
& $R^2$
& Train Time (s)
& Test Time (s) \\
\midrule

Non-smooth convex regression
& $4.013\times10^{-11}\pm3.170\times10^{-12}$
& $0.485\pm0.030$
& $0.872\pm0.020$
& $0.9318\pm0.0040$
& $280.37\pm9.88$
& $0.005\pm0.002$ \\

Sparse Convex Regression
& $4.097\times10^{-7}\pm3.166\times10^{-8}$
& $0.490\pm0.029$
& $0.875\pm0.020$
& $0.9311\pm0.0038$
& $\mathbf{1.30\pm0.10}$
& $0.006\pm0.000$ \\

Full smooth convex regression
& $2.483\times10^{-13}\pm4.831\times10^{-13}$
& $6.072\times10^{-2}\pm2.303\times10^{-3}$
& $4.046\times10^{-2}\pm8.189\times10^{-4}$
& $0.9915\pm2.853\times10^{-4}$
& $306.57\pm25.32$
& $61.730\pm4.204$ \\

Smooth convex regression CP
& $5.120\times10^{-14}\pm7.809\times10^{-14}$
& $8.658\times10^{-2}\pm3.697\times10^{-3}$
& $4.430\times10^{-2}\pm1.715\times10^{-3}$
& $0.9878\pm4.551\times10^{-4}$
& $2.74\pm0.81$
& $47.091\pm2.414$ \\

Convex Kernel Estimator
& $4.675\times10^{-2}\pm3.377\times10^{-3}$
& $8.082\times10^{-2}\pm1.042\times10^{-2}$
& $1.291\times10^{-1}\pm1.275\times10^{-2}$
& $0.9886\pm0.0013$
& $3.71\pm0.44$
& $0.019\pm0.003$ \\

MLP
& $2.679\times10^{-3}\pm2.431\times10^{-4}$
& $2.996\times10^{-3}\pm6.830\times10^{-4}$
& $4.375\times10^{-3}\pm7.390\times10^{-4}$
& $0.9996\pm9.110\times10^{-5}$
& $2.28\pm0.03$
& $\mathbf{0.003\pm0.000}$ \\

ICNN
& $8.835\times10^{-2}\pm2.140\times10^{-2}$
& $1.373\times10^{-1}\pm2.667\times10^{-2}$
& $2.171\times10^{-1}\pm3.847\times10^{-2}$
& $0.9807\pm0.0036$
& $3.49\pm0.05$
& $0.005\pm0.000$ \\

SOC-ICNN
& $2.371\times10^{-3}\pm7.105\times10^{-4}$
& $7.062\times10^{-4}\pm5.970\times10^{-4}$
& $8.247\times10^{-4}\pm6.914\times10^{-4}$
& $0.9999\pm9.167\times10^{-5}$
& $4.08\pm0.06$
& $0.005\pm0.000$ \\

RoNCA-ICNN
& $2.365\times10^{-3}\pm1.496\times10^{-4}$
& $\mathbf{1.508\times10^{-4}\pm5.145\times10^{-5}}$
& $\mathbf{7.485\times10^{-5}\pm3.702\times10^{-5}}$
& $\mathbf{1.0000\pm7.206\times10^{-6}}$
& $4.52\pm0.25$
& $0.007\pm0.000$ \\

\bottomrule
\end{tabular}%
}
\end{table}

\begin{table}[htbp]
\centering
\caption{Comparison of methods (mean $\pm$ std over 10 runs) with training noise $\sigma=0.08$.}
\label{tab:results_noise008}
\resizebox{\textwidth}{!}{%
\begin{tabular}{lcccccc}
\toprule
Method
& Train MSE
& Test MSE
& Grad MSE
& $R^2$
& Train Time (s)
& Test Time (s) \\
\midrule

Non-smooth convex regression
& $4.162\times10^{-11}\pm4.445\times10^{-12}$
& $0.486\pm0.029$
& $0.873\pm0.021$
& $0.9316\pm0.0039$
& $283.72\pm5.75$
& $0.004\pm0.000$ \\

Sparse Convex Regression
& $4.216\times10^{-7}\pm4.397\times10^{-8}$
& $0.489\pm0.029$
& $0.874\pm0.021$
& $0.9311\pm0.0038$
& $\mathbf{1.31\pm0.08}$
& $0.006\pm0.001$ \\

Full smooth convex regression
& $2.919\times10^{-10}\pm5.180\times10^{-10}$
& $5.963\times10^{-2}\pm3.597\times10^{-3}$
& $4.250\times10^{-2}\pm9.872\times10^{-4}$
& $0.9916\pm3.523\times10^{-4}$
& $373.58\pm52.37$
& $59.104\pm4.871$ \\

Smooth convex regression CP
& $1.718\times10^{-11}\pm5.196\times10^{-11}$
& $8.132\times10^{-2}\pm4.329\times10^{-3}$
& $4.855\times10^{-2}\pm2.287\times10^{-3}$
& $0.9886\pm3.915\times10^{-4}$
& $8.12\pm3.38$
& $46.342\pm2.755$ \\

Convex Kernel Estimator
& $5.079\times10^{-2}\pm4.773\times10^{-3}$
& $8.202\times10^{-2}\pm1.147\times10^{-2}$
& $1.304\times10^{-1}\pm1.473\times10^{-2}$
& $0.9885\pm0.0014$
& $3.66\pm0.39$
& $0.017\pm0.002$ \\

MLP
& $5.552\times10^{-3}\pm5.027\times10^{-4}$
& $4.248\times10^{-3}\pm8.568\times10^{-4}$
& $5.569\times10^{-3}\pm9.071\times10^{-4}$
& $0.9994\pm1.160\times10^{-4}$
& $2.29\pm0.06$
& $\mathbf{0.003\pm0.000}$ \\

ICNN
& $8.977\times10^{-2}\pm2.584\times10^{-2}$
& $1.361\times10^{-1}\pm3.111\times10^{-2}$
& $2.145\times10^{-1}\pm4.187\times10^{-2}$
& $0.9809\pm0.0041$
& $3.52\pm0.08$
& $0.005\pm0.000$ \\

SOC-ICNN
& $5.685\times10^{-3}\pm1.063\times10^{-3}$
& $1.108\times10^{-3}\pm7.786\times10^{-4}$
& $1.181\times10^{-3}\pm9.388\times10^{-4}$
& $0.9998\pm1.204\times10^{-4}$
& $4.12\pm0.10$
& $0.005\pm0.000$ \\

RoNCA-ICNN
& $5.981\times10^{-3}\pm3.824\times10^{-4}$
& $\mathbf{3.268\times10^{-4}\pm9.418\times10^{-5}}$
& $\mathbf{1.330\times10^{-4}\pm3.964\times10^{-5}}$
& $\mathbf{1.0000\pm1.368\times10^{-5}}$
& $4.59\pm0.25$
& $0.007\pm0.000$ \\

\bottomrule
\end{tabular}%
}
\end{table}

\begin{table}[htbp]
\centering
\caption{Comparison of methods (mean $\pm$ std over 10 runs) with training noise $\sigma=0.1$.}
\label{tab:square_noise_01}
\resizebox{\textwidth}{!}{%
\begin{tabular}{lcccccc}
\toprule
Method
& Train MSE
& Test MSE
& Grad MSE
& $R^2$
& Train Time (s)
& Test Time (s) \\
\midrule

Non-smooth convex regression
& $4.235\times10^{-11}\pm5.018\times10^{-12}$
& $0.484\pm0.029$
& $0.871\pm0.022$
& $0.9319\pm0.0039$
& $284.26\pm2.27$
& $0.004\pm0.001$ \\

Sparse Convex Regression
& $4.309\times10^{-7}\pm4.812\times10^{-8}$
& $0.489\pm0.028$
& $0.873\pm0.023$
& $0.9312\pm0.0038$
& $\mathbf{1.30\pm0.16}$
& $0.005\pm0.001$ \\

Full smooth convex regression
& $2.964\times10^{-6}\pm5.019\times10^{-6}$
& $5.854\times10^{-2}\pm3.646\times10^{-3}$
& $4.524\times10^{-2}\pm1.566\times10^{-3}$
& $0.9918\pm3.536\times10^{-4}$
& $476.82\pm72.68$
& $56.637\pm4.678$ \\

Smooth convex regression CP
& $2.946\times10^{-6}\pm5.014\times10^{-6}$
& $7.599\times10^{-2}\pm5.412\times10^{-3}$
& $5.330\times10^{-2}\pm3.326\times10^{-3}$
& $0.9893\pm4.607\times10^{-4}$
& $27.29\pm22.25$
& $47.145\pm2.449$ \\

Convex Kernel Estimator
& $5.383\times10^{-2}\pm4.948\times10^{-3}$
& $8.238\times10^{-2}\pm1.131\times10^{-2}$
& $1.305\times10^{-1}\pm1.468\times10^{-2}$
& $0.9884\pm0.0014$
& $3.68\pm0.38$
& $0.019\pm0.003$ \\

MLP
& $8.202\times10^{-3}\pm7.720\times10^{-4}$
& $5.317\times10^{-3}\pm1.055\times10^{-3}$
& $6.623\times10^{-3}\pm1.027\times10^{-3}$
& $0.9993\pm1.435\times10^{-4}$
& $2.29\pm0.05$
& $\mathbf{0.003\pm0.000}$ \\

ICNN
& $9.121\times10^{-2}\pm2.184\times10^{-2}$
& $1.354\times10^{-1}\pm2.845\times10^{-2}$
& $2.134\times10^{-1}\pm3.862\times10^{-2}$
& $0.9810\pm0.0037$
& $3.56\pm0.09$
& $0.005\pm0.000$ \\

SOC-ICNN
& $8.876\times10^{-3}\pm1.730\times10^{-3}$
& $1.648\times10^{-3}\pm1.596\times10^{-3}$
& $1.680\times10^{-3}\pm1.812\times10^{-3}$
& $0.9998\pm2.448\times10^{-4}$
& $4.17\pm0.11$
& $0.005\pm0.000$ \\

RoNCA-ICNN
& $9.337\times10^{-3}\pm5.937\times10^{-4}$
& $\mathbf{5.005\times10^{-4}\pm1.472\times10^{-4}}$
& $\mathbf{1.960\times10^{-4}\pm5.834\times10^{-5}}$
& $\mathbf{0.9999\pm2.148\times10^{-5}}$
& $4.62\pm0.28$
& $0.007\pm0.000$ \\

\bottomrule
\end{tabular}%
}
\end{table}

\begin{table}[htbp]
\centering
\caption{Comparison of methods (mean $\pm$ std over 10 runs) with training noise $\sigma=0.2$.}
\label{tab:results_noise02}
\resizebox{\textwidth}{!}{%
\begin{tabular}{lcccccc}
\toprule
Method
& Train MSE
& Test MSE
& Grad MSE
& $R^2$
& Train Time (s)
& Test Time (s) \\
\midrule

Non-smooth convex regression
& $6.112\times10^{-7}\pm1.882\times10^{-6}$
& $0.476\pm0.030$
& $0.865\pm0.028$
& $0.9330\pm0.0044$
& $300.35\pm17.43$
& $0.004\pm0.001$ \\

Sparse Convex Regression
& $1.138\times10^{-6}\pm1.848\times10^{-6}$
& $0.482\pm0.029$
& $0.868\pm0.029$
& $0.9322\pm0.0042$
& $\mathbf{1.33\pm0.14}$
& $0.006\pm0.001$ \\

Full smooth convex regression
& $1.167\times10^{-3}\pm3.428\times10^{-4}$
& $5.418\times10^{-2}\pm4.954\times10^{-3}$
& $6.340\times10^{-2}\pm2.618\times10^{-3}$
& $0.9924\pm4.791\times10^{-4}$
& $586.97\pm25.97$
& $51.633\pm3.786$ \\

Smooth convex regression CP
& $1.167\times10^{-3}\pm3.428\times10^{-4}$
& $5.852\times10^{-2}\pm5.605\times10^{-3}$
& $6.781\times10^{-2}\pm3.116\times10^{-3}$
& $0.9918\pm5.454\times10^{-4}$
& $100.60\pm18.39$
& $50.865\pm5.008$ \\

Convex Kernel Estimator
& $7.881\times10^{-2}\pm6.547\times10^{-3}$
& $8.499\times10^{-2}\pm1.084\times10^{-2}$
& $1.314\times10^{-1}\pm1.492\times10^{-2}$
& $0.9881\pm0.0013$
& $3.65\pm0.39$
& $0.016\pm0.002$ \\

MLP
& $3.005\times10^{-2}\pm2.571\times10^{-3}$
& $1.443\times10^{-2}\pm2.016\times10^{-3}$
& $1.524\times10^{-2}\pm2.021\times10^{-3}$
& $0.9980\pm2.938\times10^{-4}$
& $2.26\pm0.03$
& $\mathbf{0.002\pm0.000}$ \\

ICNN
& $1.173\times10^{-1}\pm2.363\times10^{-2}$
& $1.425\times10^{-1}\pm2.989\times10^{-2}$
& $2.186\times10^{-1}\pm3.975\times10^{-2}$
& $0.9800\pm0.0041$
& $3.47\pm0.03$
& $0.005\pm0.000$ \\

SOC-ICNN
& $3.439\times10^{-2}\pm2.974\times10^{-3}$
& $3.796\times10^{-3}\pm1.065\times10^{-3}$
& $2.913\times10^{-3}\pm9.261\times10^{-4}$
& $0.9995\pm1.618\times10^{-4}$
& $4.06\pm0.06$
& $0.004\pm0.000$ \\

RoNCA-ICNN
& $3.716\times10^{-2}\pm2.250\times10^{-3}$
& $\mathbf{2.102\times10^{-3}\pm6.109\times10^{-4}}$
& $\mathbf{8.161\times10^{-4}\pm3.014\times10^{-4}}$
& $\mathbf{0.9997\pm8.915\times10^{-5}}$
& $4.61\pm0.25$
& $0.007\pm0.000$ \\

\bottomrule
\end{tabular}%
}
\end{table}

We further consider the target function $f(x)$ defined in~\eqref{eq:fi_sum}, that is,
\[
\begin{gathered}
f(x)=\sum_{i=1}^{d}f_i(x_i):= \tfrac{a}{2}(x_i-c)^2 + \log\!\left(1+e^{b(x_i-h)}\right),\\
(a,b,c,h)=(1.0,\;1.5,\;-0.5,\;0.5).
\end{gathered}
\]
All experimental settings are kept identical to those used for the quadratic target function $f(x)=\|x\|_2^2$. We observe that MLP is better in this case for test MSE (even though convexity is not imposed, which is a big bottleneck), and SOC-ICNN is very slightly better than RoNCA-ICNN (on average but with higher standard deviation). 

\begin{table}[!htbp]
\centering
\caption{Comparison of methods (mean $\pm$ std over 10 runs) on target function $f(x)$~\ref{eq:fi_sum} with training noise $\sigma=0.00$.}
\label{tab:fi_sum_noise_000}
\resizebox{\textwidth}{!}{%
\begin{tabular}{lcccccc}
\toprule
Method
& Train MSE
& Test MSE
& Grad MSE
& $R^2$
& Train Time (s)
& Test Time (s) \\
\midrule

Non-smooth convex regression
& $3.949\times10^{-11}\pm1.988\times10^{-12}$
& $0.433\pm0.015$
& $0.654\pm0.017$
& $0.9755\pm0.0015$
& $293.32\pm34.23$
& $0.004\pm0.002$ \\

Sparse Convex Regression
& $4.120\times10^{-7}\pm2.265\times10^{-8}$
& $0.445\pm0.014$
& $0.658\pm0.017$
& $0.9748\pm0.0014$
& $\mathbf{1.60\pm0.23}$
& $0.005\pm0.001$ \\

Full smooth convex regression
& $3.018\times10^{-14}\pm3.001\times10^{-14}$
& $2.128\times10^{-1}\pm1.076\times10^{-2}$
& $1.537\times10^{-1}\pm7.586\times10^{-3}$
& $0.9880\pm4.727\times10^{-4}$
& $252.14\pm11.51$
& $101.483\pm7.746$ \\

Smooth convex regression CP
& $1.839\times10^{-14}\pm2.421\times10^{-15}$
& $3.031\times10^{-1}\pm1.773\times10^{-2}$
& $2.238\times10^{-1}\pm1.124\times10^{-2}$
& $0.9829\pm7.639\times10^{-4}$
& $3.25\pm0.11$
& $74.716\pm4.839$ \\

Convex Kernel Estimator
& $5.168\times10^{-2}\pm7.487\times10^{-3}$
& $8.309\times10^{-2}\pm6.917\times10^{-3}$
& $9.897\times10^{-2}\pm6.441\times10^{-3}$
& $0.9953\pm0.0003$
& $3.34\pm0.21$
& $0.017\pm0.002$ \\

MLP
& $5.068\times10^{-3}\pm1.398\times10^{-3}$
& $\mathbf{8.903\times10^{-3}\pm2.624\times10^{-3}}$
& $\mathbf{2.164\times10^{-2}\pm6.949\times10^{-3}}$
& $\mathbf{0.9995\pm1.326\times10^{-4}}$
& $2.73\pm1.12$
& $\mathbf{0.003\pm0.000}$ \\

ICNN
& $1.222\times10^{-1}\pm3.559\times10^{-2}$
& $1.692\times10^{-1}\pm3.987\times10^{-2}$
& $1.879\times10^{-1}\pm4.278\times10^{-2}$
& $0.9904\pm0.0025$
& $3.70\pm0.06$
& $0.006\pm0.000$ \\

SOC-ICNN
& $3.229\times10^{-2}\pm9.392\times10^{-3}$
& $3.846\times10^{-2}\pm9.905\times10^{-3}$
& $6.387\times10^{-2}\pm1.395\times10^{-2}$
& $0.9978\pm6.171\times10^{-4}$
& $4.30\pm0.06$
& $0.005\pm0.000$ \\

RoNCA-ICNN
& $4.604\times10^{-2}\pm4.941\times10^{-3}$
& $5.165\times10^{-2}\pm4.927\times10^{-3}$
& $8.194\times10^{-2}\pm6.767\times10^{-3}$
& $0.9971\pm2.701\times10^{-4}$
& $5.16\pm0.08$
& $0.007\pm0.000$ \\

\bottomrule
\end{tabular}%
}
\end{table}

\begin{table}[!htbp]
\centering
\caption{Comparison of methods (mean $\pm$ std over 10 runs) on target function $f(x)$~\ref{eq:fi_sum} with training noise $\sigma=0.01$.}
\label{tab:results_fisum_noise001}
\resizebox{\textwidth}{!}{%
\begin{tabular}{lcccccc}
\toprule
Method
& Train MSE
& Test MSE
& Grad MSE
& $R^2$
& Train Time (s)
& Test Time (s) \\
\midrule

Non-smooth convex regression
& $3.926\times10^{-11}\pm2.072\times10^{-12}$
& $0.431\pm0.014$
& $0.653\pm0.018$
& $0.9756\pm0.0013$
& $279.21\pm8.94$
& $0.005\pm0.002$ \\

Sparse Convex Regression
& $4.122\times10^{-7}\pm2.329\times10^{-8}$
& $0.445\pm0.014$
& $0.658\pm0.017$
& $0.9748\pm0.0014$
& $\mathbf{1.65\pm0.22}$
& $0.006\pm0.001$ \\

Full smooth convex regression
& $3.591\times10^{-14}\pm3.713\times10^{-14}$
& $2.135\times10^{-1}\pm1.110\times10^{-2}$
& $1.539\times10^{-1}\pm7.637\times10^{-3}$
& $0.9880\pm4.721\times10^{-4}$
& $255.37\pm13.62$
& $103.286\pm6.205$ \\

Smooth convex regression CP
& $2.200\times10^{-14}\pm4.862\times10^{-15}$
& $3.033\times10^{-1}\pm1.724\times10^{-2}$
& $2.239\times10^{-1}\pm1.122\times10^{-2}$
& $0.9829\pm7.552\times10^{-4}$
& $3.24\pm0.10$
& $76.823\pm4.833$ \\

Convex Kernel Estimator
& $5.173\times10^{-2}\pm7.567\times10^{-3}$
& $8.307\times10^{-2}\pm6.975\times10^{-3}$
& $9.894\times10^{-2}\pm6.437\times10^{-3}$
& $0.9953\pm0.0004$
& $3.34\pm0.23$
& $0.017\pm0.004$ \\

MLP
& $5.349\times10^{-3}\pm1.744\times10^{-3}$
& $\mathbf{9.187\times10^{-3}\pm3.227\times10^{-3}}$
& $\mathbf{2.207\times10^{-2}\pm8.008\times10^{-3}}$
& $\mathbf{0.9995\pm1.660\times10^{-4}}$
& $2.38\pm0.03$
& $\mathbf{0.003\pm0.000}$ \\

ICNN
& $1.284\times10^{-1}\pm3.322\times10^{-2}$
& $1.758\times10^{-1}\pm3.781\times10^{-2}$
& $1.956\times10^{-1}\pm4.018\times10^{-2}$
& $0.9901\pm0.0023$
& $3.72\pm0.04$
& $0.006\pm0.000$ \\

SOC-ICNN
& $3.189\times10^{-2}\pm9.668\times10^{-3}$
& $3.786\times10^{-2}\pm1.003\times10^{-2}$
& $6.268\times10^{-2}\pm1.390\times10^{-2}$
& $0.9978\pm6.251\times10^{-4}$
& $4.33\pm0.06$
& $0.005\pm0.000$ \\

RoNCA-ICNN
& $4.649\times10^{-2}\pm4.137\times10^{-3}$
& $5.254\times10^{-2}\pm4.586\times10^{-3}$
& $8.221\times10^{-2}\pm5.354\times10^{-3}$
& $0.9970\pm2.683\times10^{-4}$
& $5.17\pm0.06$
& $0.007\pm0.000$ \\

\bottomrule
\end{tabular}%
}
\end{table}

\begin{table}[htbp]
\centering
\caption{Comparison of methods (mean $\pm$ std over 10 runs) on target function $f(x)$~\ref{eq:fi_sum} with training noise $\sigma=0.02$.}
\label{tab:results_fisum_noise002}
\resizebox{\textwidth}{!}{%
\begin{tabular}{lcccccc}
\toprule
Method
& Train MSE
& Test MSE
& Grad MSE
& $R^2$
& Train Time (s)
& Test Time (s) \\
\midrule

Non-smooth convex regression
& $3.889\times10^{-11}\pm2.422\times10^{-12}$
& $0.428\pm0.014$
& $0.652\pm0.017$
& $0.9758\pm0.0013$
& $277.39\pm7.31$
& $0.004\pm0.001$ \\

Sparse Convex Regression
& $4.132\times10^{-7}\pm2.347\times10^{-8}$
& $0.445\pm0.013$
& $0.658\pm0.018$
& $0.9748\pm0.0013$
& $\mathbf{1.44\pm0.10}$
& $0.005\pm0.001$ \\

Full smooth convex regression
& $1.793\times10^{-14}\pm6.514\times10^{-15}$
& $2.137\times10^{-1}\pm1.014\times10^{-2}$
& $1.542\times10^{-1}\pm7.788\times10^{-3}$
& $0.9879\pm4.638\times10^{-4}$
& $261.01\pm14.28$
& $100.620\pm8.325$ \\

Smooth convex regression CP
& $2.902\times10^{-14}\pm2.197\times10^{-14}$
& $3.030\times10^{-1}\pm1.676\times10^{-2}$
& $2.242\times10^{-1}\pm1.121\times10^{-2}$
& $0.9829\pm7.278\times10^{-4}$
& $3.55\pm0.65$
& $75.254\pm6.251$ \\

Convex Kernel Estimator
& $5.196\times10^{-2}\pm7.648\times10^{-3}$
& $8.306\times10^{-2}\pm7.040\times10^{-3}$
& $9.893\times10^{-2}\pm6.434\times10^{-3}$
& $0.9953\pm0.0004$
& $3.32\pm0.20$
& $0.017\pm0.002$ \\

MLP
& $5.430\times10^{-3}\pm1.700\times10^{-3}$
& $\mathbf{9.293\times10^{-3}\pm3.640\times10^{-3}}$
& $\mathbf{2.166\times10^{-2}\pm7.336\times10^{-3}}$
& $\mathbf{0.9995\pm1.906\times10^{-4}}$
& $2.38\pm0.04$
& $\mathbf{0.003\pm0.000}$ \\

ICNN
& $1.272\times10^{-1}\pm3.337\times10^{-2}$
& $1.755\times10^{-1}\pm3.961\times10^{-2}$
& $1.941\times10^{-1}\pm4.013\times10^{-2}$
& $0.9901\pm0.0022$
& $3.70\pm0.10$
& $0.006\pm0.000$ \\

SOC-ICNN
& $3.303\times10^{-2}\pm8.551\times10^{-3}$
& $3.863\times10^{-2}\pm8.817\times10^{-3}$
& $6.372\times10^{-2}\pm1.229\times10^{-2}$
& $0.9978\pm5.576\times10^{-4}$
& $4.30\pm0.13$
& $0.005\pm0.000$ \\

RoNCA-ICNN
& $4.659\times10^{-2}\pm4.478\times10^{-3}$
& $5.191\times10^{-2}\pm4.919\times10^{-3}$
& $8.235\times10^{-2}\pm6.136\times10^{-3}$
& $0.9971\pm2.662\times10^{-4}$
& $5.14\pm0.15$
& $0.007\pm0.000$ \\

\bottomrule
\end{tabular}%
}
\end{table}

\begin{table}[htbp]
\centering
\caption{Comparison of methods (mean $\pm$ std over 10 runs) on target function $f(x)$~\ref{eq:fi_sum} with training noise $\sigma=0.05$.}
\label{tab:results_fisum_noise005}
\resizebox{\textwidth}{!}{%
\begin{tabular}{lcccccc}
\toprule
Method
& Train MSE
& Test MSE
& Grad MSE
& $R^2$
& Train Time (s)
& Test Time (s) \\
\midrule

Non-smooth convex regression
& $4.009\times10^{-11}\pm2.569\times10^{-12}$
& $0.432\pm0.014$
& $0.654\pm0.018$
& $0.9756\pm0.0013$
& $280.14\pm10.11$
& $0.004\pm0.001$ \\

Sparse Convex Regression
& $4.188\times10^{-7}\pm2.406\times10^{-8}$
& $0.445\pm0.012$
& $0.657\pm0.017$
& $0.9749\pm0.0013$
& $\mathbf{1.46\pm0.16}$
& $0.005\pm0.001$ \\

Full smooth convex regression
& $2.575\times10^{-14}\pm1.481\times10^{-14}$
& $2.126\times10^{-1}\pm9.545\times10^{-3}$
& $1.555\times10^{-1}\pm8.178\times10^{-3}$
& $0.9880\pm4.512\times10^{-4}$
& $259.63\pm21.57$
& $102.299\pm8.063$ \\

Smooth convex regression CP
& $1.370\times10^{-13}\pm1.678\times10^{-13}$
& $2.995\times10^{-1}\pm1.548\times10^{-2}$
& $2.247\times10^{-1}\pm1.121\times10^{-2}$
& $0.9831\pm7.579\times10^{-4}$
& $4.12\pm1.27$
& $74.415\pm5.066$ \\

Convex Kernel Estimator
& $5.365\times10^{-2}\pm7.906\times10^{-3}$
& $8.318\times10^{-2}\pm7.270\times10^{-3}$
& $9.897\times10^{-2}\pm6.430\times10^{-3}$
& $0.9953\pm0.0004$
& $3.35\pm0.28$
& $0.016\pm0.002$ \\

MLP
& $7.140\times10^{-3}\pm2.014\times10^{-3}$
& $\mathbf{9.795\times10^{-3}\pm3.846\times10^{-3}}$
& $\mathbf{2.269\times10^{-2}\pm8.559\times10^{-3}}$
& $\mathbf{0.9995\pm1.996\times10^{-4}}$
& $2.34\pm0.07$
& $\mathbf{0.003\pm0.000}$ \\

ICNN
& $1.261\times10^{-1}\pm3.159\times10^{-2}$
& $1.718\times10^{-1}\pm3.412\times10^{-2}$
& $1.903\times10^{-1}\pm3.628\times10^{-2}$
& $0.9903\pm0.0021$
& $3.66\pm0.12$
& $0.005\pm0.000$ \\

SOC-ICNN
& $3.486\times10^{-2}\pm8.633\times10^{-3}$
& $3.918\times10^{-2}\pm8.771\times10^{-3}$
& $6.413\times10^{-2}\pm1.197\times10^{-2}$
& $0.9978\pm5.503\times10^{-4}$
& $4.25\pm0.14$
& $0.005\pm0.000$ \\

RoNCA-ICNN
& $4.793\times10^{-2}\pm4.518\times10^{-3}$
& $5.224\times10^{-2}\pm5.380\times10^{-3}$
& $8.191\times10^{-2}\pm6.519\times10^{-3}$
& $0.9971\pm2.908\times10^{-4}$
& $5.08\pm0.17$
& $0.007\pm0.000$ \\

\bottomrule
\end{tabular}%
}
\end{table}

\begin{table}[htbp]
\centering
\caption{Comparison of methods (mean $\pm$ std over 10 runs) on target function $f(x)$~\ref{eq:fi_sum} with training noise $\sigma=0.08$.}
\label{tab:results_fisum_noise008}
\resizebox{\textwidth}{!}{%
\begin{tabular}{lcccccc}
\toprule
Method
& Train MSE
& Test MSE
& Grad MSE
& $R^2$
& Train Time (s)
& Test Time (s) \\
\midrule

Non-smooth convex regression
& $4.217\times10^{-11}\pm4.296\times10^{-12}$
& $0.431\pm0.013$
& $0.654\pm0.018$
& $0.9757\pm0.0013$
& $283.38\pm9.89$
& $0.005\pm0.001$ \\

Sparse Convex Regression
& $4.403\times10^{-7}\pm4.403\times10^{-8}$
& $0.444\pm0.011$
& $0.658\pm0.018$
& $0.9749\pm0.0013$
& $\mathbf{1.49\pm0.18}$
& $0.005\pm0.000$ \\

Full smooth convex regression
& $1.068\times10^{-13}\pm1.541\times10^{-13}$
& $2.114\times10^{-1}\pm8.843\times10^{-3}$
& $1.582\times10^{-1}\pm8.718\times10^{-3}$
& $0.9881\pm4.611\times10^{-4}$
& $279.99\pm30.71$
& $100.522\pm7.541$ \\

Smooth convex regression CP
& $2.100\times10^{-12}\pm4.280\times10^{-12}$
& $2.930\times10^{-1}\pm1.442\times10^{-2}$
& $2.256\times10^{-1}\pm1.153\times10^{-2}$
& $0.9835\pm8.425\times10^{-4}$
& $6.06\pm0.72$
& $75.606\pm3.372$ \\

Convex Kernel Estimator
& $5.686\times10^{-2}\pm8.184\times10^{-3}$
& $8.348\times10^{-2}\pm7.548\times10^{-3}$
& $9.911\times10^{-2}\pm6.435\times10^{-3}$
& $0.9953\pm0.0004$
& $3.37\pm0.26$
& $0.016\pm0.002$ \\

MLP
& $1.028\times10^{-2}\pm2.323\times10^{-3}$
& $\mathbf{1.077\times10^{-2}\pm3.457\times10^{-3}}$
& $\mathbf{2.404\times10^{-2}\pm7.845\times10^{-3}}$
& $\mathbf{0.9994\pm1.747\times10^{-4}}$
& $2.30\pm0.02$
& $\mathbf{0.003\pm0.000}$ \\

ICNN
& $1.280\times10^{-1}\pm2.071\times10^{-2}$
& $1.707\times10^{-1}\pm2.512\times10^{-2}$
& $1.883\times10^{-1}\pm2.488\times10^{-2}$
& $0.9904\pm0.0014$
& $3.67\pm0.26$
& $0.006\pm0.000$ \\

SOC-ICNN
& $3.866\times10^{-2}\pm9.429\times10^{-3}$
& $3.982\times10^{-2}\pm9.476\times10^{-3}$
& $6.479\times10^{-2}\pm1.322\times10^{-2}$
& $0.9977\pm5.919\times10^{-4}$
& $4.26\pm0.33$
& $0.005\pm0.000$ \\

RoNCA-ICNN
& $5.133\times10^{-2}\pm5.460\times10^{-3}$
& $5.201\times10^{-2}\pm5.599\times10^{-3}$
& $8.125\times10^{-2}\pm6.742\times10^{-3}$
& $0.9971\pm3.249\times10^{-4}$
& $5.07\pm0.38$
& $0.007\pm0.001$ \\

\bottomrule
\end{tabular}%
}
\end{table}

\begin{table}[htbp]
\centering
\caption{Comparison of methods (mean $\pm$ std over 10 runs) on target function $f(x)$~\ref{eq:fi_sum} with training noise $\sigma=0.1$.}
\label{tab:results_fisum_noise01}
\resizebox{\textwidth}{!}{%
\begin{tabular}{lcccccc}
\toprule
Method
& Train MSE
& Test MSE
& Grad MSE
& $R^2$
& Train Time (s)
& Test Time (s) \\
\midrule

Non-smooth convex regression
& $4.346\times10^{-11}\pm5.093\times10^{-12}$
& $0.429\pm0.012$
& $0.654\pm0.019$
& $0.9758\pm0.0012$
& $282.55\pm8.22$
& $0.004\pm0.000$ \\

Sparse Convex Regression
& $4.536\times10^{-7}\pm4.979\times10^{-8}$
& $0.444\pm0.011$
& $0.659\pm0.018$
& $0.9749\pm0.0013$
& $\mathbf{1.54\pm0.25}$
& $0.005\pm0.000$ \\

Full smooth convex regression
& $2.307\times10^{-7}\pm7.295\times10^{-7}$
& $2.098\times10^{-1}\pm8.777\times10^{-3}$
& $1.611\times10^{-1}\pm9.073\times10^{-3}$
& $0.9882\pm5.357\times10^{-4}$
& $325.24\pm74.15$
& $95.270\pm7.228$ \\

Smooth convex regression CP
& $2.311\times10^{-7}\pm7.307\times10^{-7}$
& $2.866\times10^{-1}\pm1.348\times10^{-2}$
& $2.279\times10^{-1}\pm1.141\times10^{-2}$
& $0.9838\pm7.913\times10^{-4}$
& $8.57\pm4.58$
& $76.624\pm5.692$ \\

Convex Kernel Estimator
& $5.796\times10^{-2}\pm4.166\times10^{-3}$
& $8.209\times10^{-2}\pm1.009\times10^{-2}$
& $9.698\times10^{-2}\pm8.510\times10^{-3}$
& $0.9954\pm0.0005$
& $3.27\pm0.10$
& $0.018\pm0.003$ \\

MLP
& $1.303\times10^{-2}\pm2.487\times10^{-3}$
& $\mathbf{1.155\times10^{-2}\pm3.534\times10^{-3}}$
& $\mathbf{2.456\times10^{-2}\pm7.619\times10^{-3}}$
& $\mathbf{0.9994\pm1.814\times10^{-4}}$
& $2.31\pm0.02$
& $\mathbf{0.003\pm0.000}$ \\

ICNN
& $1.345\times10^{-1}\pm2.191\times10^{-2}$
& $1.725\times10^{-1}\pm2.444\times10^{-2}$
& $1.916\times10^{-1}\pm2.523\times10^{-2}$
& $0.9902\pm0.0015$
& $3.60\pm0.04$
& $0.005\pm0.000$ \\

SOC-ICNN
& $4.166\times10^{-2}\pm1.015\times10^{-2}$
& $3.957\times10^{-2}\pm9.848\times10^{-3}$
& $6.426\times10^{-2}\pm1.379\times10^{-2}$
& $0.9978\pm6.184\times10^{-4}$
& $4.18\pm0.04$
& $0.005\pm0.000$ \\

RoNCA-ICNN
& $5.459\times10^{-2}\pm4.759\times10^{-3}$
& $5.302\times10^{-2}\pm5.544\times10^{-3}$
& $8.206\times10^{-2}\pm5.747\times10^{-3}$
& $0.9970\pm3.091\times10^{-4}$
& $5.01\pm0.04$
& $0.007\pm0.000$ \\

\bottomrule
\end{tabular}%
}
\end{table}

\begin{table}[htbp]
\centering
\caption{Comparison of methods (mean $\pm$ std over 10 runs) on target function $f(x)$~\ref{eq:fi_sum} with training noise $\sigma=0.2$.}
\label{tab:results_fisum_noise02}
\resizebox{\textwidth}{!}{%
\begin{tabular}{lcccccc}
\toprule
Method
& Train MSE
& Test MSE
& Grad MSE
& $R^2$
& Train Time (s)
& Test Time (s) \\
\midrule

Non-smooth convex regression
& $6.015\times10^{-6}\pm1.390\times10^{-5}$
& $0.427\pm0.015$
& $0.658\pm0.019$
& $0.9759\pm0.0014$
& $307.14\pm28.41$
& $0.004\pm0.001$ \\

Sparse Convex Regression
& $6.645\times10^{-6}\pm1.387\times10^{-5}$
& $0.441\pm0.016$
& $0.663\pm0.020$
& $0.9751\pm0.0014$
& $\mathbf{1.56\pm0.21}$
& $0.006\pm0.001$ \\

Full smooth convex regression
& $1.965\times10^{-4}\pm1.674\times10^{-4}$
& $1.929\times10^{-1}\pm1.116\times10^{-2}$
& $2.111\times10^{-1}\pm1.936\times10^{-2}$
& $0.9891\pm7.927\times10^{-4}$
& $600.20\pm47.60$
& $89.188\pm5.151$ \\

Smooth convex regression CP
& $1.966\times10^{-4}\pm1.674\times10^{-4}$
& $2.218\times10^{-1}\pm1.727\times10^{-2}$
& $2.453\times10^{-1}\pm1.727\times10^{-2}$
& $0.9875\pm1.142\times10^{-3}$
& $71.53\pm15.25$
& $79.727\pm5.832$ \\

Convex Kernel Estimator
& $8.289\times10^{-2}\pm6.218\times10^{-3}$
& $8.490\times10^{-2}\pm1.112\times10^{-2}$
& $9.847\times10^{-2}\pm8.694\times10^{-3}$
& $0.9952\pm0.0006$
& $3.25\pm0.08$
& $0.016\pm0.002$ \\

MLP
& $3.600\times10^{-2}\pm4.434\times10^{-3}$
& $\mathbf{1.891\times10^{-2}\pm4.375\times10^{-3}}$
& $\mathbf{3.228\times10^{-2}\pm6.407\times10^{-3}}$
& $\mathbf{0.9989\pm2.294\times10^{-4}}$
& $2.40\pm0.11$
& $\mathbf{0.003\pm0.000}$ \\

ICNN
& $1.597\times10^{-1}\pm3.107\times10^{-2}$
& $1.761\times10^{-1}\pm3.259\times10^{-2}$
& $1.923\times10^{-1}\pm3.447\times10^{-2}$
& $0.9900\pm0.0020$
& $3.69\pm0.05$
& $0.006\pm0.000$ \\

SOC-ICNN
& $6.670\times10^{-2}\pm1.121\times10^{-2}$
& $4.246\times10^{-2}\pm1.008\times10^{-2}$
& $6.646\times10^{-2}\pm1.430\times10^{-2}$
& $0.9976\pm6.311\times10^{-4}$
& $4.30\pm0.04$
& $0.005\pm0.000$ \\

RoNCA-ICNN
& $8.120\times10^{-2}\pm7.242\times10^{-3}$
& $5.364\times10^{-2}\pm4.624\times10^{-3}$
& $8.240\times10^{-2}\pm7.273\times10^{-3}$
& $0.9970\pm2.525\times10^{-4}$
& $5.15\pm0.05$
& $0.007\pm0.000$ \\

\bottomrule
\end{tabular}%
}
\end{table}

\begin{figure}[!htbp]
  \centering
    \includegraphics[width=\textwidth]{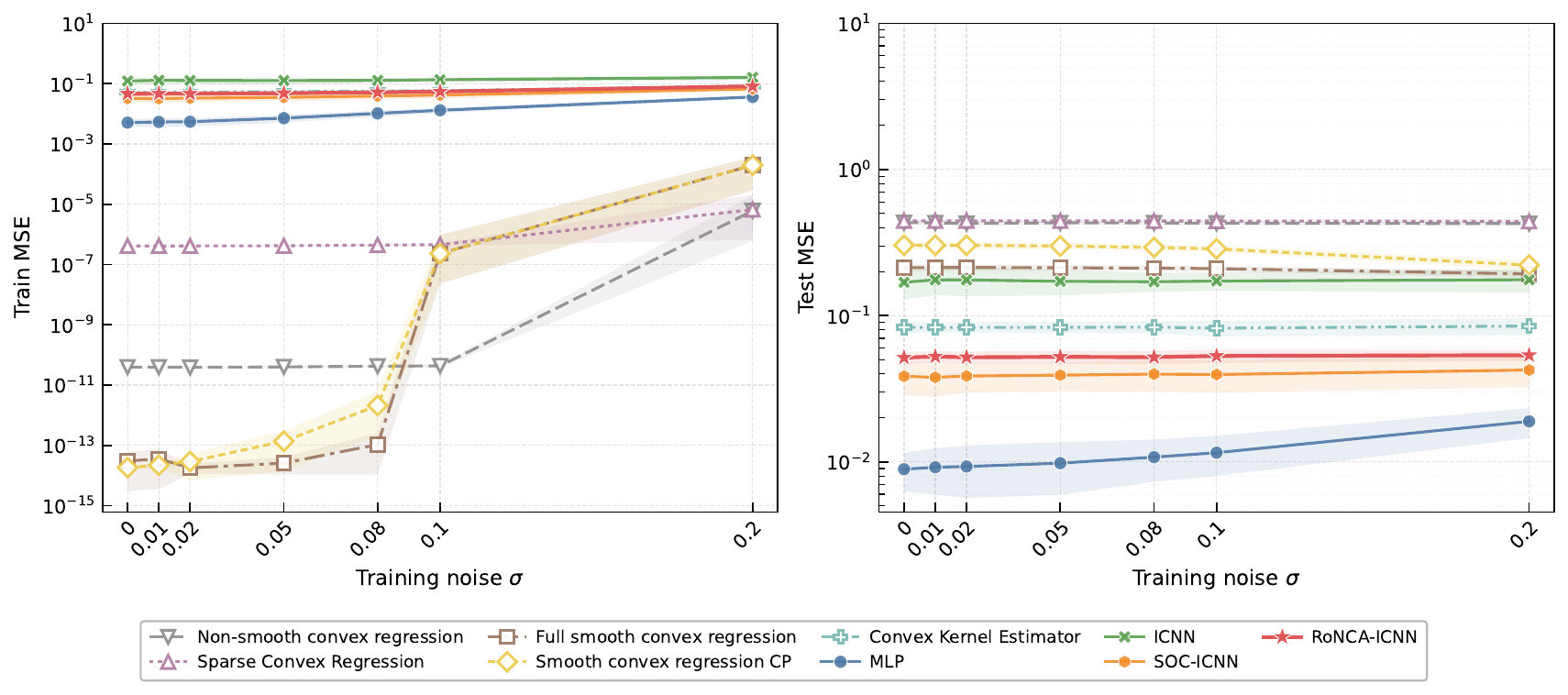}
    \caption{Comparison of methods (mean $\pm$ std over 10 runs).
    The target function is defined in Eq.~\ref{eq:fi_sum}.
    All other experimental settings, including the training protocol,
    are identical to those used for the squared-norm target function
    $f(x)=\|x\|_2^2$.  (Fig.~\ref{fig:noise-sweep-sqnorm}). The MLP test errors differ from those in Fig.~\ref{fig:all-1} which reports RMSE rather than MSE. The training protocols also differ: Adam (1000 epochs) there versus AdamW (300 epochs) followed by optional L-BFGS refinement (up to 100 iterations).}
\end{figure}

\section{ICNN ablation studies}
\label{sec:icnn-ablation}


In the following ablation studies, we vary one factor at a time while keeping all other experimental settings fixed as specified in Table~\ref{tab:icnn-baseline-setting}. The ICNN with two hidden layers of width 64 and Softplus activation serves as a common reference configuration. For the quadratic target function $f(x)=\|x\|_2^2$, the true Hessian is $\nabla^2 f(x)=2I_d$, providing a reference for evaluating the curvature of the learned functions.
Table~\ref{tab:icnn-baseline-setting} collects all the baseline settings. 

Table~\ref{tab:icnn-activation-dim5}  compares the performance of different activation functions. Among the considered activations, Squared ReLU achieves the lowest test and gradient errors, while also requiring less computational time than Softplus. This advantage is partly explained by its compatibility with the quadratic target function. However, Squared ReLU belongs to $C^{1,1}$ and has an unbounded first derivative, whereas Softplus is $C^\infty$ with bounded first and second derivatives. We therefore retain Softplus as the baseline activation, particularly when smoothness is important. As expected, the non convex activation Tanh does not preserve the convexity guarantee and exhibits substantial convexity violations.

Table~\ref{tab:icnn-depth-dim5} investigates the influence of network depth while keeping the hidden width fixed at 64. Increasing the number of hidden layers consistently reduces both the test MSE and gradient MSE, but also increases computational time. In particular, the test MSE decreases from $1.121\times10^{-1}$ with one hidden layer to $4.984\times10^{-2}$ with four hidden layers, while the runtime increases from $15.78$ s to $51.05$ s. These results indicate that greater depth improves approximation accuracy in this setting, at the cost of increased computation.

Table~\ref{tab:icnn-width-dim5} examines the effect of hidden-layer width. Interestingly, increasing the width does not necessarily improve performance. The architecture with width 32 achieves the lowest test MSE and gradient MSE, while also requiring fewer parameters and less computational time than the width 64 baseline. Further increasing the width to 128 or 256 leads to higher prediction errors and computational costs. 


\begin{table}[!htbp]
\centering
\caption{Baseline configuration for the ICNN ablation study.}
\label{tab:icnn-baseline-setting}
\begin{adjustbox}{max width=\linewidth}
\begin{tabular}{ll}
\toprule
Setting & Baseline value \\
\midrule
Target function & $f(x)=\|x\|_2^2$ \\
Input dimension / domain & $d=5$, \quad $x\in[-2,2]^5$ \\
Train / test samples & $500$ / $1000$ \\
Training noise & $\sigma=0.1$ \\
Independent seeds & $10$ \\
Architecture & $64$--$64$ ($4{,}934$ parameters) \\
Activation & Softplus \\
Training & AdamW (2000 epochs) $+$ L-BFGS (100 iterations) \\
\bottomrule
\end{tabular}
\end{adjustbox}
\end{table}


\begin{table}[!htbp]
\centering
\caption{Activation function ablation with a $2\times64$ architecture.}
\label{tab:icnn-activation-dim5}
\begin{adjustbox}{max width=\textwidth}
\begin{tabular}{lcrrrrrr}
\toprule
Activation
& Regularity
& Test MSE
& Gradient MSE
& $R^2$
& Convexity viol.
& Min.\ Hessian eig.
& Time (s) \\
\midrule

Softplus (Baseline)
& $C^\infty$
& $7.158\times10^{-2}\pm4.078\times10^{-2}$
& $1.044\times10^{-1}\pm5.808\times10^{-2}$
& $0.98998\pm0.00555$
& $0$
& $0.301\pm0.151$
& $29.96\pm1.44$ \\

LogSumExp
& $C^\infty$
& $1.195\times10^{-1}\pm2.416\times10^{-2}$
& $2.076\times10^{-1}\pm3.787\times10^{-2}$
& $0.98322\pm0.00312$
& $0$
& $0.127\pm0.050$
& $28.87\pm1.03$ \\

Quadratic-Softplus
& $C^\infty$
& $3.598\times10^{-2}\pm6.586\times10^{-3}$
& $6.153\times10^{-2}\pm1.038\times10^{-2}$
& $0.99495\pm0.00086$
& $0$
& $0.335\pm0.128$
& $31.02\pm0.82$ \\

Smoothed ReLU
& $C^\infty$
& $5.231\times10^{-2}\pm1.724\times10^{-2}$
& $8.972\times10^{-2}\pm2.594\times10^{-2}$
& $0.99267\pm0.00229$
& $0$
& $0.350\pm0.122$
& $22.52\pm0.97$ \\

\midrule
ReLU
& $C^{0,1}$
& $5.932\times10^{-2}\pm9.018\times10^{-3}$
& $1.398\times10^{-1}\pm9.816\times10^{-3}$
& $0.99166\pm0.00117$
& $2.249\times10^{-7}\pm4.857\times10^{-7}$
& $0.000\pm0.000$
& $18.74\pm0.83$ \\

Leaky ReLU
& $C^{0,1}$
& $5.819\times10^{-2}\pm9.284\times10^{-3}$
& $1.372\times10^{-1}\pm1.003\times10^{-2}$
& $0.99181\pm0.00129$
& $0$
& $0.000\pm0.000$
& $20.14\pm0.28$ \\

ELU
& $C^{1,1}$
& $2.135\times10^{-2}\pm3.409\times10^{-3}$
& $3.848\times10^{-2}\pm5.109\times10^{-3}$
& $0.99699\pm0.00049$
& $0$
& $0.347\pm0.114$
& $25.13\pm0.28$ \\

Squared ReLU
& $C^{1,1}$
& $\mathbf{8.112\times10^{-3}\pm2.314\times10^{-3}}$
& $\mathbf{1.136\times10^{-2}\pm3.381\times10^{-3}}$
& $\mathbf{0.99886\pm0.00032}$
& $0$
& $1.574\pm0.071$
& $19.51\pm0.28$ \\

\midrule
Tanh (non-convex)
& $C^\infty$
& $6.254\times10^{-2}\pm1.290\times10^{-2}$
& $2.156\times10^{-1}\pm3.993\times10^{-2}$
& $0.99119\pm0.00185$
& $2.256\pm0.594$
& $-4.919\pm0.875$
& $17.90\pm0.67$ \\

\bottomrule
\end{tabular}
\end{adjustbox}
\end{table}



\begin{table}[!htbp]
\centering
\caption{Network depth ablation with hidden width fixed at $64$.}
\label{tab:icnn-depth-dim5}
\begin{adjustbox}{max width=\textwidth}
\begin{tabular}{lrrrrrr}
\toprule
Architecture
& Params.
& Test MSE 
& Gradient MSE 
& $R^2$ 
& Min.\ Hessian eig.
& Time (s) \\
\midrule

$1\times64$
& 454
& $1.121\times10^{-1}\pm5.675\times10^{-2}$
& $1.649\times10^{-1}\pm8.772\times10^{-2}$
& $0.98421\pm0.00809$
& $0.222\pm0.154$
& $15.78\pm0.39$ \\

$2\times64$ (Baseline)
& 4,934
& $7.158\times10^{-2}\pm4.078\times10^{-2}$
& $1.044\times10^{-1}\pm5.808\times10^{-2}$
& $0.98998\pm0.00555$
& $0.301\pm0.151$
& $29.96\pm1.44$ \\

$3\times64$
& 9,414
& $5.952\times10^{-2}\pm3.242\times10^{-2}$
& $8.743\times10^{-2}\pm4.364\times10^{-2}$
& $0.99170\pm0.00435$
& $0.330\pm0.142$
& $39.16\pm0.61$ \\

$4\times64$
& 13,894
& $\mathbf{4.984\times10^{-2}\pm3.531\times10^{-2}}$
& $\mathbf{7.579\times10^{-2}\pm4.748\times10^{-2}}$
& $\mathbf{0.99302\pm0.00485}$
& $0.348\pm0.131$
& $51.05\pm0.58$ \\
\bottomrule
\end{tabular}
\end{adjustbox}
\end{table}

\begin{table}[!htbp]
\centering
\caption{Network width ablation with two hidden layers.}
\label{tab:icnn-width-dim5}
\begin{adjustbox}{max width=\textwidth}
\begin{tabular}{lrrrrrr}
\toprule
Architecture
& Params.
& Test MSE 
& Gradient MSE 
& $R^2$ 
& Min.\ Hessian eig.
& Time (s) \\
\midrule

$2\times16$
& 470
& $6.608\times10^{-2}\pm1.061\times10^{-2}$
& $1.029\times10^{-1}\pm7.126\times10^{-3}$
& $0.99070\pm0.00143$
& $0.301\pm0.118$
& $16.50\pm0.26$ \\

$2\times32$
& 1,446
& $\mathbf{3.989\times10^{-2}\pm6.538\times10^{-3}}$
& $\mathbf{6.011\times10^{-2}\pm9.895\times10^{-3}}$
& $\mathbf{0.99438\pm0.00094}$
& $0.469\pm0.115$
& $20.17\pm0.70$ \\

$2\times64$ (Baseline)
& 4,934
& $7.158\times10^{-2}\pm4.078\times10^{-2}$
& $1.044\times10^{-1}\pm5.808\times10^{-2}$
& $0.98998\pm0.00555$
& $0.301\pm0.151$
& $29.96\pm1.44$ \\

$2\times128$
& 18,054
& $1.364\times10^{-1}\pm2.551\times10^{-2}$
& $2.264\times10^{-1}\pm2.836\times10^{-2}$
& $0.98084\pm0.00333$
& $0.123\pm0.027$
& $40.72\pm0.46$ \\

$2\times256$
& 68,870
& $1.153\times10^{-1}\pm2.598\times10^{-2}$
& $1.576\times10^{-1}\pm2.288\times10^{-2}$
& $0.98382\pm0.00342$
& $0.227\pm0.030$
& $52.82\pm1.05$ \\
\bottomrule
\end{tabular}
\end{adjustbox}
\end{table}

\FloatBarrier
\section{Color transfer application}\label{app.ct}

This appendix describes the color transfer procedures used in
\Cref{sec:color-transfer}. We first present the finite SSNB formulation
of \cite{paty2020regularity} and its numerical implementation. Then we introduce the ICNN-based approach. Both implementations use the same coarse color quantization and the same entropically regularized transport update rule. They differ in the representation and fitting of the potential and in the evaluation of the resulting map at new colors.

\subsection{Color transfer with the SSNB potential}
\label{app:ct-discrete-ssnb}

\paragraph{Quantized source and target measures.}
Let $I_s$ and $I_t$ denote the sets of source and target pixel indices,
with $N_s=|I_s|$ and $N_t=|I_t|$. The corresponding RGB values are
$X_p\in[0,1]^3$ for $p\in I_s$ and $Y_r\in[0,1]^3$ for $r\in I_t$.

We quantize the source and target color point clouds independently using
$k$-means, obtaining coarse centroids
$\{x_i\}_{i=1}^{m_s}$ and $\{y_j\}_{j=1}^{m_t}$ and assignment maps
\[
c_s:I_s\to\{1,\ldots,m_s\},
\qquad
c_t:I_t\to\{1,\ldots,m_t\}
\]
where $c_s(p)=i$ means that the source pixel $p$ is assigned to the source centroid $x_i$, and $c_t(r)=j$ means that the target pixel $r$ is assigned to the target centroid $y_j$.
The centroid weights are the proportions of original pixels assigned to
each cluster:
\[
a_i=\frac{|\{p\in I_s:c_s(p)=i\}|}{N_s},
\qquad
b_j=\frac{|\{r\in I_t:c_t(r)=j\}|}{N_t}.
\]
Thus $a_i,b_j\geq0$, $\sum_{i=1}^{m_s}a_i=1$, and
$\sum_{j=1}^{m_t}b_j=1$. The quantized empirical measures are
\begin{equation}
\label{eq:ct-quantized-measures}
\widehat\mu_{s,c}=\sum_{i=1}^{m_s}a_i\delta_{x_i},
\qquad
\widehat\nu_{t,c}=\sum_{j=1}^{m_t}b_j\delta_{y_j}.
\end{equation}

We write
\begin{equation}
\label{eq:ct-transport-polytope}
U(a,b)=
\left\{
P\in\mathbb R_+^{m_s\times m_t}:
P\mathbf1_{m_t}=a,\quad
P^\top\mathbf1_{m_s}=b
\right\}
\end{equation}
for the transport polytope between these measures.

\paragraph{Original finite SSNB formulation.}
The SSNB method \cite{paty2020regularity} represents the potential through its values and gradients
at the coarse source centroids,
\[
u_i=f(x_i),
\qquad
z_i=\nabla f(x_i),
\qquad i=1,\ldots,m_s.
\]
For $0\leq\mu<L<\infty$, denote by
$\mathcal I_{\mu,L}(x_i,u_i,z_i;\,x_{i'},u_{i'},z_{i'})$
the interpolation inequality
\begin{equation}
\label{eq:ct-interpolation}
\begin{aligned}
\mathcal I_{\mu,L}(x_i,u_i,z_i;\,x_{i'},u_{i'},z_{i'}) := \{ u_i \geq {}&
u_{i'}+\langle z_{i'},x_i-x_{i'}\rangle
+\frac{\mu}{2}\|x_i-x_{i'}\|_2^2
\\
&+\frac{1}{2(L-\mu)}
\left\|z_i-z_{i'}-\mu(x_i-x_{i'})\right\|_2^2\Big\}.
\end{aligned}
\end{equation}
By the interpolation conditions of \cite{taylor2017smooth}, imposing
these inequalities for all pairs of source centroids ensures
consistency with an $\mu$-strongly convex, $L$-smooth potential.

For fixed transported locations $\{z_i\}_{i=1}^{m_s}$,
\[
W_2^2\!\left(
\sum_{i=1}^{m_s}a_i\delta_{z_i},\widehat\nu_{t,c}
\right)
=
\min_{P\in U(a,b)}
\sum_{i=1}^{m_s}\sum_{j=1}^{m_t}
P_{ij}\|z_i-y_j\|_2^2.
\]
Consequently, the original finite SSNB fitting problem is
\begin{equation}
\label{eq:ct-ssnb-original}
\begin{aligned}
\min_{\substack{
u\in\mathbb R^{m_s},\;z_1,\ldots,z_{m_s}\in\mathbb R^3\\
P\in U(a,b)}}
\quad&
\sum_{i=1}^{m_s}\sum_{j=1}^{m_t}
P_{ij}\|z_i-y_j\|_2^2
\\
\mathrm{s.t.}\quad&
\mathcal I_{\mu,L}
(x_i,u_i,z_i;\,x_{i'},u_{i'},z_{i'}),
\\
&1\leq i,i'\leq m_s,\quad i\neq i'.
\end{aligned}
\end{equation}
This is the unregularized transport formulation of
\cite{paty2020regularity}. In practice, this finite problem is solved by alternating between two subproblems. 

\paragraph{Transport update shared by both implementations.}
In our experiments, both the SSNB baseline and the ICNN  use an
entropically regularized transport update, computed with Sinkhorn's
algorithm \citep{cuturi2013sinkhorn}.

Both methods initialize their transported source representatives as
\begin{equation}
\label{eq:ct-initialization}
z_i^{(0)}=x_i,
\qquad i=1,\ldots,m_s.
\end{equation}
At outer iteration $k$, given the method's current transported support
$\{z_i^{(k-1)}\}_{i=1}^{m_s}$, we approximately solve
\begin{equation}
\label{eq:ct-shared-sinkhorn}
\begin{aligned}
\min_{P\in U(a,b)}\quad&
\sum_{i=1}^{m_s}\sum_{j=1}^{m_t}
P_{ij}\|z_i^{(k-1)}-y_j\|_2^2 +\varepsilon
\sum_{i=1}^{m_s}\sum_{j=1}^{m_t}
P_{ij}(\log P_{ij}-1).
\end{aligned}
\end{equation} We use $\varepsilon=0.01$ in practice. 

For each source centroid, the coupling defines the
barycentric target
\begin{equation}
\label{eq:ct-barycentric-targets}
B_i^{(k)}=
\frac{1}{a_i}\sum_{j=1}^{m_t}P_{ij}^{(k)}y_j
\qquad
i=1,\ldots,m_s .
\end{equation}

\paragraph{SSNB potential update.}
With $P^{(k)}$ fixed, the transport objective differs from
$\sum_i a_i\|z_i-B_i^{(k)}\|_2^2$ only by a term independent of $(u,z)$.
The entropy term is also constant in this update. We therefore compute
the new value--gradient pairs by solving the convex QCQP
\begin{equation}
\label{eq:ct-ssnb-qcqp}
\begin{aligned}
\min_{\substack{
u\in\mathbb R^{m_s},\;z_1,\ldots,z_{m_s}\in\mathbb R^3}}
\quad&
\sum_{i=1}^{m_s}a_i\|z_i-B_i^{(k)}\|_2^2
\\
\mathrm{s.t.}\quad&
\mathcal I_{\mu,L}
(x_i,u_i,z_i;\,x_{i'},u_{i'},z_{i'}),
\\
&1\leq i,i'\leq m_s,\quad i\neq i'.
\end{aligned}
\end{equation}
The resulting gradients form the transported support for the next outer
iteration. The QCQPs are modeled in CVXPY and solved numerically using
MOSEK.

\paragraph{Out-of-sample color transfer.}
Let $(u,z)$ denote the fitted pairs of value and gradient after the final outer
iteration. Then we quantize the source image into a finer set
of centroids $\{q_t\}_{t=1}^{n_f}$.
For each fine centroid, we solve the out-of-sample evaluation QCQP of
\cite{paty2020regularity}:
\begin{equation}
\label{eq:ct-ssnb-out-of-sample}
\begin{aligned}
\min_{v\in\mathbb R,\;g\in\mathbb R^3}\quad&v
\\
\mathrm{s.t.}\quad&
\mathcal I_{\mu,L}(q_t,v,g;\,x_i,u_i,z_i),
\qquad i=1,\ldots,m_s.
\end{aligned}
\end{equation}
Denote the resulting gradient by
$g_t$. Each original source pixel is assigned to its nearest fine centroid,
\[
d_s(p)\in
\operatorname*{arg\,min}_{1\leq t\leq n_f}
\|X_p-q_t\|_2^2,
\]
and recolored as
\begin{equation}
\label{eq:ct-ssnb-pixels}
\widetilde X_p^{\mathrm{SSNB}}
=
\Pi_{[0,1]^3}\bigl(g_{d_s(p)}\bigr),
\qquad p\in I_s,
\end{equation}
where $\Pi_{[0,1]^3}$ denotes componentwise clipping to the valid RGB range.
Thus, we evaluate the SSNB map at fine centroids and then
use nearest-centroid lookup for pixel-wise recoloring.

\subsection{ICNN for the SSNB potential}
\label{app:ct-icnn}

The SSNB formulation in Subsection~\ref{app:ct-discrete-ssnb} represents the
Brenier potential only through finitely many value--gradient pairs
at the quantized source centroids. This finite representation is suitable for
the optimization problem itself, but it does not directly define a transport
map on the whole RGB cube. Consequently, pixel-wise color transfer requires an
additional out-of-sample QCQP. To avoid this extra interpolation step, we
replace the finite SSNB potential by a global input-convex neural potential
$f_{\phi}$. The induced map
\[
T_\phi(x)=\nabla f_{\phi}(x), \qquad x\in[0,1]^3,
\]
is then available at every RGB value and can be evaluated directly on the
original source image.

\paragraph{Discrete training support.}
We use the quantized empirical measures introduced in
Subsection~\ref{app:ct-discrete-ssnb},
\[
\widehat{\mu}_{s,c}
=
\sum_{i=1}^{m_s}a_i\delta_{x_i},
\qquad
\widehat{\nu}_{t,c}
=
\sum_{j=1}^{m_t}b_j\delta_{y_j},
\]
as the finite training support for the neural surrogate. The atoms
$\{x_i\}_{i=1}^{m_s}$ and $\{y_j\}_{j=1}^{m_t}$ are therefore not a new
quantization of the images, but the same source and target color
representatives used by the discrete SSNB problem. After training, the learned map $T_\phi$ is evaluated on all original source
pixels.

\paragraph{Convex neural potential.}
Let $h_{\phi}:\mathbb R^3\to\mathbb R$ be an input-convex neural network,
with the ICNN architecture defined in
\eqref{eq:z_propagation}--\eqref{eq:f_phi}. We define the transport potential
as
\[
f_{\phi}(x)
=
h_{\phi}(x)
+
\frac{\mu}{2}\|x\|_2^2 .
\]
Since $h_{\phi}$ is convex, $f_{\phi}$ is globally $\mu$-strongly convex.
The associated color transfer map is
\[
T_\phi(x)
=
\nabla f_{\phi}(x)
=
\nabla h_{\phi}(x)+\mu x,
\]
where the gradient is computed by automatic differentiation. Thus the
monotonicity structure of a Brenier map is imposed by the ICNN
parameterization, rather than by finite Taylor interpolation inequalities as
in the discrete SSNB QCQP. For later use, we let the trainable weights associated to the neural networks be collected in the list $\theta \in \Theta_{\mathrm{ICNN}}$. We recall that the set $\Theta_{\mathrm{ICNN}}$ imposes nonnegativity constraints on some of the weights to ensure convexity. Further, to be explicit, we may say $f_{\phi}^{\theta}(x)$, to indicate the choice of activation function $\phi$ and weights $\theta$. 

\paragraph{SSNB-type alternating optimization.} Starting from \eqref{eq:ct-initialization}, the neural method computes
its transport plan using the same update
\eqref{eq:ct-shared-sinkhorn} and constructs its barycentric targets
using \eqref{eq:ct-barycentric-targets}.
With these targets fixed, we obtain the weights at iteration $k$, i.e., $\theta^{(k)}$ by approximately
minimizing
\begin{equation}
\label{eq:ct-neural-loss}
\mathcal L_k(\theta)
=
\sum_{i=1}^{m_s}a_i
\|\nabla f_{\phi}^\theta(x_i)-B_i^{(k)}\|_2^2
+
\lambda_L\mathcal R_L(\theta)
+
\lambda_{\mathrm{wd}}\|\theta\|_2^2
\end{equation}
over $\theta\in\Theta_{\mathrm{ICNN}}$.

After this update, we set
\begin{equation}
\label{eq:ct-neural-support-update}
z_i^{(k)}=\nabla f_{\phi}^{\theta^{(k)}}(x_i),
\qquad i=1,\ldots,m_s,
\end{equation}
and use these representatives in the next transport update.

The quadratic term in $f_{\phi}$ enforces the lower curvature bound
structurally. When an empirical upper smoothness control is used, we penalize
violations of the desired Lipschitz bound on the learned gradient by
\[
\mathcal R_L(\theta)
=
\frac{1}{|\mathcal E_k|}
\sum_{(i,i')\in\mathcal E_k}
\left[
\left(
\frac{
\left\|
\nabla f_{\phi}^\theta(x_i)-\nabla f^\theta_{\phi}(x_{i'})
\right\|_2
}{
\|x_i-x_{i'}\|_2
}
-
L
\right)_+
\right]^2 ,
\]
where $\mathcal E_k$ is a set of sampled source-centroid pairs. If no upper smoothness bound is
imposed, we set $\lambda_L=0$. The neural subproblem is optimized by
first-order methods and is warm-started from the previous outer iteration.

\paragraph{Pixel-wise color transfer.}
After the final outer iteration, the learned transport map is applied directly
to the original source pixels. For every source RGB value $X_p$, we set
\[
\widetilde X_p
=
\Pi_{[0,1]^3}
\left(
T_{\phi}(X_p)
\right)
=
\Pi_{[0,1]^3}
\left(
\nabla f_{\phi}(X_p)
\right),
\qquad
p\in I_s ,
\]
where $\Pi_{[0,1]^3}$ denotes component-wise clipping to the valid RGB range.
Unlike the discrete SSNB baseline, no out-of-sample QCQP or nearest-centroid
assignment is required at this stage, because the ICNN potential defines a
continuous transport map on the entire RGB domain.

\subsection{Additional experiments}

Table~\ref{tab:shanghai_methods} provides additional
comparisons of SSNB, ICNN, and RoNCA-ICNN on the
Shanghai--Bergen image pair. The standard ICNN reduces
computing time compared to SSNB while achieving a similar
transport cost. This improvement stems primarily from replacing QCQP-based fitting and out-of-sample extension with neural network training, although the inference cost of ICNNs is higher.
Combining Adam with L-BFGS further reduces training time,
at the expense of a slight increase in transport cost.

For reference, the SSNB and ICNN-Adam rows in Table~\ref{tab:shanghai_methods} correspond to the baseline results for "Shanghai $\rightarrow$ Bergen" reported in the main text (Table~\ref{tab:ssnb_icnn}). In the main text, ICNN-Adam is denoted simply as ICNN.

\begin{table}[!htbp]
\centering
\small
\setlength{\tabcolsep}{2pt}
\caption{Computation time (s) and cost for SSNB and ICNN/RoNCA-ICNN on Shanghai $\rightarrow$ Bergen over 10 independent runs.}
\label{tab:shanghai_methods}
\begin{adjustbox}{max width=\linewidth}
\begin{tabular}{l c c c c c}
\toprule
Method & Quantization & QCQP solve / Training & Inference & Total & cost ($\times10^{-2}$) \\
\midrule
SSNB              & \multirow{5}{*}{$3.39 \pm 1.24$} & $169.46 \pm 52.57$ & $3.62 \pm 1.23$ & $176.47 \pm 53.63$ & $\mathbf{3.675 \pm 0.041}$ \\
ICNN-Adam         &                                  & $24.60 \pm 3.42$   & $5.59 \pm 0.45$ & $33.58 \pm 3.87$   & $3.699 \pm 0.038$ \\
ICNN-Adam-LBFGS   &                                  & $\mathbf{12.11 \pm 0.67}$ & $5.39 \pm 0.25$ & $\mathbf{20.89 \pm 1.57}$ & $3.732 \pm 0.037$ \\
RoNCA-ICNN-Adam        &                                  & $29.57 \pm 1.62$   & $7.10 \pm 0.76$ & $40.07 \pm 2.02$   & $4.230 \pm 0.180$ \\
RoNCA-ICNN-Adam-LBFGS  &                                  & $19.05 \pm 1.34$   & $7.71 \pm 1.43$ & $30.15 \pm 2.33$   & $4.135 \pm 0.163$ \\
\bottomrule
\end{tabular}
\end{adjustbox}
\end{table}

\FloatBarrier
\Needspace{385pt}
\subsection[Visual comparison with the images used by Paty et al.]{Visual comparison with the images used by~\cite{paty2020regularity}}

\newcommand{\imgboxportrait}[1]{%
    \begin{minipage}[c][3.85cm][c]{\linewidth}
        \centering
        \includegraphics[
            width=\linewidth,
            height=3.7cm,
            keepaspectratio
        ]{#1}
    \end{minipage}%
}

\begin{figure}[!htbp]
    \centering


    \begin{subfigure}[t]{0.24\textwidth}
        \centering
        \imgboxportrait{
            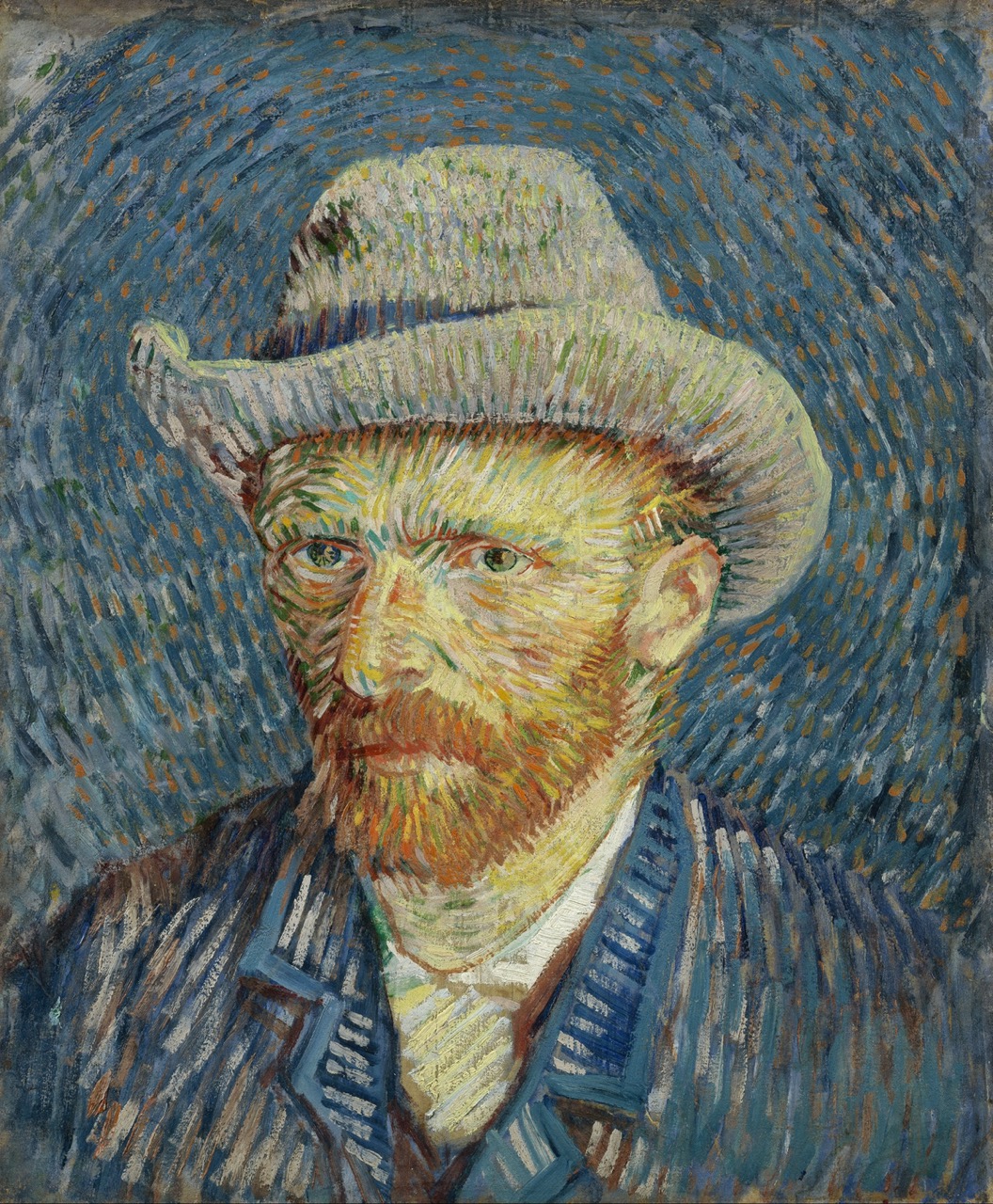
        }
        \caption{Target image}
        \imgcredit
            {Vincent van Gogh}
            {https://commons.wikimedia.org/wiki/File:Vincent_van_Gogh_-_Self-portrait_with_grey_felt_hat_-_Google_Art_Project.jpg}
            {Public domain}
            {https://creativecommons.org/publicdomain/mark/1.0/}
    \end{subfigure}
    \hfill
    \begin{subfigure}[t]{0.24\textwidth}
        \centering
        \imgboxportrait{
            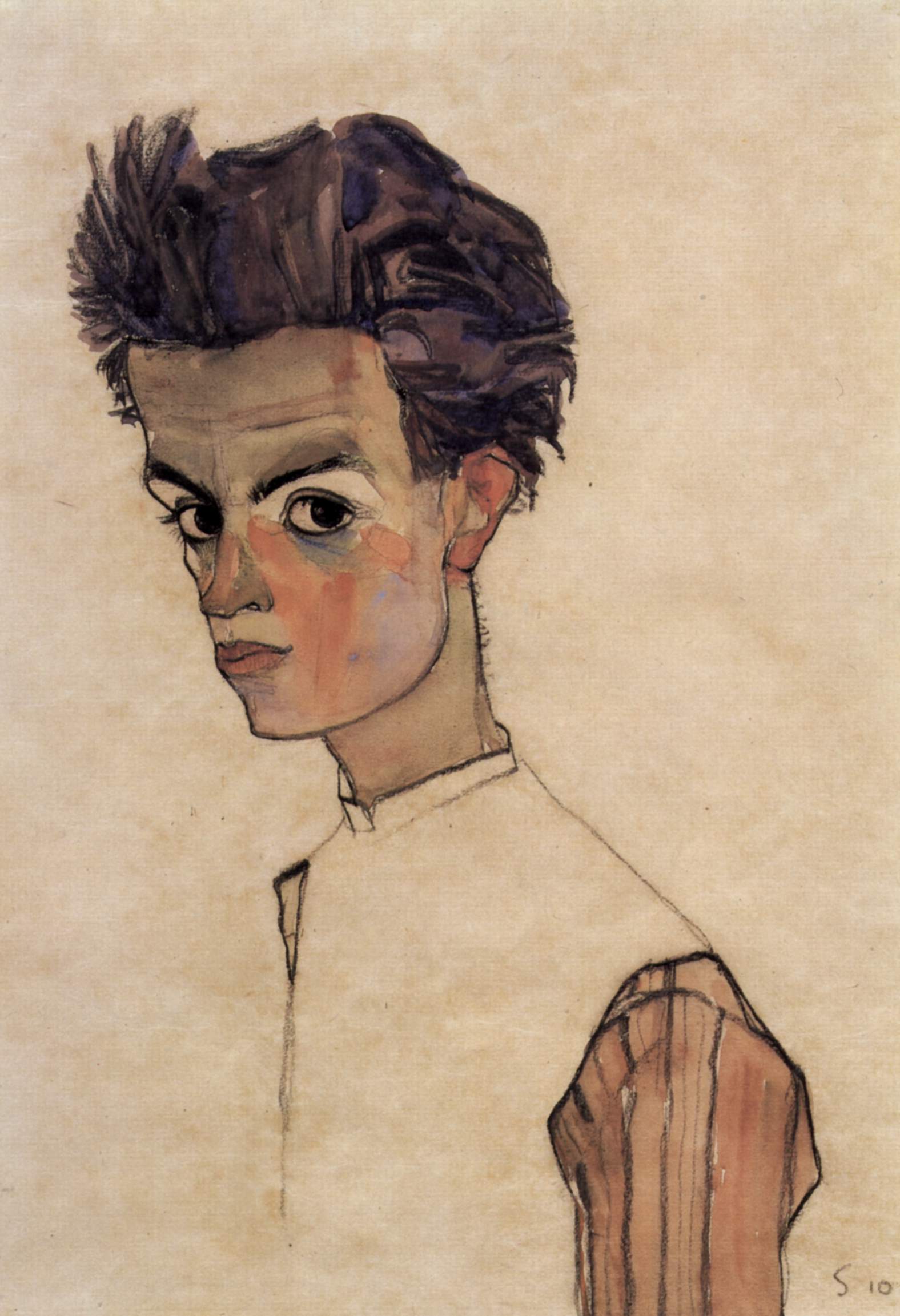
        }
        \caption{Original image}
        \imgcredit
            {Egon Schiele}
            {https://fr.wikipedia.org/wiki/Fichier:Egon_Schiele_075.jpg}
            {Public domain}
            {https://creativecommons.org/publicdomain/mark/1.0/}
    \end{subfigure}
    \hfill
    \begin{subfigure}[t]{0.24\textwidth}
        \centering
        \imgboxportrait{
            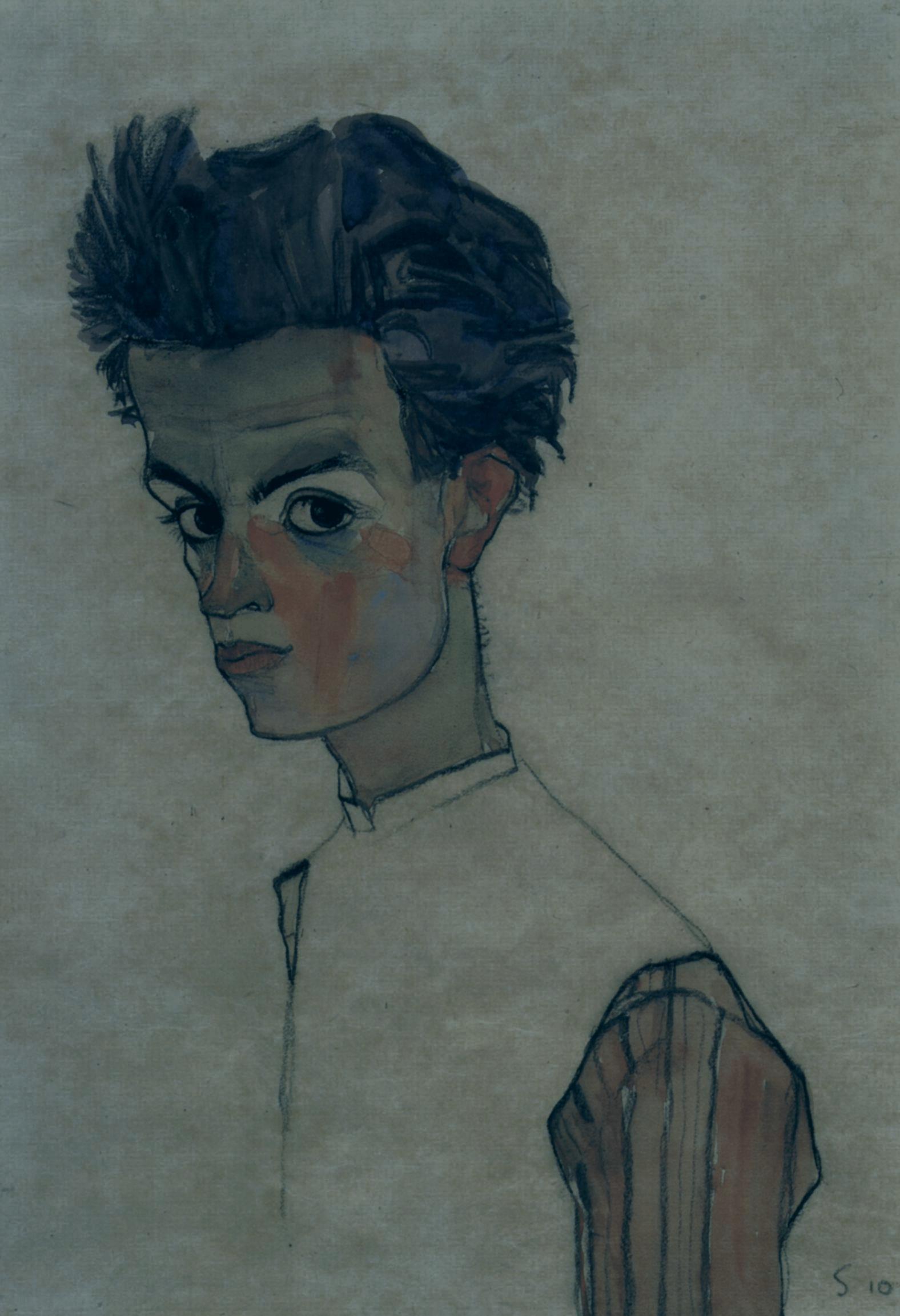
        }
        \caption{SSNB, $\mu=0.5$, $L=1$}
        \emptycredit
    \end{subfigure}
    \hfill
    \begin{subfigure}[t]{0.24\textwidth}
        \centering
        \imgboxportrait{
            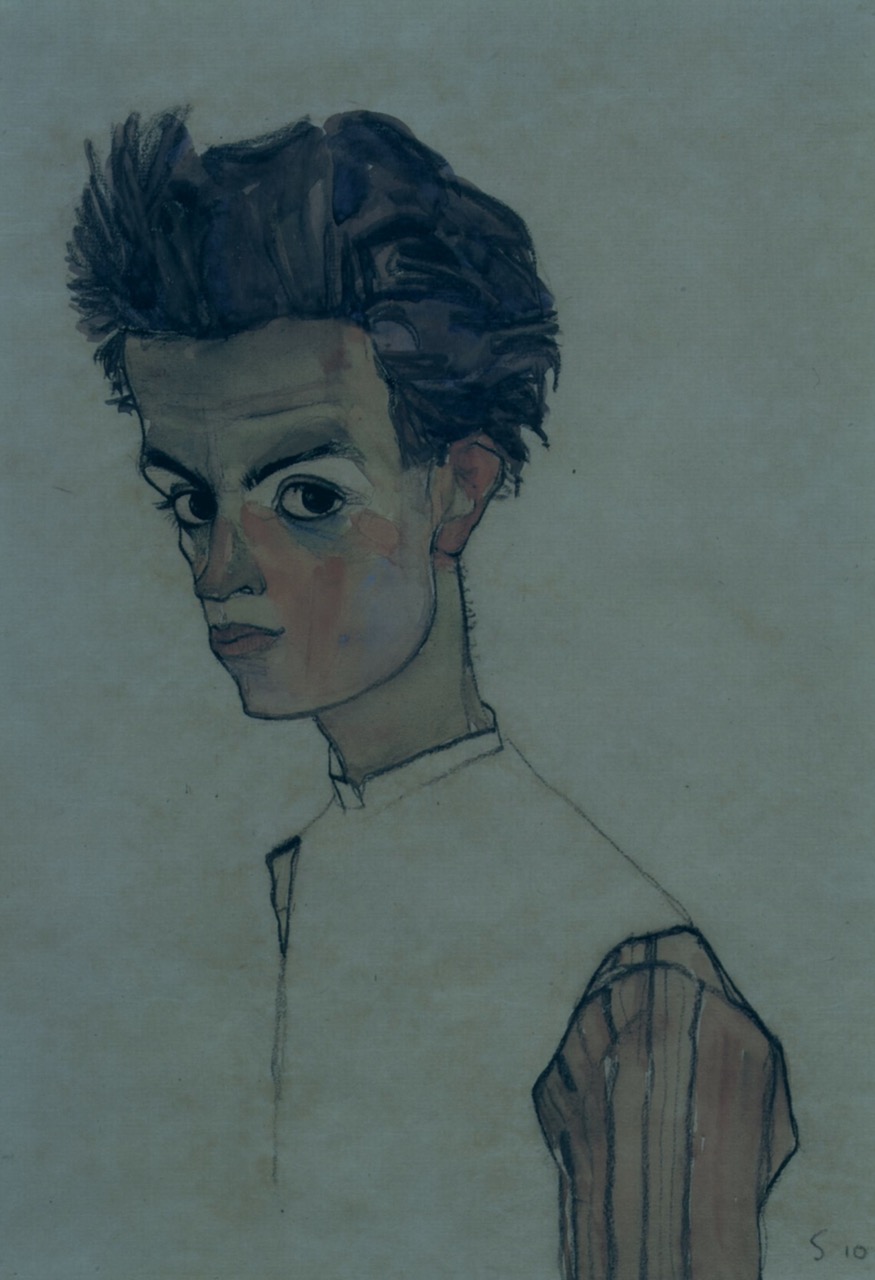
        }
        \caption{ICNN, $\mu=0.5$, $L=1$}
        \emptycredit
    \end{subfigure}

    \par\vspace{0.30em}


    \begin{subfigure}[t]{0.24\textwidth}
        \centering
        \imgboxportrait{
            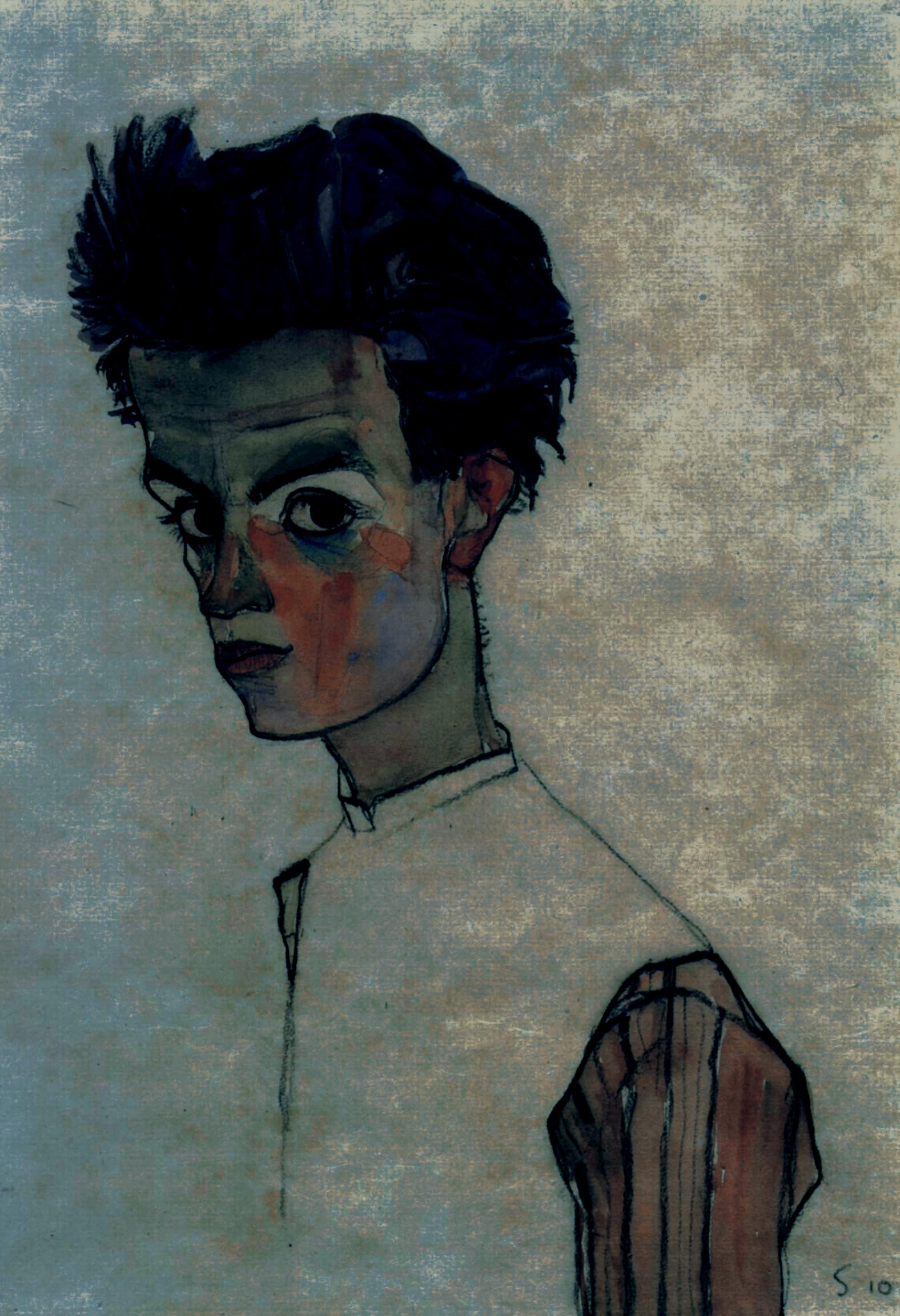
        }
        \caption{SSNB, $\mu=1$, $L=5$}
    \end{subfigure}
    \hfill
    \begin{subfigure}[t]{0.24\textwidth}
        \centering
        \imgboxportrait{
            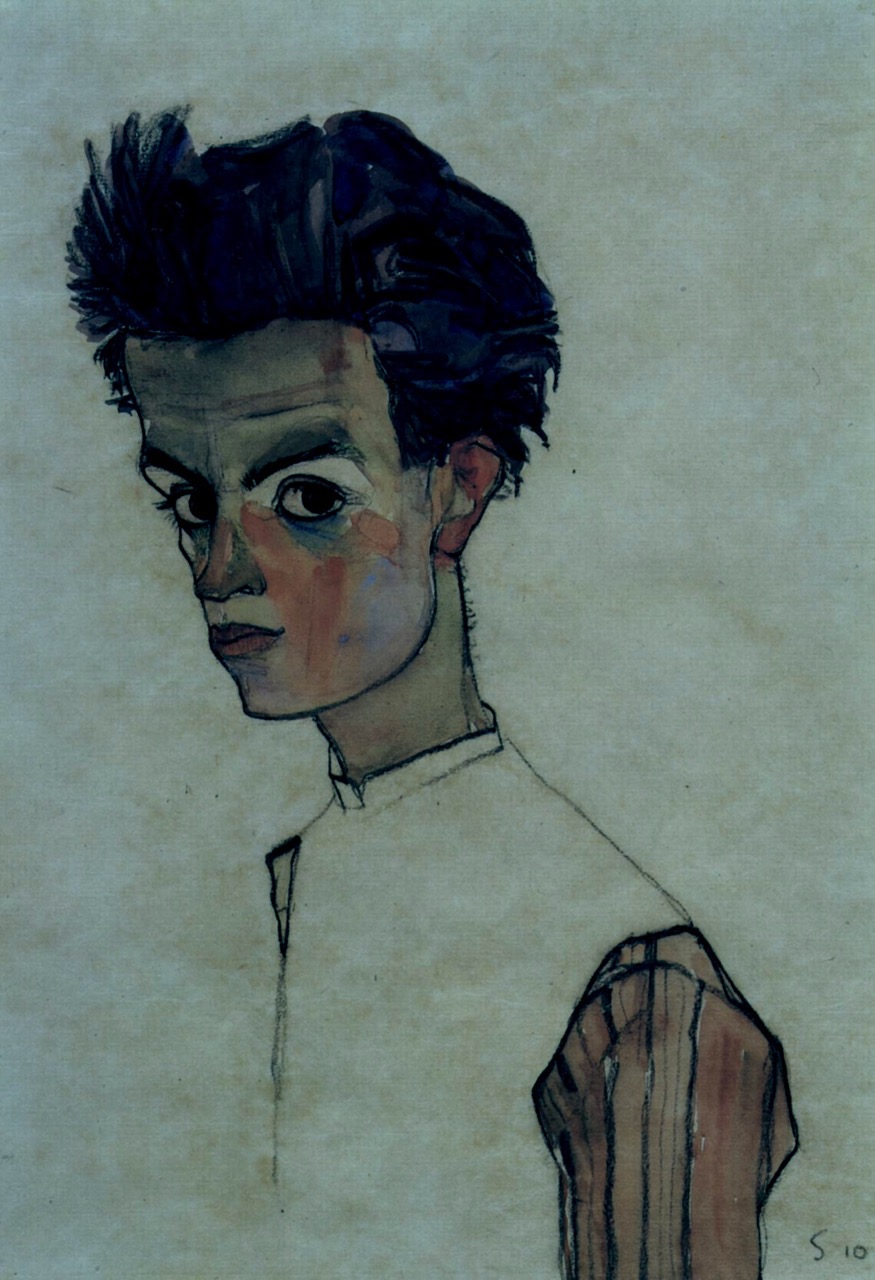
        }
        \caption{ICNN, $\mu=1$, $L=5$}
    \end{subfigure}
    \hfill
    \begin{subfigure}[t]{0.24\textwidth}
        \centering
        \imgboxportrait{
            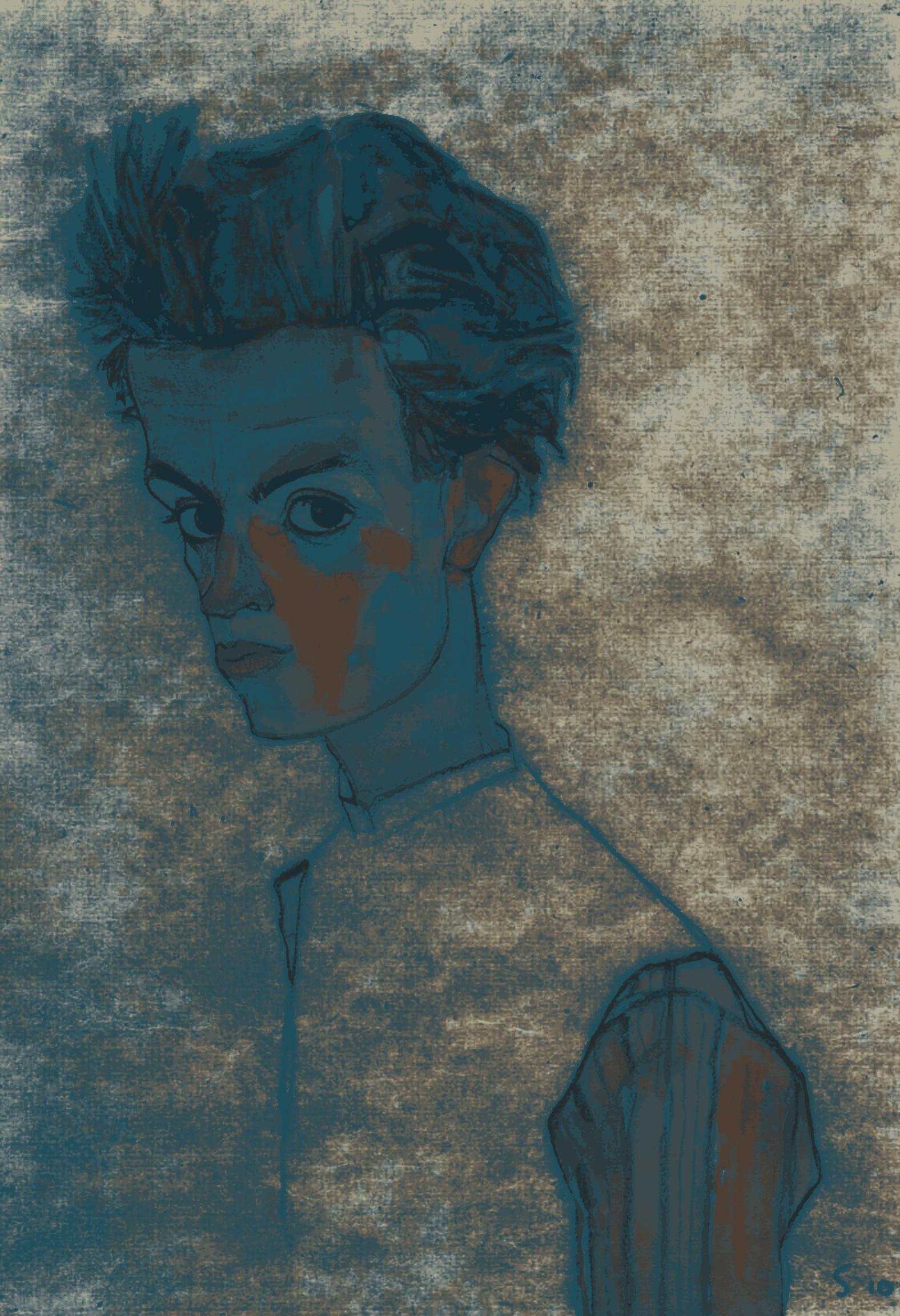
        }
        \caption{SSNB, $\mu=0$, $L=5$}
    \end{subfigure}
    \hfill
    \begin{subfigure}[t]{0.24\textwidth}
        \centering
        \imgboxportrait{
            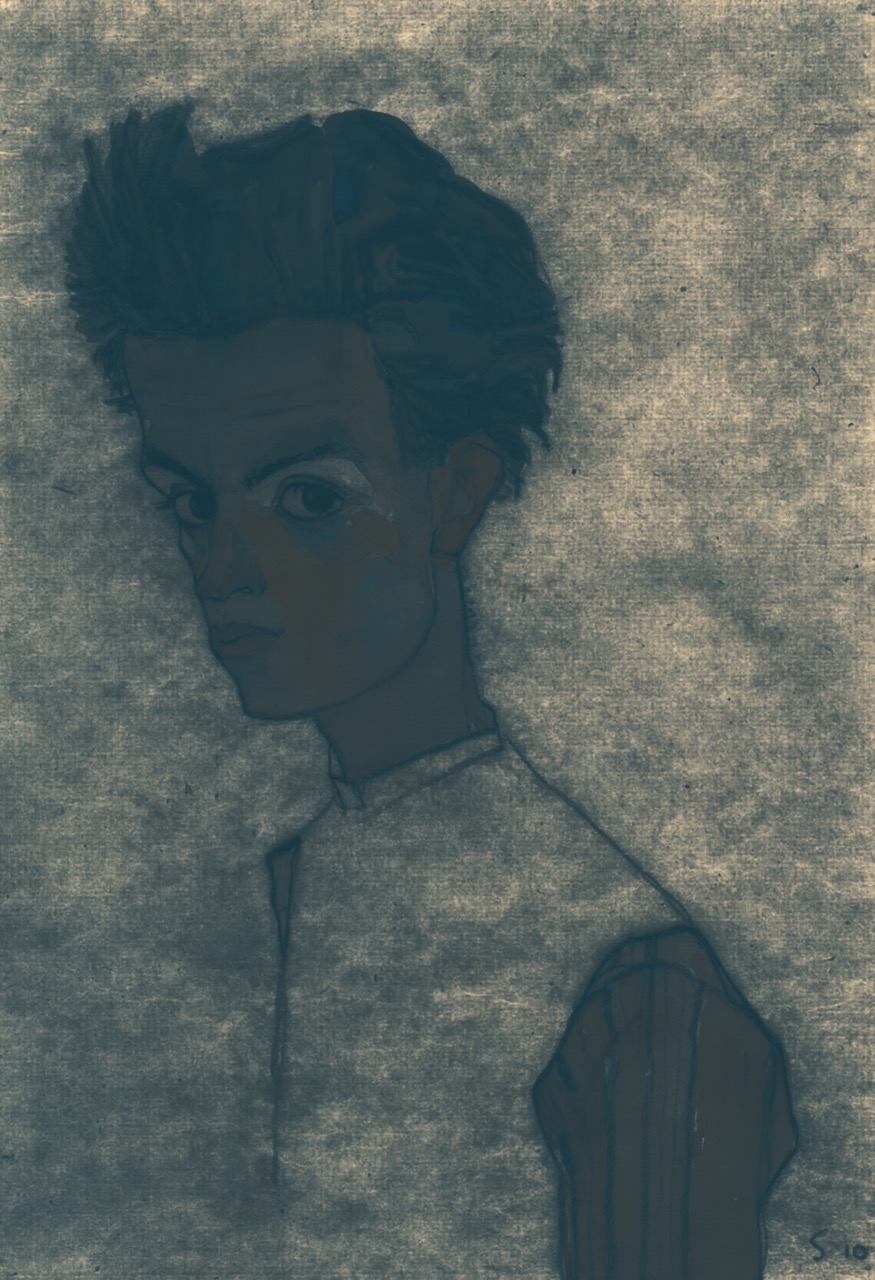
        }
        \caption{ICNN, $\mu=0$, $L=5$}
    \end{subfigure}

    \caption{
    Comparison of color transfer using SSNB and ICNN on portrait images
    under different regularity parameters.
    The first two panels show the target and original images, respectively.
    The remaining panels show the transferred images obtained with SSNB
    and ICNN for different choices of $\mu$ and $L$.
    The ICNN consists of five hidden layers with 128 neurons per layer
    and is trained for a total of 5000 epochs over two outer iterations.
    The Softplus activation is employed in all hidden layers.
    Image sources and copyright information are provided beneath the
    corresponding original artworks.
    }
    \label{fig:portrait_color_transfer}
\end{figure}





\FloatBarrier
\end{appendices}

\bibliography{mybibliography}

@InProceedings{pmlr-v70-amos17b,
  title = 	 {Input Convex Neural Networks},
  author =       {Brandon Amos and Lei Xu and J. Zico Kolter},
  booktitle = 	 {ICML},
  pages = 	 {146--155},
  year = 	 {2017},
  volume = 	 {70},
  organization =    {PMLR},
}

@inproceedings{
chen2018optimal,
title={Optimal Control Via Neural Networks: A Convex Approach},
author={Yize Chen and Yuanyuan Shi and Baosen Zhang},
booktitle={International Conference on Learning Representations},
year={2019}
}

@article{deschatre2026input,
  author    = {Thomas Deschatre and Xavier Warin},
  title     = {Input Convex Kolmogorov--Arnold Networks},
  journal   = {SIAM Journal on Scientific Computing},
  volume    = {48},
  number    = {3},
  pages     = {C579--C603},
  year      = {2026},
  doi       = {10.1137/25M1778626},
  url       = {https://epubs.siam.org/doi/abs/10.1137/25M1778626}
}

@misc{liu2026socicnn,
  title         = {{SOC-ICNN}: From Polyhedral to Conic Geometry for Learning Convex Surrogate Functions}, 
  author        = {Kang Liu and Jianchen Hu and Wei Peng},
  year          = {2026},
  eprint        = {2604.22355},
  archivePrefix = {arXiv},
  primaryClass  = {cs.LG},
  url           = {https://arxiv.org/abs/2604.22355}
}

@misc{geuken2025input,
  title         = {Input convex neural networks: universal approximation theorem and implementation for isotropic polyconvex hyperelastic energies}, 
  author        = {Gian-Luca Geuken and Patrick Kurzeja and David Wiedemann and Jörn Mosler},
  year          = {2025},
  eprint        = {2502.08534},
  archivePrefix = {arXiv},
  primaryClass  = {cs.CE},
  doi           = {10.48550/arXiv.2502.08534},
  url           = {https://arxiv.org/abs/2502.08534}
}

@article{magnani2009convex,
  title={Convex piecewise-linear fitting},
  author={Magnani, Alessandro and Boyd, Stephen P},
  journal={Optimization and Engineering},
  volume={10},
  number={1},
  pages={1--17},
  year={2009},
  publisher={Springer}
}

@article{boyd2024markowitz,
  title={Markowitz Portfolio Construction at Seventy},
  author={Boyd, Stephen and Johansson, Kasper and Kahn, Ronald and Schiele, Philipp and Schmelzer, Thomas},
  journal={The J of Portfolio Management},
  volume={50},
  number={8},
  pages={117--160},
  year={2024},
  publisher={Portfolio Management Research}
}

@article{chen2020subgradient,
  title={Subgradient Regularized Multivariate Convex Regression at Scale},
  author={Chen, Wenyu and Mazumder, Rahul},
  journal={arXiv preprint arXiv:2005.11588},
  year={2020}
}

@inproceedings{aybat2014parallel,
  title={A parallel method for large scale convex regression problems},
  author={Aybat, Necdet S and Wang, Zi},
  booktitle={2014 53rd IEEE Annual Conference on Decision and Control, CDC 2014},
  pages={5710--5717},
  year={2014},
  organization={Institute of Electrical and Electronics Engineers Inc.}
}

@article{dontchev2003quadratic,
  title={Quadratic convergence of {N}ewton's method for convex interpolation and smoothing},
  author={A.~L. Dontchev and H. Qi and L. Qi},
  journal={Constructive Approximation},
  volume={19},
  number={1},
  pages={123--143},
  year={2003},
  publisher={Springer}
}

@article{birke2007estimating,
  title={Estimating a convex function in nonparametric regression},
  author={Birke, Melanie and Dette, Holger},
  journal={Scandinavian Journal of Statistics},
  volume={34},
  number={2},
  pages={384--404},
  year={2007},
  publisher={Wiley Online Library}
}

@article{hannah2013multivariate,
  title={Multivariate convex regression with adaptive partitioning},
  author={Hannah, Lauren A and Dunson, David B},
  journal={The Journal of Machine Learning Research},
  volume={14},
  number={1},
  pages={3261--3294},
  year={2013},
  publisher={JMLR. org}
}

@article{lin2020efficient,
  title={Efficient algorithms for multivariate shape-constrained convex regression problems},
  author={Lin, Meixia and Sun, Defeng and Toh, Kim-Chuan},
  journal={arXiv preprint arXiv:2002.11410},
  year={2020}
}

@book{groeneboom2014nonparametric,
  title={Nonparametric estimation under shape constraints},
  author={Groeneboom, Piet and Jongbloed, Geurt},
  number={38},
  year={2014},
  publisher={Cambridge University Press},
  address={New York, NY, USA}
  }

@article{samworth2018special,
  title={Special Issue on ``Nonparametric Inference Under Shape Constraints''},
  author={Samworth, Richard J and Sen, Bodhisattva},
  journal={Statistical Science},
  volume={33},
  number={4},
  pages={469--472},
  year={2018},
  publisher={JSTOR}
  }

@article{zhuang2025polynomial,
  title={A Polynomial-Time Algorithm for Computing the Exact Convex Hull in High-Dimensional Spaces},
  author={Zhuang, Qianwei},
  journal={arXiv preprint arXiv:2508.14407},
  year={2025}
}

@Book{BV2004,
  Title                    = {Convex Optimization},
  Author                   = {S. Boyd and L. Vandenberghe},
  Publisher                = {Cambridge University Press},
  Address                  = {Cambridge, UK},
  Year                     = {2004}
}

@inproceedings{simonetto2021smooth,
  title={Smooth strongly convex regression},
  author={Simonetto, Andrea},
  booktitle={2020 28th European Signal Processing Conference (EUSIPCO)},
  pages={2130--2134},
  year={2021},
  organization={IEEE}
}

@article{bertsimas2021sparse,
  title={Sparse convex regression},
  author={Bertsimas, Dimitris and Mundru, Nishanth},
  journal={INFORMS Journal on Computing},
  volume={33},
  number={1},
  pages={262--279},
  year={2021},
  publisher={INFORMS}
}

@Article{Mazumder2019,
  author    = {R. Mazumder and A. Choudhury and G. Iyengar and B. Sen},
  title     = {A Computational Framework for Multivariate Convex Regression and Its Variants},
  journal   = {Journal of the American Statistical Association},
  year      = {2019},
  volume    = {114},
  number    = {525},
  pages     = {318-331},
  publisher = {Taylor \& Francis},
}

@Article{Wang2016,
  author  = {Wang, X. and Berger, J.~O.},
  title   = {Estimating Shape Constrained Functions Using {G}aussian {P}rocesses},
  journal = {SIAM/ASA Journal on Uncertainty Quantification},
  year    = {2016},
  volume  = {4},
  number  = {1},
  pages   = {1 -- 25},
}

@article{aubin2022handling,
  title={Handling hard affine {SDP} shape constraints in {RKHSs}},
  author={Aubin-Frankowski, Pierre-Cyril and Szabo, Zoltan},
  journal={Journal of Machine Learning Research},
  volume={23},
  number={297},
  pages={1--54},
  year={2022}
}

@inproceedings{paty2020regularity,
  title={Regularity as regularization: Smooth and strongly convex {B}renier potentials in optimal transport},
  author={Paty, Fran{\c{c}}ois-Pierre and d’Aspremont, Alexandre and Cuturi, Marco},
  booktitle={International Conference on Artificial Intelligence and Statistics},
  pages={1222--1232},
  year={2020},
  organization={PMLR}
}

@inproceedings{brunzema2022controller,
  title={On controller tuning with time-varying {B}ayesian optimization},
  author={Brunzema, Paul and Von Rohr, Alexander and Trimpe, Sebastian},
  booktitle={IEEE Conference on Decision and Control},
  year={2022}
}

@inproceedings{keshavarz2011imputing,
  title={Imputing a convex objective function},
  author={Keshavarz, Arezou and Wang, Yang and Boyd, Stephen},
  booktitle={2011 IEEE international symposium on intelligent control},
  pages={613--619},
  year={2011},
  organization={IEEE}
}

@article{muzellec2021learning,
  title={Learning {PSD}-valued functions using {K}ernel sums-of-squares},
  author={Muzellec, Boris and Bach, Francis and Rudi, Alessandro},
  journal={arXiv preprint arXiv:2111.11306},
  year={2021}
}

@article{taylor2017smooth,
  title     = {Smooth strongly convex interpolation and exact worst-case performance of first-order methods},
  author    = {Taylor, Adrien and Hendrickx, Julien and Glineur, Fran{\c{c}}ois},
  journal   = {Mathematical Programming},
  volume    = {161},
  number    = {1},
  pages     = {307--345},
  year      = {2017},
  publisher = {Springer}
}

@InProceedings{pmlr-v84-blondel18a,
  title = 	 {Smooth and Sparse Optimal Transport},
  author = 	 {Blondel, Mathieu and Seguy, Vivien and Rolet, Antoine},
  booktitle = 	 {Proceedings of the Twenty-First International Conference on Artificial Intelligence and Statistics},
  pages = 	 {880--889},
  year = 	 {2018},
  volume = 	 {84},
  series = 	 {Proceedings of Machine Learning Research},
  month = 	 {09--11 Apr},
  organization =    {PMLR}
}

@techreport{chen2025neural1,
  author    = {Ying Chen and Charles Gulian and Javad Lavaei},
  title     = {Neural Network Optimality Certificates for Non-Convex Optimization},
  year      = {2025},
  note      = {Preprint},
  url       = {https://lavaei.ieor.berkeley.edu/Publication.html}
}

@inproceedings{bunning2021input,
  title={Input convex neural networks for building {MPC}},
  author={B{\"u}nning, Felix and Schalbetter, Adrian and Aboudonia, Ahmed and de Badyn, Mathias Hudoba and Heer, Philipp and Lygeros, John},
  booktitle={Learning for dynamics and control},
  pages={251--262},
  year={2021},
  organization={PMLR}
}

@inproceedings{makkuva2020optimal,
  title={Optimal transport mapping via input convex neural networks},
  author={Makkuva, Ashok and Taghvaei, Amirhossein and Oh, Sewoong and Lee, Jason},
  booktitle={ICML},
  pages={6672--6681},
  year={2020},
  organization={PMLR}
}

@article{chen2020data,
  title={Data-driven optimal voltage regulation using input convex neural networks},
  author={Chen, Yize and Shi, Yuanyuan and Zhang, Baosen},
  journal={Electric Power Systems Research},
  volume={189},
  pages={106741},
  year={2020},
  publisher={Elsevier}
}

@article{tan2023data,
  title={Data-driven mirror descent with input-convex neural networks},
  author={Tan, Hong Ye and Mukherjee, Subhadip and Tang, Junqi and Sch{\"o}nlieb, Carola-Bibiane},
  journal={SIAM J on Math of Data Sc},
  volume={5},
  number={2},
  pages={558--587},
  year={2023},
  publisher={SIAM}
}

@article{goujon2023neural,
  title={A neural-network-based convex regularizer for inverse problems},
  author={Goujon, Alexis and Neumayer, Sebastian and Bohra, Pakshal and Ducotterd, Stanislas and Unser, Michael},
  journal={IEEE Transactions on Computational Imaging},
  volume={9},
  pages={781--795},
  year={2023},
  publisher={IEEE}
}

@inproceedings{sivaprasad2021curious,
  title={The curious case of convex neural networks},
  author={Sivaprasad, Sarath and Singh, Ankur and Manwani, Naresh and Gandhi, Vineet},
  booktitle={Joint European Conference on Machine Learning and Knowledge Discovery in Databases},
  pages={738--754},
  year={2021},
  organization={Springer}
}

@article{cheng2024input,
  title={Input Convex Neural Network-Assisted Optimal Power Flow in Distribution Networks: Modeling, Algorithm Design, and Applications},
  author={Cheng, Rui and Yang, Yuze and Liu, Wenxia and Liu, Nian and Wang, Zhaoyu},
  journal={arXiv preprint arXiv:2407.20675},
  year={2024}
}

@inproceedings{cuturi2013sinkhorn,
  title={Sinkhorn Distances: Lightspeed Computation
         of Optimal Transport},
  author={Cuturi, Marco},
  booktitle={Advances in Neural Information
             Processing Systems},
  volume={26},
  year={2013}
}

@article{curmei2025shape,
  author  = {Curmei, Mihaela and Hall, Georgina},
  title   = {Shape-Constrained Regression Using Sum of Squares Polynomials},
  journal = {Operations Research},
  volume  = {73},
  number  = {1},
  pages   = {543--559},
  year    = {2025},
  doi     = {10.1287/opre.2021.0383}
}

@article{calafiore2020logsumexp,
  author  = {Calafiore, Giuseppe C. and Gaubert, St{\'e}phane and Possieri, Corrado},
  title   = {Log-Sum-Exp Neural Networks and Posynomial Models for Convex and Log-Log-Convex Data},
  journal = {IEEE Transactions on Neural Networks and Learning Systems},
  volume  = {31},
  number  = {3},
  pages   = {827--838},
  year    = {2020},
  doi     = {10.1109/TNNLS.2019.2910417}
}

@inproceedings{siahkamari2022faster,
  author    = {Siahkamari, Ali and Acar, Durmus Alp Emre and Liao, Christopher and Geyer, Kelly and Saligrama, Venkatesh and Kulis, Brian},
  title     = {Faster Algorithms for Learning Convex Functions},
  booktitle = {Proceedings of the 39th International Conference on Machine Learning},
  series    = {Proceedings of Machine Learning Research},
  volume    = {162},
  year      = {2022},
  publisher = {PMLR},
  eprint    = {2111.01348},
  archivePrefix = {arXiv}
}

@misc{senapati2026convex,
  author        = {Senapati, Anish and Blanchet, Jose},
  title         = {Convex Regression at Scale: Geometry-Preserving Constraint Sparsification},
  year          = {2026},
  eprint        = {2611.01744},
  archivePrefix = {arXiv},
  howpublished  = {arXiv preprint arXiv:2611.01744}
}

@article{warin2024groupmax,
  author  = {Warin, Xavier},
  title   = {The GroupMax Neural Network Approximation of Convex Functions},
  journal = {IEEE Transactions on Neural Networks and Learning Systems},
  year    = {2024},
  doi     = {10.1109/TNNLS.2023.3240183}
}

@article{kur2024convex,
  author  = {Kur, Gil and Gao, Fuchang and Guntuboyina, Adityanand and Sen, Bodhisattva},
  title   = {Convex Regression in Multidimensions: Suboptimality of Least Squares Estimators},
  journal = {The Annals of Statistics},
  volume  = {52},
  number  = {6},
  pages   = {2791--2815},
  year    = {2024},
  doi     = {10.1214/24-AOS2445}
}

@inproceedings{bastianello2022opreg,
  author    = {Bastianello, Nicola and Simonetto, Andrea and Dall'Anese, Emiliano},
  title     = {{OpReg-Boost}: Learning to Accelerate Online Algorithms with Operator Regression},
  booktitle = {Proceedings of The 4th Annual Learning for Dynamics and Control Conference},
  series    = {Proceedings of Machine Learning Research},
  volume    = {168},
  pages     = {138--152},
  year      = {2022}
}

\end{document}